\documentclass{sn-jnl}

\usepackage{color}
\usepackage{latexsym}
\usepackage{graphicx}
\usepackage{caption}
\usepackage{subcaption}
\usepackage{enumitem}
\usepackage{mathrsfs}
\usepackage{booktabs}

\usepackage{amsmath}
\numberwithin{equation}{section}
\usepackage{amsthm}
\usepackage{amssymb}

\usepackage[round,authoryear]{natbib}
\usepackage{algorithm}
\usepackage{algpseudocode}
\usepackage{bibunits}

\usepackage{etoolbox}
\makeatletter
\patchcmd{\@maketitle}{\vskip20pt}{\vskip5pt}{}{\PatchFailed}
\patchcmd{\@maketitle}{\vskip24pt}{\vskip12pt}{}{\PatchFailed}
\patchcmd{\@maketitle}{\vskip24pt}{\vskip12pt}{}{\PatchFailed}
\patchcmd{\@maketitle}{\vskip36pt}{\vskip32pt}{}{\PatchFailed}
\makeatother

\let\table\tableorg\let\endtable\endtableorg

\AtBeginDocument{\let\appendices\oldappendices\let\endappendices\oldendappendices}

\theoremstyle{plain}
\newtheorem{theorem}{Theorem}[section]
\newtheorem{lemma}[theorem]{Lemma}
\newtheorem{proposition}[theorem]{Proposition}
\newtheorem{corollary}[theorem]{Corollary}
\theoremstyle{definition}

\newtheorem{example}[theorem]{Example}
\newtheorem{assumption}{Assumption}

\newtheorem{condition}{Condition}
\theoremstyle{definition}
\newtheorem{remark}[theorem]{Remark}

\newcommand{\R}{\mathbb{R}}

\newcommand{\E}{\mathbb{E}}
\renewcommand{\P}{\mathbb{P}}
\newcommand{\Sphere}{\mathbb{S}}
\newcommand{\ind}[1]{\mathbf{1}\{#1\}}
\newcommand{\indA}[1]{\mathbf{1}_{#1}}
\newcommand{\norm}[1]{\|#1\|}
\newcommand{\opnorm}[1]{\|#1\|_{\mathrm{op}}}

\newcommand{\inner}[2]{\langle #1,#2\rangle}
\DeclareMathOperator{\dist}{dist}
\DeclareMathOperator{\diam}{diam}
\DeclareMathOperator{\sgn}{sgn}
\DeclareMathOperator{\vc}{vc}
\DeclareMathOperator{\tr}{tr}
\DeclareMathOperator{\med}{med}
\DeclareMathOperator*{\argmin}{arg\,min}

\newcommand{\dH}{\mathrm{d}_{\mathrm{H}}}

\newcommand{\TV}{\mathrm{TV}}
\newcommand{\sX}{\sigma_{X}}
\newcommand{\lvs}{\underline{\varsigma}}
\newcommand{\uvs}{\overline{\varsigma}}
\newcommand{\Tw}{\mathscr{T}}
\newcommand{\Rz}{\mathscr{R}_0}
\newcommand{\Kn}{\mathscr{K}(n,d)}

\newcommand{\thetastar}{\theta^{*}}
\newcommand{\Thetastar}{\Theta^{*}}
\newcommand{\vstar}{v_{*}}
\newcommand{\Fn}{F_n}
\newcommand{\Fpop}{F}
\newcommand{\Wcal}{\mathcal{W}}
\newcommand{\Scal}{\mathcal{S}}
\newcommand{\Ncal}{\mathcal{N}}
\newcommand{\Ecal}{\mathcal{E}}
\newcommand{\Pcal}{\mathcal{P}}

\newcommand{\Bcal}{\mathcal{B}}
\newcommand{\Ocal}{\mathcal{O}}
\newcommand{\bB}{\bar B}
\newcommand{\eps}{\varepsilon}

\newcommand{\dirder}[3]{{#1}'(#2;#3)}
\newcommand{\IF}{\mathrm{IF}}
\newcommand{\figfile}[2]{\includegraphics[width=#2]{#1}}

\allowdisplaybreaks
\hypersetup{bookmarksdepth=2}

\begin{document}

\title[Robust Phase Retrieval with Heavy-Tailed Noise]{Robust Phase Retrieval with Heavy-Tailed Noise}

\author[1]{\fnm{Zewei} \sur{Li}}

\author[1]{\fnm{Feng} \sur{Ruan}}

\author[2]{\fnm{Yichen} \sur{Zhang}}

\affil[1]{\orgdiv{Department of Statistics and Data Science}, \orgname{Northwestern University}}

\affil[2]{\orgdiv{Department of Quantitative Methods}, \orgname{Purdue University}}

\abstract{
We study robust estimation for phase retrieval with dense, heavy-tailed noise, where the empirical risk is nonsmooth and nonconvex. We show that, in contrast to the noiseless case, the population risk grows quadratically around the signal and satisfies strong metric subregularity. The empirical risk has these two properties on an annulus, that is, outside a small ball around the signal. Every stationary point of the empirical risk near the signal therefore lies in this ball, whose radius matches a local minimax lower bound up to a logarithmic factor. Further, we establish a common asymptotic linear representation for all approximate stationary points near the signal, and hence their asymptotic normality. To compute such a stationary point, we propose a tuning-free algorithm that applies prox-linear updates from a spectral initialization. We then establish a general convergence theorem for prox-linear updates under these two properties on an annulus. Although the center of the annulus is not necessarily a stationary point, the algorithm converges linearly to statistical accuracy. Finally, we consider a contamination model and show how the estimation error depends on the contamination level. Simulations and a real image reconstruction experiment support the theoretical results.
}

\keywords{Asymptotic normality, Nonsmooth nonconvex optimization, Phase retrieval, Proximal method, Quantile regression, Robust estimation}


\maketitle

\begin{bibunit}[apalike]

\section{Introduction}
\label{sec:intro}

Phase retrieval is the problem of recovering a signal from the moduli of its linear measurements. In the real-valued setting, one observes
\begin{equation}
\label{eq:model}
 y_i=\inner{X_i}{\thetastar}^2+\xi_i,\qquad i=1,\dots,n,
\end{equation}
where $\thetastar\in\R^d\setminus\{0\}$ is unknown, $X_1,\dots,X_n\in\R^d$ are random sensing vectors, and $\xi_1,\dots,\xi_n$ are random noise variables. The signal is identifiable only up to its sign, since $\thetastar$ and $-\thetastar$ give the same measurements. We therefore measure the error of an estimate $\theta$ by its distance to the \emph{signal set} $\Thetastar:=\{\thetastar,-\thetastar\}$, which is $\dist(\theta,\Thetastar)=\min_{s\in\{-1,1\}}\norm{\theta-s\thetastar}$. Applications in crystallography, diffraction imaging and optics have motivated extensive work on the statistical and computational properties of this problem \citep{Harrison93,Fienup82,ShechtmanElCoChMiSe15}.

We study phase retrieval when the noise $\xi_i$ is dense and may be heavy-tailed. By dense we mean that every measurement is observed with noise $\xi_i\neq0$. In sparse corruption models, by contrast, most measurements are exact, that is, $\xi_i=0$, and the remaining ones are replaced by arbitrary values. In imaging applications, every recorded intensity contains noise from the detector and the background. Heavy tails arise from impulsive noise, for example when X-ray radiation affects the detector in coherent X-ray imaging \citep{QianFuSiHuXi17}. We estimate the signal through the empirical risk
\begin{equation}
\label{eq:Fn}
 \Fn(\theta)=\frac1n\sum_{i=1}^n\Psi\big(y_i-\inner{X_i}{\theta}^2\big),\qquad\theta\in\R^d,
\end{equation}
where $\Psi:\R\to\R$ is a convex Lipschitz loss, such as the Huber loss or the check loss. Our leading example is the least absolute deviation (LAD) loss $\Psi(u)=|u|$ \citep{EldarMe14,DuchiRu19,DavisDrPa20}. The derivative of a Lipschitz loss is bounded, which limits the effect of large residuals and allows noise without moments, such as Cauchy noise.

The empirical risk $\Fn$ is nonconvex, since the measurements are quadratic in $\theta$. For LAD, it is also nonsmooth. Classical $M$-estimation theory describes a global minimizer of the empirical risk. However, a global minimizer of $\Fn$ cannot be computed in general, and it is not known to lie near $\Thetastar$. What an algorithm can find is a \emph{stationary point of $\Fn$}, that is, a point $\theta$ with $0\in\partial\Fn(\theta)$, where $\partial\Fn$ denotes the set-valued Clarke subdifferential. But not every stationary point is a good estimate. The origin is a stationary point of $\Fn$ for every sample, and which stationary point an algorithm returns depends on its initial point and on the sample. We therefore study all stationary points of $\Fn$ near $\pm\thetastar$ simultaneously. We then propose an algorithm, with a stopping rule, to compute such a point.

Our main results are as follows. Near $\pm\thetastar$, the population risk grows quadratically in the distance to the signal, and not linearly as in the noiseless case. The empirical risk has the same growth outside a ball around each of $\pm\thetastar$, whose radius is the local minimax rate up to a logarithmic factor. All stationary points of the empirical risk near $\pm\thetastar$ lie in these balls, and they have the same limiting normal distribution. The proposed algorithm converges linearly to statistical accuracy. Every cluster point of its iterates is a stationary point of the empirical risk near $\pm\thetastar$, and the point at which the algorithm stops has the limiting distribution of these stationary points.

\subsection{Contributions}

\paragraph{Geometry under dense noise}
We first show that, near each of $\pm\thetastar$, the population risk grows quadratically in the distance to the signal, and the norm of its subgradients grows linearly. These two properties are known as \emph{quadratic growth} and \emph{strong metric subregularity}. They require no moment of the noise. The quadratic growth differs from the noiseless and sparsely corrupted settings. In those settings, the residuals vanish at $\Thetastar$ and the risk is sharp, that is, it grows linearly, which leads to quadratic convergence of the prox-linear method \citep{DuchiRu19}. Under dense noise no residual vanishes and the risk is not sharp. Averaging the loss over the noise distribution gives quadratic growth instead.

We then study the empirical risk. Its subdifferential at a point is a set and not a single vector, and we show that this set is close to the subdifferential of the population risk in the Hausdorff distance, uniformly over $\theta$. As a consequence, the empirical risk has the two properties of the population risk, except in a ball around each of $\pm\thetastar$ of radius
\[
 r_n\asymp\frac{1}{\norm{\thetastar}}
 \Bigl(\sqrt{\frac{d\log n}{n}}+\frac{d\log n}{n}\Bigr).
\]
Inside these balls the sampling error is larger than the quadratic growth. We show that the empirical risk has a local minimizer in each of these balls, and that all its stationary points near $\pm\thetastar$ lie in them. The consistency of these stationary points therefore comes from strong metric subregularity outside the balls, and not from a minimizing property.

\paragraph{Statistical accuracy and inference}
We show that $r_n$ is the local minimax rate up to the factor $\sqrt{\log n}$. For Gaussian sensing vectors and Gaussian, Laplace or Cauchy noise with scale parameter $\sigma_\xi$, the local minimax rate for the squared error over a ball $B(\theta_0,\rho)$ is
\[
 \min\Bigl\{\rho^2,\frac{\sigma_\xi^2d}{n\norm{\theta_0}^2}\Bigr\},\quad\text{when }
 \norm{\theta_0}>0,\quad \rho\le c\min\{\norm{\theta_0},\sigma_\xi/\norm{\theta_0}\}.
\]
The lower bound holds for every noise density with finite Fisher information. The upper bound is attained by the minimizer of the empirical LAD risk over the ball.

For the LAD loss and a fixed dimension, we then derive the limiting distribution of the stationary points of $\Fn$ near $\pm\thetastar$. All these points, and all points that are stationary up to a tolerance of order $o(n^{-1/2})$, have the same asymptotic linear representation. Up to the sign, any two of them are within $o_P(n^{-1/2})$ of each other, and hence they have the same limiting normal distribution. The limiting distribution therefore does not depend on which stationary point an algorithm reaches or on the tolerance at which it stops, and the resulting confidence regions apply to the computed output. No moment of the noise is required, and the confidence regions are valid under Cauchy noise. We give a consistent estimate of the limiting covariance and a rate for the normal approximation. Under Laplace noise, the limiting covariance equals the inverse Fisher information. The classical proofs of asymptotic normality for LAD regression rely on the convexity of the empirical risk or on a minimizing property of the estimator, and they do not apply directly to the stationary points of the nonconvex risk $\Fn$. We instead derive the limiting distribution from the stationarity condition $0\in\partial\Fn(\theta)$ alone, and hence no global or local minimizer of $\Fn$ has to be computed.

\paragraph{Computation and initialization}
We propose an algorithm that computes a stationary point of $\Fn$ near $\pm\thetastar$. It starts from a spectral initialization and then applies prox-linear updates, each of which linearizes the measurements inside the loss and solves a convex problem. The algorithm is tuning-free, since the stepsize and the initial point are computed from the data. From any initial point within a constant fraction of $\norm{\thetastar}$ from the signal set $\Thetastar$, the prox-linear iterates satisfy
\[
 \dist(\theta_t,\Thetastar)\le C\{q^t\norm{\thetastar}+r_n\},\qquad t\ge0,
\]
for some $q\in(0,1)$. This result follows from a new convergence theorem for general weakly convex functions. In this theorem, the error of the iterates is measured relative to a point that is not necessarily a stationary point of the function, and quadratic growth and strong metric subregularity are required only on an annulus around this point. For the empirical risk, the point is one of $\pm\thetastar$, and we prove the two properties on an annulus with inner radius $r_n$. The theorem allows the convex problems to be solved inexactly. The algorithm stops by a rule that is computed from its iterates, and an output that meets this rule with a tolerance of order $o(n^{-1/2})$ has the limiting distribution of the stationary points.

For Gaussian sensing vectors, we show that the spectral initialization of \citet{DuchiRu19} gives the required initial point under dense noise. It estimates the direction of the signal from the responses below their median, and the norm of the signal by a one-dimensional minimization. Under dense noise every response is perturbed, and a small response does not identify a small measurement. We prove that the spectral gap on which the direction estimate relies is nevertheless positive for every noise distribution. The analysis allows the same observations to be used in all steps of the initialization, and a sample size of order $d\log n$ suffices for the initialization and the convergence.

\paragraph{Stability under contamination}
Finally, we study the case in which model \eqref{eq:model} holds only approximately. We allow the conditional distribution of $y_i$ given $X_i$ to differ from the model by at most $\zeta$ in total variation. This includes the contamination model of \citet{Huber64} for the response. We show that such a change moves the subdifferential of the population risk by at most a multiple of $\zeta\norm{\theta}$, with no moment condition on the response and no factor of the dimension. The rate of the stationary points and the convergence of the algorithm then remain valid with an additional error of order $\zeta/\norm{\thetastar}$. The algorithm does not use the value of $\zeta$.

\subsection{Related work}
\label{sec:related}

\paragraph{Noiseless and Gaussian-noise phase retrieval}
Convex relaxations \citep{CandesStVo13,CandesLi14} and nonconvex methods based on the squared loss recover the signal from Gaussian measurements. Examples include alternating minimization \citep{NetrapalliJaSa13}, Wirtinger flow \citep{CandesLiSo15,MaWaChCh20}, truncated Wirtinger flow \citep{ChenCa17} and randomized Kaczmarz \citep{TanVe19}. Analyses of the smooth landscape use gradients and Hessians to locate stationary points and establish convergence \citep{SunQuWr18,ChenChFaMa19}. For LAD with exact measurements and sparse corruptions, \citet{DuchiRu19} give a spectral initialization and establish quadratic convergence of the prox-linear method using sharpness \citep{EldarMe14}. The composite approach also applies to bilinear and low-rank sensing \citep{CharisopoulosChDaDiDiDr21,CharisopoulosDaDiDr21}. Graphical convergence of subdifferentials gives localization of empirical stationary points for the noiseless empirical risk \citep{DavisDrPa20,DavisDr22}.

\paragraph{Noisy and robust phase retrieval}
The statistical literature includes minimax analysis under Gaussian noise \citep{LecueMe15} and optimal sparse recovery under sub-exponential noise \citep{CaiLiMa16}. For sub-Gaussian sensing vectors and sub-exponential noise, \citet{PengHaLiHu24} establish linear convergence of Wirtinger flow from a spectral initialization. Median-truncated Wirtinger flow \citep{ZhangChLi18} and truncated amplitude flow \citep{WangGiEl18} use data-dependent selection of measurements. Algorithms for noisy LAD phase retrieval have been studied by \citet{QianFuSiHuXi17}. The inexact prox-linear method of \citet{ZhengMaXu23} uses adaptive stopping criteria for convex subproblems and establishes local convergence under sharpness. \citet{ZhengAyMaXu24} choose the step sizes of the subgradient method and of the inexact prox-linear method from quantiles of the absolute residuals and establish local linear convergence. Under heavy-tailed noise, \citet{ChenNg22} study least squares with truncated responses. \citet{HuangLiNe25} establish minimax rates for least squares estimators when the noise has conditional mean zero and finite moments, whereas for the LAD loss the noise is required to have median zero, with no moment condition.

\citet{ZhengXu24} study a LAD risk smoothed by convolution. They establish a benign landscape in the noiseless case, local linear convergence of gradient descent, and localization of local minima under sparse arbitrary corruptions and bounded additive errors. Their localization bounds depend on the smoothing bandwidth and the corruption and error levels. In the present paper, the LAD risk is not smoothed. Under dense noise with a density bounded above and below near zero, which includes Cauchy noise, the stationary points of the empirical risk near $\pm\thetastar$ converge to the signal set $\Thetastar$ as the sample size grows, and they have a common limiting distribution. We show how small the optimization tolerance must be for inference. These results complement the analysis of the smoothed risk.

\paragraph{Stationary points of nonconvex $M$-estimators}
For smooth losses and possibly nonconvex penalties, local stationary points can attain optimal statistical rates under suitable strong convexity and uniform deviation conditions \citep{LohWa15,Loh17,MeiBaMo18}. Linear quantile regression with nonconvex penalties in high dimensions is studied by \citet{WangWuLi12}. The work closest in spirit is \citet{WangHe24} on regularized quantile regression in high dimensions. They start from the same premise, that algorithms return first-order solutions and not global minima, and they also work directly with subgradients. Their main tool is a restricted strong convexity property of the subdifferential of the check loss, which holds for every subgradient. It requires only a lower bound on the conditional error density near zero, and hence errors without moments are allowed. The check loss is convex in the parameter, however, and their nonconvexity comes from the penalty alone. In phase retrieval the nonconvexity comes from the measurement map, and hence the analysis is local. \citet{WangHe24} pass from a particular subgradient to an arbitrary one by using the fact that at a fixed parameter value the residuals are almost surely nonzero, and hence the subdifferential is a singleton. In our setting this passage must hold uniformly in $\theta$, and for the limit theorem its error must be of smaller order than $n^{-1/2}$.

Uniform laws for subdifferentials of random functions were developed by \citet{ShapiroXu07} and \citet{Xu10}. For convex losses with smooth population risks, \citet{LamWaWuZh22} established uniform convergence of subdifferentials in multi-task learning. For weakly convex functions, \citet{Ruan26} established the reduction from subdifferential convergence to convergence of arbitrary selections and derived quantitative bounds for stochastic convex-composite objectives. Writing the derivative of a convex Lipschitz loss as a mixture of indicator functions, we obtain a uniform bound that requires no condition on the tails of the response. Apart from the asymptotic normality in \citet{Loh17}, which concerns smooth robust losses, these are rate results. A uniform bound on subdifferentials has an error of order $\sqrt{d\log n/n}$, which is too large for a limiting distribution. The present paper adds the limiting distribution of the stationary points under dense noise.

\paragraph{Prox-linear methods and error bounds}
The prox-linear scheme for compositions of a convex function with a smooth map goes back to \citet{Fletcher82} and \citet{Burke85}. Its local convergence under sharpness was established by \citet{BurkeFe95}, its global complexity by \citet{DrusvyatskiyPa19}, and its linear convergence under quadratic growth and metric subregularity by \citet{DrusvyatskiyLe18}. Ekeland's principle provides a useful link between model steps and stationarity \citep{DrusvyatskiyIoLe21}. Stochastic methods for composite and weakly convex objectives are studied by \citet{DuchiRu18} and \citet{DavisDr19}, and \citet{Xie26} adapts the proximal parameter when the weak convexity constant is unknown. For sparse and low-rank linear regression with convex empirical risk, \citet{ShenLiCaXi25} show that projected subgradient descent converges linearly to the statistical error under heavy-tailed noise.

\paragraph{Robust estimation and local asymptotics}
Convex Lipschitz losses are central to robust $M$-estimation \citep{Huber64}. Recent work on regression with heavy-tailed errors includes adaptive Huber regression \citep{SunZhFa20} and a tuning-free robust method in high dimensions \citep{WangPeBrLiWu20}. Influence functions and maximal-bias functionals quantify sensitivity to contamination \citep{DonohoLi88}. Our contamination model for the response gives a perturbation bound without a factor of the dimension, and the bound applies both to the landscape and to the initialization. The local LAD expansion is related to the asymptotic theory of absolute deviation and quantile regression \citep{Pollard91,Koenker05}. For linear quantile regression with a smoothed check loss, \citet{ChenLiZh19}, \citet{TanBaZh22} and \citet{HePaTaZh23} establish Bahadur representations and asymptotic normality in increasing dimensions.

Recently, \citet{DavisDrJiang24} established asymptotic normality and H\'{a}jek--Le Cam optimality for stochastic variational inequalities, both for sample average approximation and for the averaged iterates of the stochastic forward--backward method. In their setting the nonsmoothness enters through a constraint set, and the map inside the expectation is smooth. Their analysis also assumes a smooth localization of the solution map, and hence the solution is locally single valued and differentiable in the perturbation. Neither feature is present here. The nonsmoothness is in the loss itself, and the risk is nonconvex, with stationary points far from the signal set $\Thetastar$. The properties that we need are proved and not assumed. Our expansion is uniform over the approximate stationary points of the empirical LAD risk and handles the subgradients at zero residuals.

\subsection{Notation and organization}
We write $\norm{\cdot}$ for the Euclidean norm and $\opnorm{\cdot}$ for the operator norm. The sets $B(\theta,\rho)$ and $\bB(\theta,\rho)$ are the open and closed Euclidean balls, and $\Sphere^{d-1}$ is the unit sphere. The distance from a point to a set is $\dist(\theta,S)=\inf_{\vartheta\in S}\norm{\theta-\vartheta}$, and $\Thetastar=\{\thetastar,-\thetastar\}$ is the signal set. For nonempty sets, the Hausdorff distance is $\dH(A,B)=\max\{\sup_{a\in A}\dist(a,B),\sup_{b\in B}\dist(b,A)\}$. For a convex function $\Psi:\R\to\R$, its one-sided derivatives are denoted $\Psi'_\pm$, and $\partial\Psi(a)=[\Psi'_-(a),\Psi'_+(a)]$. The population and empirical second-moment matrices are $\Sigma=\E[XX^\top]$ and $\Sigma_n=n^{-1}\sum_iX_iX_i^\top$. Throughout, we assume $n\ge2$ and write
\[
\Kn=\sqrt{\frac{d\log n}{n}}+\frac{d\log n}{n}.
\]
The bound $\Kn\le2\sqrt{d\log n/n}$ holds whenever $n\ge d\log n$. Absolute constants are denoted by $C,c,C_0,\dots$, with values that may change between occurrences unless specified.

Section~\ref{sec:setup} introduces the model, the population risk and the subdifferential. Section~\ref{sec:population} studies the population risk near the signal set. Section~\ref{sec:empirical} studies the empirical risk and gives the rate of its stationary points, the local minimax rate and the limiting distribution. Section~\ref{sec:algorithm} analyzes the prox-linear method and its initialization, and Section~\ref{sec:misspec} shows that these results are stable under contamination. Section~\ref{sec:experiments} reports simulations and an image reconstruction experiment. The appendix contains the proofs, further inference results and computational details.

\section{Setup and variational preliminaries}
\label{sec:setup}

In this section, we state the model and the assumptions, define the population risk, and collect the facts about subdifferentials that are used in the paper.

\subsection{Model and assumptions}

Let $(X,y)$ be a random pair in $\R^d\times\R$ such that
\begin{equation}
\label{eq:model2}
  y=\inner{X}{\thetastar}^2+\xi,\qquad \thetastar\in\R^d\setminus\{0\},
\end{equation}
where the noise $\xi$ is a real random variable independent of $X$. We make the following assumptions on the loss and on the design.

\begin{assumption}
\label{ass:loss}
The loss $\Psi:\R\to\R$ is convex and $1$-Lipschitz.
\end{assumption}

\begin{assumption}
\label{ass:design}
There exists $\sX>0$ such that $\E\exp\big(\inner{X}{u}^2/\sX^2\big)\le2$, $\forall u\in\Sphere^{d-1}$.
\end{assumption}

Assumption~\ref{ass:design} states that $X$ is sub-Gaussian with parameter $\sX$, which is a standard condition on the design.

The observations $(X_i,y_i)$, $i=1,\dots,n$, are independent copies of $(X,y)$, and the empirical risk is $\Fn(\theta)=n^{-1}\sum_{i=1}^n\Psi(y_i-\inner{X_i}{\theta}^2)$ as in \eqref{eq:Fn}.
The expectation of $\Fn(\theta)$ is $\E\,\Psi(y-\inner{X}{\theta}^2)$, but this expectation may fail to exist.
For the LAD loss and Cauchy noise, for example, $\E|y-\inner{X}{\theta}^2|=\infty$ for every $\theta$.
We therefore subtract the loss at $\thetastar$ and define the population risk by
\begin{equation}
\label{eq:F}
  \Fpop(\theta):=
  \E\big[\Psi\big(y-\inner{X}{\theta}^2\big)-\Psi\big(y-\inner{X}{\thetastar}^2\big)\big],
  \qquad \theta\in\R^d.
\end{equation}
Since $\Psi$ is $1$-Lipschitz, the difference inside the expectation is bounded in absolute value by $|\inner{X}{\theta}^2-\inner{X}{\thetastar}^2|$, which has finite expectation under Assumption~\ref{ass:design}.
Hence $\Fpop$ is finite.
When $\E|\Psi(y-\inner{X}{\thetastar}^2)|=\E|\Psi(\xi)|<\infty$, the function $\Fpop$ differs from $\theta\mapsto\E\,\Psi(y-\inner{X}{\theta}^2)$ by a constant.

Under \eqref{eq:model2}, we have $y-\inner{X}{\theta}^2=\xi+W(\theta)$ with
$W(\theta):=\inner{X}{\thetastar}^2-\inner{X}{\theta}^2$.
Since $\xi$ is independent of $X$, taking the expectation over $\xi$ first gives
\begin{equation}
\label{eq:F-excess}
  \Fpop(\theta)=\E[Z(W(\theta))],
  \qquad
  Z(t):=\E[\Psi(\xi+t)-\Psi(\xi)].
\end{equation}
The function $Z$ is convex and $1$-Lipschitz, with $Z(0)=0$.

\subsection{Weakly convex functions}
\label{sec:weakly-convex}

For some losses, such as LAD, the population and empirical risks $\Fpop$ and $\Fn$ are not differentiable, and their stationary points are defined through a subdifferential.
The risks are in general not convex either, since the residuals $y-\inner{X}{\theta}^2$ are quadratic in $\theta$.
They are, however, weakly convex, as shown in Lemma~\ref{lem:structure}.
We therefore define the subdifferential for weakly convex functions.

A function $f:\R^d\to\R$ is \emph{$\rho$-weakly convex}, $\rho\ge0$, if $f_\rho:=f+\frac\rho2\norm{\cdot}^2$ is convex. For such $f$, the \emph{subdifferential} of $f$ is defined through the convex subdifferential of $f_\rho$ by
\[
\partial f(\theta):=\partial f_\rho(\theta)-\rho\theta
  =\Big\{v\in\R^d:\ f(\vartheta)\ge f(\theta)+\inner{v}{\vartheta-\theta}-\tfrac\rho2\norm{\vartheta-\theta}^2\ \ \forall\vartheta\in\R^d\Big\}.
\]
The set does not depend on the choice of $\rho$ and coincides with the Fr\'echet, limiting and Clarke subdifferentials of $f$ \citep[Chapter~8]{RockafellarWe98}.

A point $\theta$ is a \emph{stationary point} of $f$ if $0\in\partial f(\theta)$. 
The following lemma collects the properties of $\partial f$ that we use.
It involves the one-sided directional derivative of $f$ at $\theta$ in direction $u$, which is $\dirder{f}{\theta}{u}:=\lim_{s\downarrow0}s^{-1}(f(\theta+su)-f(\theta))$.
The properties follow from convex analysis and Ekeland's variational principle \citep{Rockafellar70,Ekeland74}, and the proof is given in Appendix~\ref{app:variational}.

\begin{lemma}[Variational identities]
\label{lem:wc-facts}
Let $f:\R^d\to\R$ be $\rho$-weakly convex. Then the following statements hold for all $\theta,u\in\R^d$.
\begin{enumerate}[label=(\alph*),nosep]
\item \emph{Closedness and compactness.} The set $\partial f(\theta)$ is nonempty, convex and compact, and the graph $\{(\theta,v):v\in\partial f(\theta)\}$ is closed.
\item \emph{Directional derivatives.} The directional derivative is the support function of $\partial f(\theta)$, with
\[
 \dirder{f}{\theta}{u}=\max_{v\in\partial f(\theta)}\inner{v}{u},\qquad
 \min_{v\in\partial f(\theta)}\inner{v}{u}=-\dirder{f}{\theta}{-u}.
\]
The minimum subgradient norm equals the steepest descent rate,
\[
  \dist\big(0,\partial f(\theta)\big)=\max_{\norm{u}\le1}\big(-\dirder{f}{\theta}{u}\big).
\]
\item \emph{Stationarity.} The point $\theta$ is a stationary point of $f$ if and only if $\dirder{f}{\theta}{u}\ge0$ for all $u$. In particular every local minimizer of $f$ is a stationary point of $f$.
\item \emph{Integration along a segment.} For $\theta_0,\theta_1\in\R^d$, define $h:=\theta_1-\theta_0$ and $\theta_t:=\theta_0+th$. All subgradients in $\partial f(\theta_t)$ have the same projection on $h$ for almost every $t$. Consequently,
\[
  f(\theta_1)-f(\theta_0)=\int_0^1\dirder{f}{\theta_t}{h}\,dt
  =\int_0^1\min_{v\in\partial f(\theta_t)}\inner{v}{h}\,dt .
\]
\item \emph{Approximate minimizers.} If $f$ is bounded below, $\tau>0$ and $f(\theta)\le\inf f+\tau$, then for every $\gamma>0$ there exists $\tilde\theta$ with $\norm{\tilde\theta-\theta}\le\tau/\gamma$, $f(\tilde\theta)\le f(\theta)$, and $\dist(0,\partial f(\tilde\theta))\le\gamma$.
\end{enumerate}
\end{lemma}

By part (b), the set $\partial f(\theta)$ is determined by the directional derivatives of $f$ at $\theta$, for which we give formulas in Lemma~\ref{lem:structure}.
Part (d) is used in Section~\ref{sec:empirical} to derive bounds on $\Fn$ from bounds on $\partial\Fn$.
Part (e) gives an approximately stationary point near an approximate minimizer, and it is used in the convergence analysis of Section~\ref{sec:algorithm}.

In Section~\ref{sec:empirical}, we compare $\partial\Fn(\theta)$ with $\partial\Fpop(\theta)$ in the Hausdorff distance $\dH$.
For nonempty compact convex sets $K_1,K_2$ with support functions $h_{K_j}(u):=\max_{v\in K_j}\inner{v}{u}$, we have $\dH(K_1,K_2)=\sup_{\norm{u}=1}|h_{K_1}(u)-h_{K_2}(u)|$ \citep[Lemma~1.8.14]{Schneider14}.
By Lemma~\ref{lem:wc-facts}(b), we therefore have $\dH(\partial f_1(\theta),\partial f_2(\theta))=\sup_{\norm u=1}|\dirder{f_1}{\theta}{u}-\dirder{f_2}{\theta}{u}|$ for weakly convex $f_1,f_2$.
The following lemma is a special case of \citet[Theorem~1]{Ruan26}.
It shows that, over an open set, it suffices to compare one subgradient of $f_1$ with one subgradient of $f_2$ at each point.

\begin{lemma}[Selection principle]
\label{lem:selection}
Let $f_1,f_2:\R^d\to\R$ be weakly convex, let $\Ocal\subseteq\R^d$ be open, and let $g_1,g_2:\Ocal\to\R^d$ satisfy $g_j(\theta)\in\partial f_j(\theta)$ for all $\theta\in\Ocal$, $j=1,2$. Then
\[
  \sup_{\theta\in\Ocal}\dH\big(\partial f_1(\theta),\partial f_2(\theta)\big)\le\sup_{\theta\in\Ocal}\norm{g_1(\theta)-g_2(\theta)}.
\]
\end{lemma}

\subsection{Subdifferentials and subgradients of the risks}
\label{sec:first-order}

In this subsection, we show that $\Fpop$ and $\Fn$ are weakly convex, and we give formulas for their directional derivatives and subgradients.

For $\theta\in\R^d$, we denote the residual at $\theta$ and its gradient by
\[
  r(\theta):=y-\inner{X}{\theta}^2,\qquad \nabla r(\theta)=-2\inner{X}{\theta}X,
\]
and we write $r_i(\theta)$ and $\nabla r_i(\theta)$ for the same quantities at $(X_i,y_i)$.
With this notation, $\Fn(\theta)=n^{-1}\sum_i\Psi(r_i(\theta))$ and $\Fpop(\theta)=\E[\Psi(r(\theta))-\Psi(r(\thetastar))]$.
For $a,b\in\R$, let $\Psi'(a;b):=\lim_{s\downarrow0}s^{-1}(\Psi(a+sb)-\Psi(a))=\max_{\varsigma\in\partial\Psi(a)}\varsigma b$ be the directional derivative of $\Psi$ at $a$ in direction $b$.
It equals $b\Psi'_+(a)$ if $b\ge0$ and $b\Psi'_-(a)$ if $b<0$, and it satisfies $|\Psi'(a;b)|\le|b|$.
With the right derivative $\Psi'_+$, define
\begin{equation}
\label{eq:selections}
  g(\theta):=\E\big[\Psi'_+(r(\theta))\nabla r(\theta)\big],\qquad g_n(\theta):=\frac1n\sum_{i=1}^n\Psi'_+(r_i(\theta))\nabla r_i(\theta).
\end{equation}
Part (iii) of the following lemma shows that $g(\theta)$ and $g_n(\theta)$ are subgradients of $\Fpop$ and $\Fn$ at $\theta$.
Part (iv) concerns the function
\[
  \Fn(\theta;\theta'):=\frac1n\sum_{i=1}^n
  \Psi\big(r_i(\theta')+
  \inner{\nabla r_i(\theta')}{\theta-\theta'}\big),
\]
which is obtained from $\Fn$ by linearizing each residual at $\theta'\in\R^d$.
It is convex in $\theta$, and we call it the model of $\Fn$ at $\theta'$.

\begin{lemma}[Structure of the risks]
\label{lem:structure}
Let Assumption~\ref{ass:loss} hold and $\E\norm{X}^2<\infty$.
\begin{enumerate}[label=(\roman*),nosep]
\item The population risk $\Fpop$ is finite and $2\opnorm{\Sigma}$-weakly convex. The empirical risk $\Fn$ is $2\opnorm{\Sigma_n}$-weakly convex.
\item For all $\theta,u\in\R^d$,
\[
  \dirder{\Fpop}{\theta}{u}=\E\big[\Psi'\big(r(\theta);\inner{\nabla r(\theta)}{u}\big)\big],\qquad
  \dirder{\Fn}{\theta}{u}=\frac1n\sum_{i=1}^n\Psi'\big(r_i(\theta);\inner{\nabla r_i(\theta)}{u}\big).
\]
\item For every $\theta$, $g(\theta)\in\partial\Fpop(\theta)$ and $g_n(\theta)\in\partial\Fn(\theta)$. Moreover
\begin{equation}
\label{eq:subdiff-Fn}
  \partial\Fn(\theta)=\Big\{\frac1n\sum_{i=1}^n \varsigma_i\nabla r_i(\theta):\ \varsigma_i\in\partial\Psi(r_i(\theta)),\ i=1,\dots,n\Big\}.
\end{equation}
\item For all $\theta,\theta'\in\R^d$, $|\Fn(\theta;\theta')-\Fn(\theta)|\le \opnorm{\Sigma_n}\norm{\theta-\theta'}^2$.
\end{enumerate}
\end{lemma}

By \eqref{eq:subdiff-Fn}, a subgradient of $\Fn$ at $\theta$ is obtained by choosing a slope $\varsigma_i\in\partial\Psi(r_i(\theta))$ for each observation.
Hence $\partial\Fn(\theta)$ may contain more than one subgradient.
For the LAD loss, this is the case whenever a residual $r_i(\theta)$ vanishes and $\nabla r_i(\theta)\ne0$, since $\partial\Psi(0)=[-1,1]$.
At $\theta=0$, we have $\nabla r_i(0)=0$ for all $i$, and hence $\partial\Fn(0)=\{0\}$.
The origin is therefore a stationary point of $\Fn$ for every sample, and the results below concern neighborhoods of $\pm\thetastar$.

\section{The population landscape}
\label{sec:population}

In this section, we first state two assumptions, one on the loss and the noise and one on the design.
We then derive lower and upper bounds on the population risk $\Fpop$ and on its subgradients near $\pm\thetastar$.
Assumptions~\ref{ass:loss} and~\ref{ass:design} were sufficient to define the risks and their subdifferentials in Section~\ref{sec:setup}, whereas the two assumptions of this section concern the behavior of $\Fpop$ near $\pm\thetastar$.

\subsection{Assumptions and examples}
\label{sec:pop-assumptions}

Recall from \eqref{eq:F-excess} that $\Fpop(\theta)=\E[Z(W(\theta))]$, where $W(\theta)=\inner{X}{\thetastar}^2-\inner{X}{\theta}^2$ and $Z(t)=\E[\Psi(\xi+t)-\Psi(\xi)]$.
The loss and the noise enter $\Fpop$ only through the function $Z$.
We assume that $Z$ is bounded below and above by quadratic functions near zero.

\begin{assumption}
\label{ass:loss-noise}
There exist constants $\Tw>0$ and $0<\lvs\le\uvs<\infty$ such that
\begin{equation}
\label{eq:Z-bounds}
  \lvs\,t^2\le Z(t)\le\uvs\,t^2\qquad\text{for all }|t|\le\Tw .
\end{equation}
\end{assumption}

Assumption~\ref{ass:loss-noise} restricts $Z$ on the interval $[-\Tw,\Tw]$ only, and it involves no moment of $\xi$.
The lower bound in \eqref{eq:Z-bounds} implies that $\pm\thetastar$ are global minimizers of $\Fpop$.
Indeed, $Z$ is convex with $Z(0)=0$, and $Z\ge0$ on $[-\Tw,\Tw]$ by \eqref{eq:Z-bounds}.
Hence $Z\ge0$ on $\R$, and $\Fpop(\theta)=\E[Z(W(\theta))]\ge0=\Fpop(\pm\thetastar)$ for every $\theta$.
The upper bound in \eqref{eq:Z-bounds} excludes noiseless measurements.
For $\xi=0$ and the LAD loss, $Z(t)=|t|$, which is not bounded by a multiple of $t^2$ near zero.

\begin{example}[Absolute deviation]
\label{ex:lad}
Let $\Psi(u)=|u|$. If $\xi$ has median zero and a density $f_\xi$, then $
 Z(t)=
  2\int_0^{|t|}(|t|-u)f_\xi(-\sgn(t)u)\,du$.
Thus \eqref{eq:Z-bounds} holds with $\lvs=\operatorname*{ess\,inf}_{|u|\le\Tw}f_\xi(u)$ and $\uvs=\operatorname*{ess\,sup}_{|u|\le\Tw}f_\xi(u)$, provided $0<\lvs\le\uvs<\infty$.
This condition concerns the density on $[-\Tw,\Tw]$ only, and it holds for the Cauchy distribution and other heavy-tailed distributions.
\end{example}

\begin{example}[Check loss]
\label{ex:check}
For $\alpha\in(0,1)$, let $\Psi_\alpha(u)=u(\alpha-\ind{u<0})$ be the check loss, for which $Z'(s)=\alpha-\P(\xi<-s)$. If $\xi$ has $\alpha$-quantile zero and a density $f_\xi$, then \eqref{eq:Z-bounds} holds with $\lvs=\frac12\operatorname*{ess\,inf}_{|u|\le\Tw}f_\xi(u)$ and $\uvs=\frac12\operatorname*{ess\,sup}_{|u|\le\Tw}f_\xi(u)$, provided $0<\lvs\le\uvs<\infty$.
\end{example}

The check loss is the loss of quantile regression \citep{Koenker05,WangWuLi12,TanWaZh22}, and $\Psi_{1/2}(u)=|u|/2$.
When $\xi$ has $\alpha$-quantile zero, $\inner{X}{\thetastar}^2$ is the conditional $\alpha$-quantile of $y$ given $X$.
The next assumption concerns the design.

\begin{assumption}
\label{ass:ident}
There exists $\lambda>0$ such that
$\E\big[\inner{X}{\thetastar}^2\inner{X}{u}^2\big]\ge\lambda\sX^4\norm{\thetastar}^2$, $\forall u\in\Sphere^{d-1}$.
\end{assumption}

Assumption~\ref{ass:ident} is the condition on the design under which $\Fpop$ grows in every direction around $\pm\thetastar$.
It holds for $X\sim N(0,I_d)$, since then $\E[\inner{X}{\thetastar}^2\inner{X}{u}^2]=\norm{\thetastar}^2+2\inner{u}{\thetastar}^2\ge\norm{\thetastar}^2$.
It is weaker than the stability condition of \citet[Assumption~A1]{DuchiRu19}, which requires $\P(\min\{|\inner{X}{u}|,|\inner{X}{v}|\}\ge\kappa_{\rm st})\ge p_0$ for some $\kappa_{\rm st},p_0>0$ and all $u,v\in\Sphere^{d-1}$.
Both conditions require that the distribution of $X$ has mass in all directions.
The stability condition requires this for every pair $(u,v)$, whereas Assumption~\ref{ass:ident} requires it only when $v$ is the direction of $\thetastar$.
The stability condition with $v=\thetastar/\norm{\thetastar}$ implies Assumption~\ref{ass:ident} with $\lambda=\kappa_{\rm st}^4p_0/\sX^4$.

\subsection{Quadratic growth and strong metric subregularity}
\label{sec:pop-qg}

In this subsection, we show that $\Fpop$ grows quadratically around $\pm\thetastar$ and that the norm of its subgradients grows linearly.
These two properties are known as \emph{quadratic growth} and \emph{strong metric subregularity} \citep[Section~3I]{DontchevRo14}, and they are the standard conditions for linear convergence of proximal methods \citep{DrusvyatskiyLe18}.

Quadratic growth is weaker than the growth of the risk without noise.
For noiseless measurements, the LAD risk grows at least linearly in the distance $\dist(\theta,\Thetastar)$ to the signal set $\Thetastar=\{\thetastar,-\thetastar\}$.
This property is called \emph{sharpness}, and \citet{DuchiRu19} derive quadratic convergence of the prox-linear method from it.
Under Assumption~\ref{ass:loss-noise}, the population risk is not sharp, since part (iii) of the following theorem bounds $\Fpop(\theta)-\Fpop(\thetastar)$ from above by a multiple of $\norm{\theta-\thetastar}^2$.
Quadratic growth is therefore the correct order, and it leads to linear convergence of the prox-linear method in Section~\ref{sec:algorithm}.

\begin{theorem}[Quadratic growth and strong metric subregularity of $\Fpop$]
\label{thm:population}
Let Assumptions~\ref{ass:loss}--\ref{ass:ident} hold.
There exist constants $\mu,\bar\mu>0$ and $\Rz\in(0,1)$ such that the following statements hold for each $s\in\{-1,1\}$ and every $\theta$ with $\norm{\theta-s\thetastar}\le\Rz\norm{\thetastar}$, where $\delta:=\theta-s\thetastar$.
\begin{enumerate}[label=(\roman*),nosep]
\item \emph{Quadratic growth.} The population risk satisfies
\begin{equation}
\label{eq:pop-qg}
  \Fpop(\theta)-\Fpop(s\thetastar)\ge2\mu\norm{\delta}^2 .
\end{equation}
\item \emph{Strong metric subregularity.} The subdifferential of $\Fpop$ satisfies
\begin{equation}
\label{eq:pop-msr}
  \min_{v\in\partial\Fpop(\theta)}\inner{v}{\delta}\ge\mu\norm{\delta}^2
  \qquad\text{and hence}\qquad
  \dist\big(0,\partial\Fpop(\theta)\big)\ge\mu\norm{\delta}.
\end{equation}
\item \emph{Upper bounds.} The population risk and its subgradients satisfy
\begin{equation}
\label{eq:pop-upper}
  \Fpop(\theta)-\Fpop(s\thetastar)\le\bar\mu\norm{\delta}^2
  \qquad\text{and}\qquad
  \sup_{v\in\partial\Fpop(\theta)}\norm{v}\le\bar\mu\norm{\delta}.
\end{equation}
\end{enumerate}
\end{theorem}

Theorem~\ref{thm:population} holds with the constants
\[
  \mu:=\lvs\lambda\sX^4\norm{\thetastar}^2,\quad
  \bar\mu:=102\Big(\uvs+\frac{1}{\Tw}\Big)\sX^4\norm{\thetastar}^2,\quad
  \Rz:=\frac{\lambda}{81}\min\Big\{\frac{\Tw}{\Tw+\sX^2\norm{\thetastar}^2},\ \frac{\lvs}{\uvs+1/\Tw}\Big\},
\]
where $\lvs$, $\uvs$ and $\Tw$ are the constants of Assumption~\ref{ass:loss-noise} and $\lambda$ is the constant of Assumption~\ref{ass:ident}.
We use these values of $\mu$, $\bar\mu$ and $\Rz$ in the rest of the paper.
They are sufficient for the proofs and are not optimized, and the algorithm of Section~\ref{sec:algorithm} does not use them.
The constant $\mu$ depends on the loss and the noise only through $\lvs$.
For LAD, $\lvs$ is a lower bound on the noise density on $[-\Tw,\Tw]$ by Example~\ref{ex:lad}, and no moment of the noise is required.

By part (ii), for each $s\in\{-1,1\}$, the point $s\thetastar$ is the only stationary point of $\Fpop$ in the ball $\bB(s\thetastar,\Rz\norm{\thetastar})$.

The proof is given in Appendix~\ref{app:population}.
Its key step is the identity $\Fpop(\theta)=\E[Z(W(\theta))]$ in \eqref{eq:F-excess}.
After the expectation over the noise is taken, the loss $\Psi$, which may be nonsmooth, enters only through the deterministic function $Z$, and $Z$ has the quadratic lower bound $\lvs t^2$ on $[-\Tw,\Tw]$.
The lower bounds in parts (i) and (ii) then follow from a lower bound on $\E[W(\theta)^2]$, which Assumption~\ref{ass:ident} provides.

\section{The empirical landscape and the rate of stationary points}
\label{sec:empirical}

In this section, we study the empirical risk $\Fn$ near $\pm\thetastar$.
In Section~\ref{sec:uniform}, we show that $\partial\Fn(\theta)$ is close to $\partial\Fpop(\theta)$ for all $\theta$ simultaneously.
In Section~\ref{sec:annular-two-properties}, we show that the quadratic growth and the strong metric subregularity of the population risk in Theorem~\ref{thm:population} also hold for $\Fn$, except in a ball around each of $\pm\thetastar$ of radius of order $\sqrt{d\log n/n}$.
In Section~\ref{sec:rate}, we show that every stationary point of $\Fn$ near $\pm\thetastar$ lies in one of these balls, and that their radius is the local minimax rate up to the factor $\sqrt{\log n}$.
In Section~\ref{sec:inference}, we derive the limiting distribution of these stationary points.

\subsection{Uniform convergence of subdifferentials}
\label{sec:uniform}

The stationary points of $\Fn$ are defined through its subdifferential.
We therefore compare $\partial\Fn(\theta)$ with $\partial\Fpop(\theta)$.
For a smooth risk, these two objects are gradients, and one bounds the norm of their difference.
Here they are sets, and we measure their difference by the Hausdorff distance $\dH$.
Theorem~\ref{thm:uniform} bounds $\dH(\partial\Fn(\theta),\partial\Fpop(\theta))$ for all $\theta\in\R^d$ simultaneously.
The bound is obtained in two steps.

The first step replaces each of the two sets by one of its elements.
By Lemma~\ref{lem:selection}, it suffices to bound $\norm{g_n(\theta)-g(\theta)}$ uniformly over open sets of $\theta$, where $g_n$ and $g$ are the subgradients defined in \eqref{eq:selections} through the right derivative $\Psi'_+$.

The second step bounds $\norm{g_n(\theta)-g(\theta)}$.
The function $\Psi'_+$ may be discontinuous.
For the LAD loss, for example, $\Psi'_+(a)=2\,\ind{a\ge0}-1$.
We therefore write $\Psi'_+$ as a mixture of indicator functions.
Since $\Psi$ is convex and $1$-Lipschitz, $\Psi'_+$ is nondecreasing, right-continuous and takes values in $[-1,1]$.
Let $\nu$ be the measure on $\R$ with $\nu((a,b])=\Psi'_+(b)-\Psi'_+(a)$ for $a<b$, and write $\Psi'_+(-\infty):=\lim_{a\to-\infty}\Psi'_+(a)$.
Then
\[
  \Psi'_+(a)=\Psi'_+(-\infty)+\int\ind{a\ge t}\,\nu(dt),\qquad a\in\R.
\]
For a Borel set $A\subseteq\R^d\times\R$, define
\begin{equation}
\label{eq:MnA}
  M_n(A):=\frac1n\sum_{i=1}^n
  \indA{A}(X_i,y_i)\,X_iX_i^\top,
  \qquad
  M(A):=\E\big[\indA{A}(X,y)\,XX^\top\big].
\end{equation}
Substituting the representation of $\Psi'_+$ into \eqref{eq:selections} gives
\begin{equation}
\label{eq:mixture}
  g_n(\theta)-g(\theta)
  =-2\Big[
  \Psi'_+(-\infty)\big(\Sigma_n-\Sigma\big)
  +\int\big(M_n(A_{\theta,t})-M(A_{\theta,t})\big)\,\nu(dt)
  \Big]\theta,
\end{equation}
where $A_{\theta,t}:=\{(x,y'):y'-\inner{x}{\theta}^2\ge t\}$.
Let $\Wcal:=\{A_{\theta,t}:\theta\in\R^d,t\in\R\}$.
Letting $t\to-\infty$ in $M_n(A_{\theta,t})-M(A_{\theta,t})$ gives $\opnorm{\Sigma_n-\Sigma}\le\sup_{A\in\Wcal}\opnorm{M_n(A)-M(A)}$.
Since $|\Psi'_+(-\infty)|\le1$ and $\nu(\R)\le2$, it follows from \eqref{eq:mixture} that
\[
  \norm{g_n(\theta)-g(\theta)}
  \le6\norm{\theta}
  \sup_{A\in\Wcal}\opnorm{M_n(A)-M(A)}.
\]
The supremum on the right-hand side does not depend on the loss.
It is taken over the class $\Wcal$, which has Vapnik--\v{C}ervonenkis dimension at most $16d$ by Lemma~\ref{lem:vc}, since membership in $A_{\theta,t}$ is determined by the sign of a polynomial of degree two in $(\theta,t)$.
The following lemma bounds such a supremum for a general class of finite VC dimension.
It is based on the empirical process bound of \citet[Theorem~9]{Ruan26}.

\begin{lemma}[Uniform covariance deviation over a VC class]
\label{lem:uniform-cov}
Let $(X_i,y_i)_{i\le n}$ be independent copies of
$(X,y)$ with $X$ satisfying Assumption~\ref{ass:design}.
Suppose the class
$\Wcal=\{\{z:q(a;z)\ge t\}:a\in\R^d,t\in\R\}$
has VC dimension at most $V\ge1$, with $q(a;\cdot)$
Borel measurable and $q(\cdot;z)$ continuous.
Assume $\Wcal$ contains a countable subclass $\Wcal_0$
such that every $\indA{A}$, $A\in\Wcal$, is a pointwise
limit of a sequence in $\{\indA{A'}:A'\in\Wcal_0\}$.
There is an absolute constant $C_0$ such that, with
probability at least $1-n^{-d}$,
\[
  \sup_{A\in\Wcal}\opnorm{M_n(A)-M(A)}
  \le C_0\,\sX^2
  \Bigg(
    \sqrt{\frac{(V+d)\log n}{n}}
    +\frac{(V+d)\log n}{n}
  \Bigg).
\]
\end{lemma}

For the class $\Wcal=\{A_{\theta,t}\}$, the countable subclass required in Lemma~\ref{lem:uniform-cov} is given in Lemma~\ref{lem:countable}.
Lemma~\ref{lem:uniform-cov} with $V=16d$ and the two steps above give the following theorem.

\begin{theorem}[Uniform convergence of subdifferentials]
\label{thm:uniform}
Suppose Assumptions~\ref{ass:loss} and~\ref{ass:design} hold.
There is an absolute constant $C_1$ such that, with probability
at least $1-n^{-d}$, simultaneously for all $\theta\in\R^d$,
\begin{equation}
\label{eq:uniform}
  \dH\big(\partial\Fn(\theta),\partial\Fpop(\theta)\big)
  \le C_1\,\sX^2\,\norm{\theta}\,\Kn,
  \qquad
  \opnorm{\Sigma_n-\Sigma}\le C_1\sX^2\,\Kn,
\end{equation}
where $\Kn=\sqrt{d\log n/n}+d\log n/n$.
\end{theorem}

The bound \eqref{eq:uniform} holds for all $\theta$ on one event.
It therefore applies at points that depend on the sample, such as the stationary points of $\Fn$ and the iterates of the algorithm in Section~\ref{sec:algorithm}.
For the LAD loss, \citet[Corollary~1]{Ruan26} establishes uniform convergence of subdifferentials in the Hausdorff distance over each fixed ball.
The representation \eqref{eq:mixture} extends this result to every convex Lipschitz loss, with no further condition on $\Psi'_+$.
The resulting bound requires no moment condition on the response, and hence it holds under heavy-tailed noise.

\subsection{Annular quadratic growth and strong metric subregularity}\label{sec:annular-two-properties}

In this subsection, we show that the two properties of $\Fpop$ in Theorem~\ref{thm:population} also hold for $\Fn$ around $s\thetastar$, $s\in\{-1,1\}$, at all points whose distance to $s\thetastar$ is at least a radius $r_n$ of order $\Kn/\norm{\thetastar}$.

Let $\Ecal_n$ denote the event of Theorem~\ref{thm:uniform}, on which \eqref{eq:uniform} holds for all $\theta$.
On $\Ecal_n$, every $\theta$ with $\norm{\theta}\le2\norm{\thetastar}$ satisfies $\dH(\partial\Fn(\theta),\partial\Fpop(\theta))\le\eps_n$, where
\[
  \eps_n:=2C_1\sX^2\norm{\thetastar}\,\Kn.
\]
For $\theta$ in the ball $\bB(s\thetastar,\Rz\norm{\thetastar})$, every subgradient of $\Fpop$ at $\theta$ has norm at least $\mu\norm{\theta-s\thetastar}$ by Theorem~\ref{thm:population}(ii).
This lower bound exceeds the error $\eps_n$ only when $\norm{\theta-s\thetastar}>\eps_n/\mu$.
For this reason, we establish the two properties for $\Fn$ only outside a ball around $s\thetastar$, whose radius we take to be
\[
  r_n:=\frac{4\eps_n}{\mu}=\frac{8C_1}{\lvs\lambda\sX^2}\cdot\frac{\Kn}{\norm{\thetastar}}.
\]
The two properties are then called \emph{annular}, since they hold on the set $r_n\le\norm{\theta-s\thetastar}\le\Rz\norm{\thetastar}$.

\begin{theorem}[Annular quadratic growth and strong metric subregularity of $\Fn$]
\label{thm:landscape}
Let Assumptions~\ref{ass:loss}--\ref{ass:ident} hold. On the event $\Ecal_n$, which has probability at least $1-n^{-d}$, the following statements hold for both $s\in\{-1,1\}$, with $\delta:=\theta-s\thetastar$.
\begin{enumerate}[label=(\roman*),nosep]
\item For every $\theta$ with $\norm{\delta}\le\Rz\norm{\thetastar}$ and every $v\in\partial\Fn(\theta)$,
\[
  \mu\norm{\delta}^2-\eps_n\norm{\delta}\ \le\ \inner{v}{\delta}\ \le\ \bar\mu\norm{\delta}^2+\eps_n\norm{\delta}.
\]
\item \emph{Annular strong metric subregularity.} For every $\theta$ with $r_n\le\norm{\delta}\le\Rz\norm{\thetastar}$,
\[
  \dist\big(0,\partial\Fn(\theta)\big)\ge\frac{\mu}{2}\norm{\delta}.
\]
\item \emph{Annular quadratic growth.} For every $\theta$ with $r_n\le\norm{\delta}\le\Rz\norm{\thetastar}$,
\[
  \Fn(\theta)-\Fn(s\thetastar)\ge\frac{\mu}{4}\norm{\delta}^2,
\]
and for every $\theta$ with $\norm{\delta}\le\Rz\norm{\thetastar}$, $\Fn(\theta)-\Fn(s\thetastar)\le\frac{\bar\mu}{2}\norm{\delta}^2+\eps_n\norm{\delta}$.
\end{enumerate}
\end{theorem}

The proof is given in Appendix~\ref{app:empirical}.
Its key step is part (i), which adds the error $\eps_n$ of Theorem~\ref{thm:uniform} to the bounds on the subgradients of $\Fpop$ in Theorem~\ref{thm:population}.
Parts (ii) and (iii) follow from part (i), since the additional term $\eps_n\norm{\delta}$ is at most $\mu\norm{\delta}^2/4$ when $\norm{\delta}\ge r_n$.
The lower bound in (i) is similar to the restricted strong convexity condition of \citet{WangHe24} for high-dimensional quantile regression, in which the additional term involves the $\ell_1$ norm.

\subsection{Statistical rate of local stationary points}
\label{sec:rate}

In this subsection, we bound the distance from the stationary points of $\Fn$ near $\pm\thetastar$ to the signal set $\Thetastar$.
We then show that no estimator improves on this bound by more than the factor $\sqrt{\log n}$.

The signal is identified only up to its sign, and hence we consider neighborhoods of both points of the signal set $\Thetastar=\{\thetastar,-\thetastar\}$.
By Theorem~\ref{thm:population}, the population risk $\Fpop$ has quadratic growth and strong metric subregularity on the ball of radius $\Rz\norm{\thetastar}$ around each of $\pm\thetastar$.
We call the union of these two balls the \emph{basin} and denote it by
\[
  \Ncal_{\Rz}:=\big\{\theta\in\R^d:\dist(\theta,\Thetastar)\le\Rz\norm{\thetastar}\big\}.
\]
Let $\Scal_n:=\{\theta:0\in\partial\Fn(\theta)\}$ be the set of stationary points of $\Fn$.
By Theorem~\ref{thm:landscape}(ii), $\Fn$ has no stationary point $\theta$ with $r_n\le\norm{\theta-s\thetastar}\le\Rz\norm{\thetastar}$.
The consistency of the stationary points of $\Fn$ in the basin therefore comes from strong metric subregularity on the annulus, and not from a minimizing property.
The following theorem improves the radius $r_n$ to $\eps_n/\mu=r_n/4$ and shows that stationary points exist in the basin.

\begin{theorem}[Rate of local stationary points]
\label{thm:rate}
Let Assumptions~\ref{ass:loss}--\ref{ass:ident} hold and suppose $r_n<\Rz\norm{\thetastar}$. On the event $\Ecal_n$, the following statements hold.
\begin{enumerate}[label=(\roman*),nosep]
\item For each $s\in\{-1,1\}$, every minimizer of $\Fn$ over $\bB(s\thetastar,\Rz\norm{\thetastar})$ lies in $B(s\thetastar,r_n)$ and is a local minimizer of $\Fn$. In particular, $\Scal_n\cap B(s\thetastar,r_n)\ne\emptyset$.
\item The stationary points of $\Fn$ in the basin satisfy
\begin{equation}
\label{eq:rate}
  \sup_{\hat\theta\in\Scal_n\cap\Ncal_{\Rz}}\dist(\hat\theta,\Thetastar)\le\frac{\eps_n}{\mu}=\frac{2C_1}{\lvs\lambda\sX^2}\cdot\frac{\Kn}{\norm{\thetastar}}.
\end{equation}
\end{enumerate}
\end{theorem}

The proof is given in Appendix~\ref{app:empirical}.
For part (ii), taking $v=0$ in Theorem~\ref{thm:landscape}(i) gives $\mu\norm{\delta}^2\le\eps_n\norm{\delta}$ at every stationary point of $\Fn$ in the basin.
The bound \eqref{eq:rate} holds for all stationary points of $\Fn$ in the basin simultaneously, whether or not they are local minimizers.
It therefore applies to the output of any algorithm that returns a stationary point in the basin.
The restriction to the basin cannot be removed, since the origin is a stationary point of $\Fn$ for every sample.
The condition $r_n<\Rz\norm{\thetastar}$ holds when $n\ge Cd\log n$ for a constant $C$ that does not depend on $n$ and $d$.

We next give a lower bound that holds for every estimator, and we compare it with \eqref{eq:rate}.
The lower bound is stated for a noise density $f_\xi$ with $\sqrt{f_\xi}\in H^1(\R)$, where $H^1(\R):=\{f\in L^2(\R):f'\in L^2(\R)\}$ and $f'$ is the weak derivative.
The Fisher information is
\[
  I_\xi:=4\int_\R\big|(\sqrt{f_\xi})'(u)\big|^2du.
\]
For $\theta\in\R^d$, let $P_\theta$ be the distribution of $(X,\inner{X}{\theta}^2+\xi)$, and let $\E_\theta$ denote expectation when $(X_i,y_i)_{i\le n}$ are independent with distribution $P_\theta$.

\begin{proposition}[Local minimax lower bound]
\label{prop:lower}
Suppose that $X$ satisfies Assumption~\ref{ass:design} and that $\xi$ is independent of $X$ with a density $f_\xi$ such that $\sqrt{f_\xi}\in H^1(\R)$ and $0<I_\xi<\infty$.
Let $\theta_0\ne0$ and $0<\rho\le\norm{\theta_0}/4$. Then
\begin{equation}
\label{eq:minimax-lower}
  \inf_{\tilde\theta}\sup_{\theta\in\bB(\theta_0,\rho)}
  \E_\theta\dist(\tilde\theta,\{\pm\theta\})
  \ge\frac{4}{25}\min\Bigl\{
  \rho,\frac{1}{\sqrt{I_\xi}\sX^2\norm{\theta_0}}
  \sqrt{\frac dn}\Bigr\},
\end{equation}
where the infimum is over all estimators $\tilde\theta$ based on $(X_i,y_i)_{i\le n}$.
\end{proposition}

The proof is given in Appendix~\ref{app:minimax}.
The quantities $I_\xi$, $\sX^2$ and $\norm{\theta_0}$ in \eqref{eq:minimax-lower} come from one inequality.
With $h^2(P,Q):=\int(\sqrt{dP}-\sqrt{dQ})^2$ the squared Hellinger distance, every $\theta,\theta'\in\R^d$ satisfy
\[
  h^2(P_\theta,P_{\theta'})
  \le\frac{I_\xi}{4}\,\E\big[\inner{X}{\theta-\theta'}^2\inner{X}{\theta+\theta'}^2\big]
  \le\frac{I_\xi\sX^4}{4}\norm{\theta-\theta'}^2\norm{\theta+\theta'}^2 .
\]
For $\theta$ and $\theta'$ near $\theta_0$, the right-hand side is of order $I_\xi\sX^4\norm{\theta_0}^2\norm{\theta-\theta'}^2$.
Two parameters at a given distance are therefore easier to distinguish when $\norm{\theta_0}$ is larger, which gives the factor $1/\norm{\theta_0}$ in \eqref{eq:minimax-lower}.
The noise enters only through $I_\xi$.
Since $I_\xi$ is finite for the Cauchy density, the bound requires no moment of the noise.

We now compare \eqref{eq:minimax-lower} with the upper bound \eqref{eq:rate} for LAD.
For Gaussian, Laplace and Cauchy noise of scale $\sigma_\xi$, Example~\ref{ex:lad} with $\Tw=\sigma_\xi$ gives $1/\lvs\asymp\sigma_\xi$, and $I_\xi\asymp\sigma_\xi^{-2}$.
For $n\ge d\log n$, the upper bound \eqref{eq:rate} is then of order $\sigma_\xi\sqrt{d\log n/n}/(\lambda\sX^2\norm{\thetastar})$.
When $\rho$ is not smaller than the second term of the minimum, the lower bound \eqref{eq:minimax-lower} is of order $\sigma_\xi\sqrt{d/n}/(\sX^2\norm{\theta_0})$.
The two bounds differ by the factor $\sqrt{\log n}/\lambda$, where $\sqrt{\log n}$ comes from the uniform bound of Theorem~\ref{thm:uniform}.
Up to this factor, no estimator has a smaller error than the stationary points of $\Fn$ in the basin.

For $X\sim N(0,I_d)$, the factor $\sqrt{\log n}$ can be removed for the mean squared error.
By Jensen's inequality, the square of \eqref{eq:minimax-lower} is a lower bound for the mean squared error.
The following corollary shows that the minimizer of the empirical LAD risk over $\bB(\theta_0,\rho)$ attains this lower bound up to a constant.

\begin{corollary}[Local minimax rate]
\label{cor:minimax}
Let $X\sim N(0,I_d)$ and let $\xi$ be independent of $X$ with the Gaussian $N(0,\sigma_\xi^2)$, Laplace$(0,\sigma_\xi)$ or Cauchy$(0,\sigma_\xi)$ distribution, $\sigma_\xi>0$.
There are absolute constants $c,C>0$ such that, whenever $\theta_0\ne0$ and $0<\rho\le c\min\{\norm{\theta_0},\sigma_\xi/\norm{\theta_0}\}$,
\[
  c\min\Bigl\{\rho^2,\frac{\sigma_\xi^2d}
  {n\norm{\theta_0}^2}\Bigr\}
  \le\inf_{\tilde\theta}
  \sup_{\theta\in\bB(\theta_0,\rho)}
  \E_\theta\dist^2(\tilde\theta,\{\pm\theta\})
  \le C\min\Bigl\{\rho^2,\frac{\sigma_\xi^2d}
  {n\norm{\theta_0}^2}\Bigr\}.
\]
\end{corollary}

\subsection{Asymptotic distribution and inference}
\label{sec:inference}

In this subsection, we take the LAD loss $\Psi(u)=|u|$ and derive the limiting distribution of the stationary points of $\Fn$ in the basin $\Ncal_{\Rz}$ of Section~\ref{sec:rate}, that is, the set of points within distance $\Rz\norm{\thetastar}$ of the signal set $\Thetastar$.
The dimension $d$ is fixed and $n\to\infty$.

The rate in Theorem~\ref{thm:rate} rests on the uniform bound of Theorem~\ref{thm:uniform}, which in turn is based on the bounds of \citet{Ruan26}.
This tool does not extend directly to limiting distributions.
The reason is that the bound of Theorem~\ref{thm:uniform} holds uniformly over all $\theta$, and its size, of order $\sqrt{\log n/n}$, does not decrease when $\theta$ is restricted to a small neighborhood of $\thetastar$.
It therefore cannot separate the term of order $n^{-1/2}$ that determines the limiting distribution from the remainder.
The classical analysis of LAD regression \citep{Pollard91} obtains the limiting distribution from the convexity of the empirical risk, which is not available here.
Without convexity, the theory of $M$-estimators applies to an estimator that minimizes the empirical risk or that solves an estimating equation.
A stationary point of $\Fn$ is not necessarily a minimizer, and the condition $0\in\partial\Fn(\theta)$ that defines it is an inclusion and not an equation.
We instead derive the limiting distribution from this inclusion alone.

The algorithm that we propose in Section~\ref{sec:algorithm} stops after finitely many iterations, and the point at which it stops is not an exact stationary point.
We therefore state the result for \emph{approximate stationary points}.
For $\eta\ge0$, a point $\theta$ is called \emph{$\eta$-stationary} if $\dist(0,\partial\Fn(\theta))\le\eta$, that is, if $\Fn$ has a subgradient of norm at most $\eta$ at $\theta$.
Let $\eta_n\ge0$ be a deterministic sequence, and let
\[
 \Scal_n(\eta_n):=\{\theta\in\Ncal_{\Rz}:\dist(0,\partial\Fn(\theta))\le\eta_n\}
\]
be the set of $\eta_n$-stationary points in the basin.
The sequence $\eta_n$ represents the tolerance at which the algorithm is stopped at sample size $n$, and $\eta_n=0$ gives the exact stationary points $\Scal_n\cap\Ncal_{\Rz}$ of Theorem~\ref{thm:rate}.
The rate of Theorem~\ref{thm:rate} extends to approximate stationary points.
On $\Ecal_n$, Theorem~\ref{thm:landscape}(i) gives, for every $\hat\theta\in\Scal_n(\eta_n)$,
\begin{equation}
\label{eq:approx-rate}
  \dist(\hat\theta,\Thetastar)
  \le\frac{\eps_n+\eta_n}{\mu}.
\end{equation}
A tolerance $\eta_n$ of the order of $\eps_n$ therefore does not change the rate.
For the limiting distribution, we require the stronger condition $\sqrt n\eta_n\to0$, under which the optimization error is of smaller order than the statistical error $n^{-1/2}$.
For $\theta$ in the basin, write $\theta^+:=s\theta$, where $s\in\{-1,1\}$ minimizes $\norm{s\theta-\thetastar}$.

\begin{theorem}[Asymptotic normality of local stationary points]
\label{thm:lad-clt}
Let Assumptions~\ref{ass:loss}--\ref{ass:ident} hold with $\Psi(u)=|u|$, and suppose that $\xi$ has median zero and a density $f_\xi$ that is continuous at zero with $f_\xi(0)>0$. Let $\eta_n\ge0$ satisfy $\sqrt n\eta_n\to0$. Then $\Scal_n(\eta_n)$ is nonempty with probability tending to one, and
\begin{gather}
\label{eq:uniform-bahadur}
 \sup_{\theta\in\Scal_n(\eta_n)}
 \norm{\sqrt n(\theta^+-\thetastar)-H^{-1}Z_n}\ \longrightarrow_P\ 0,\\
 \text{where}\quad A:=\E[\inner{X}{\thetastar}^2XX^\top],\quad H:=8f_\xi(0)A,
 \quad Z_n:=\frac2{\sqrt n}\sum_{i=1}^n\sgn(\xi_i)\inner{X_i}{\thetastar}X_i.\notag
\end{gather}
Consequently, every sequence $\hat\theta_n\in\Scal_n(\eta_n)$ satisfies
\begin{equation}
\label{eq:lad-clt}
 \sqrt n(\hat\theta_n^+-\thetastar)
 \ \Longrightarrow\ N\Bigl(0,\frac{1}{16f^2_\xi(0)}A^{-1}\Bigr).
\end{equation}
\end{theorem}

The matrix $A$ is positive definite by Assumption~\ref{ass:ident}, and hence $H$ is invertible.
The vector $Z_n$ is a normalized sum of independent mean-zero vectors with covariance $4A$, which gives the covariance $H^{-1}(4A)H^{-1}=A^{-1}/\{16f^2_\xi(0)\}$ in \eqref{eq:lad-clt}.
The continuity of $f_\xi$ at zero is used to linearize the subgradients of $\Fpop$ at $\thetastar$.

Theorem~\ref{thm:lad-clt} gives one asymptotic linear representation, the expansion \eqref{eq:uniform-bahadur}, for all $\eta_n$-stationary points in the basin simultaneously.
Since the supremum in \eqref{eq:uniform-bahadur} is over the whole set $\Scal_n(\eta_n)$, any two points $\theta$ and $\theta'$ of this set satisfy $\norm{\theta^+-\theta'^+}=o_P(n^{-1/2})$.
The limiting distribution therefore depends neither on which stationary point the algorithm reaches nor on the tolerance $\eta_n$ at which it stops, provided $\sqrt n\eta_n\to0$.
In particular, the theorem does not assume that the point is a global or a local minimizer of $\Fn$.
It requires no moment of the noise and applies to Cauchy noise, and the influence function $\IF(x,u):=\sgn(u)\inner{x}{\thetastar}A^{-1}x/\{4f_\xi(0)\}$ of the expansion is bounded in the noise variable $u$.

The condition $\sqrt n\eta_n\to0$ can be verified for a computed point.
The stopping rule of the algorithm in Section~\ref{sec:algorithm} is computed from its iterates, and Corollary~\ref{cor:certified-clt} shows that an output that meets this rule with a tolerance of order $o(n^{-1/2})$ satisfies \eqref{eq:lad-clt}.

The proof is given in Appendix~\ref{app:asymptotic}.
It replaces the uniform bound of Theorem~\ref{thm:uniform} by a local one.
Let $g_n$ and $g$ be the subgradients of $\Fn$ and $\Fpop$ defined in \eqref{eq:selections}, and let $\hat\theta\in\Scal_n(\eta_n)$ with $\hat\theta^+=\hat\theta$.
A stochastic equicontinuity argument shows that $g_n-g$ changes by $o_P(n^{-1/2})$ between $\thetastar$ and $\hat\theta$, uniformly over such $\hat\theta$.
A second difficulty is that $0\in\partial\Fn(\hat\theta)$ does not imply $g_n(\hat\theta)=0$, since $\partial\Fn(\hat\theta)$ has more than one element when some residuals vanish at $\hat\theta$.
Almost surely, no $\theta$ makes more than $d$ residuals vanish, and this gives $\norm{g_n(\hat\theta)}\le\eta_n+O_P(\log n/n)$.
With these two bounds, \eqref{eq:uniform-bahadur} follows from the expansion $g(\hat\theta)-g(\thetastar)=H(\hat\theta-\thetastar)+o(\norm{\hat\theta-\thetastar})$ and from $-\sqrt n\,g_n(\thetastar)=Z_n$, which holds almost surely.

We state Theorem~\ref{thm:lad-clt} for the LAD loss and a fixed dimension.
Its proof rests on four properties, namely the rate \eqref{eq:approx-rate} of the approximate stationary points, the differentiability of $g$ at $\thetastar$ with an invertible derivative $H$, the stochastic equicontinuity of $g_n-g$, and the fact that at most $d$ residuals vanish at any $\theta$.
These properties are not specific to the LAD loss.
A similar approach gives the limiting distribution of the approximate stationary points for other nonsmooth convex Lipschitz losses, such as the check loss of Example~\ref{ex:check}, under standard regularity conditions.
For a loss whose derivative has countably many jumps, for example, the noise density is required to be continuous near the jump points.
The properties are not specific to quadratic measurements either, and the approach applies to other nonsmooth nonconvex $M$-estimators with residuals that are smooth in the parameter, once these properties are established.
Finally, the dimension enters the proof through the bound on the diameter of $\partial\Fn$ and through the Vapnik--\v{C}ervonenkis dimension of the class of subgradients.
Both depend on $d$ explicitly, and a similar approach allows $d$ to grow slowly with $n$.

The remainder in \eqref{eq:uniform-bahadur} can be quantified when $f_\xi$ is Lipschitz near zero.
In this case, Proposition~\ref{prop:bahadur-rate} bounds the supremum in \eqref{eq:uniform-bahadur} by $O_P(n^{-1/4}+\sqrt n\eta_n)$.
Corollary~\ref{cor:normal-approximation} then gives a Berry--Esseen bound of order $n^{-1/4}(\log n)^{3/4}+\sqrt n\eta_n$ for every linear combination of the coordinates of $\hat\theta_n^+$.

We next relate the covariance in \eqref{eq:lad-clt} to the mean squared error and to the Fisher information.
Corollary~\ref{cor:asymptotic-risk} shows that $n\E\dist^2(\hat\theta_n,\Thetastar)\to\tr(A^{-1})/\{16f_\xi^2(0)\}$.
For $X\sim N(0,I_d)$, the limit equals $(d-2/3)/\{16f_\xi^2(0)\norm{\thetastar}^2\}$.
Let $\mathcal I_\theta$ denote the Fisher information matrix of one observation $(X,y)$ at $\thetastar$.
Corollary~\ref{cor:information} shows that the covariance in \eqref{eq:lad-clt} equals $\mathcal I_\theta^{-1}$ under Laplace noise.
Under Gaussian and Cauchy noise, it equals $\frac{\pi}{2}\mathcal I_\theta^{-1}$ and $\frac{\pi^2}{8}\mathcal I_\theta^{-1}$, respectively.

The limiting distribution gives confidence regions for the signal.
Let $\hat f_\xi(0)$ be a consistent estimate of the noise density at zero and
\[
 \hat A=\frac1n\sum_{i=1}^n\inner{X_i}{\hat\theta_n}^2X_iX_i^\top.
\]
For $\gamma\in(0,1)$, let $\chi^2_{d,1-\gamma}$ be the $(1-\gamma)$ quantile of the chi-squared distribution with $d$ degrees of freedom.
The confidence region
\begin{equation}
\label{eq:main-confidence}
 \Bigl\{\theta\in\R^d:
 16n\hat f^2_\xi(0)\min_{s\in\{-1,1\}}
 (\hat\theta_n-s\theta)^\top\hat A(\hat\theta_n-s\theta)
 \le\chi^2_{d,1-\gamma}\Bigr\}
\end{equation}
has asymptotic coverage $1-\gamma$ for the signal set $\Thetastar$.
Corollary~\ref{cor:studentize} proves consistency of a kernel estimate $\hat f_\xi(0)$ based on the residuals at $\hat\theta_n$.

\section{The prox-linear method}
\label{sec:algorithm}

In this section, we propose an algorithm that computes a stationary point of $\Fn$ near $\pm\thetastar$.
The algorithm starts from the spectral initialization of Section~\ref{sec:init} and then applies the updates of the \emph{prox-linear method} \citep{Burke85,DrusvyatskiyPa19}.
The empirical risk is a composition of the convex function $\Psi$ with the residuals $y_i-\inner{X_i}{\theta}^2$, which are smooth in $\theta$.
Given the current iterate $\theta_t$, the prox-linear method replaces each residual by its linearization at $\theta_t$ and adds a quadratic penalty.
Recall from Section~\ref{sec:first-order} the model of $\Fn$ at $\theta'$,
\begin{equation}
\label{eq:pl-model}
  \Fn(\theta;\theta')=\frac1n\sum_{i=1}^n\Psi\Big(y_i-\inner{X_i}{\theta'}^2-2\inner{X_i}{\theta'}\inner{X_i}{\theta-\theta'}\Big),
\end{equation}
which is convex in $\theta$.
The iteration is
\begin{equation}
\label{eq:pla}
  \theta_{t+1}=\argmin_{\theta\in\R^d}\Big\{\Fn(\theta;\theta_t)+\frac{1}{2\alpha}\norm{\theta-\theta_t}^2\Big\},\qquad t=0,1,2,\dots,
\end{equation}
where $\alpha>0$ is a stepsize.
Each step minimizes a strongly convex function, and hence $\theta_{t+1}$ is well defined.
For the LAD loss, each step is a strongly convex $\ell_1$-type program in $d$ variables, which can be solved by standard first-order or operator-splitting methods \citep{ParikhBo14a,Nemirovski04,DuchiRu19}.
By Lemma~\ref{lem:structure}(iv), the model satisfies $|\Fn(\theta;\theta')-\Fn(\theta)|\le\frac{K_n}{2}\norm{\theta-\theta'}^2$ with $K_n:=2\opnorm{\Sigma_n}$.
We take $\alpha\in(0,1/K_n]$, and our default is $\alpha=1/K_n$, which is computed from the sensing vectors.

\subsection{Prox-linear convergence under annular regularity}
\label{sec:prox-general}

In estimation, the object of interest is the signal $\pm\thetastar$, which minimizes the population risk, whereas the iteration \eqref{eq:pla} is applied to the empirical risk $\Fn$.
The points $\pm\thetastar$ are in general not stationary points of $\Fn$, and by Theorem~\ref{thm:landscape} the empirical risk has quadratic growth and strong metric subregularity around each of them on an annulus, whose inner radius $r_n$ is of the order of the sampling error.
In this subsection, we show that these two properties determine the convergence of the prox-linear iterates and the location of their cluster points.
We give the result for a general weakly convex function with convex models that satisfy the quadratic approximation bound of Lemma~\ref{lem:structure}(iv).

Let $f:\R^d\to\R$ be weakly convex and bounded below.
Suppose that for each $\theta'\in\R^d$ we are given a convex function $f(\cdot;\theta'):\R^d\to\R$, the model of $f$ at $\theta'$, such that
\begin{equation}
\label{eq:model-accuracy}
  \big|f(\theta;\theta')-f(\theta)\big|\le\frac K2\norm{\theta-\theta'}^2\qquad\text{for all }\theta,\theta'\in\R^d,
\end{equation}
for some $0<K<\infty$. Given $\theta_0$ and a stepsize $\alpha\in(0,1/K]$, the prox-linear iterates for $f$ are
\begin{equation}
\label{eq:prox-iter}
  \theta_{t+1}:=\argmin_{\theta\in\R^d}\Big\{f(\theta;\theta_t)+\frac{1}{2\alpha}\norm{\theta-\theta_t}^2\Big\},
  \qquad t=0,1,2,\dots
\end{equation}
The following condition states annular quadratic growth and annular strong metric subregularity of $f$ around a point $\bar\theta$, with a common constant $\mu_f$.

\begin{condition}
\label{cond:annular}
There are $\bar\theta\in\R^d$, $\mu_f>0$ and $0<r\le R/4$ such that for all $\theta$ with $r\le\norm{\theta-\bar\theta}\le R$,
\[
  f(\theta)-f(\bar\theta)\ge\mu_f\norm{\theta-\bar\theta}^2
  \qquad\text{and}\qquad
  \dist\big(0,\partial f(\theta)\big)\ge\mu_f\norm{\theta-\bar\theta}.
\]
\end{condition}
The condition imposes nothing inside the ball $B(\bar\theta,r)$, where $f$ may have several stationary points.
We measure the error of the iterates relative to the point $\bar\theta$, which is not necessarily a stationary point of $f$.
For $\Fn$, the point $\bar\theta$ is one of $\pm\thetastar$, and $r$ is the radius $r_n$ of Theorem~\ref{thm:landscape}.
For $r=0$, the condition is quadratic growth and strong metric subregularity at $\bar\theta$, under which linear convergence of proximal methods is known \citep{DrusvyatskiyLe18}.
The case $r>0$, in which $\bar\theta$ is not necessarily a stationary point of $f$, is new.

\begin{theorem}[Linear convergence under Condition~\ref{cond:annular}]
\label{thm:prox-abstract}
Let $f$ be weakly convex and bounded below, with convex models that satisfy \eqref{eq:model-accuracy}, and let Condition~\ref{cond:annular} hold.
Let $\alpha\in(0,1/K]$ and suppose that $\theta_0$ satisfies
\begin{equation}
\label{eq:init-cond}
  \norm{\theta_0-\bar\theta}\le\frac R2
  \qquad\text{and}\qquad
  f(\theta_0)-f(\bar\theta)<\frac{\mu_f R^2}{4}.
\end{equation}
Then the iterates \eqref{eq:prox-iter} satisfy
$\norm{\theta_t-\bar\theta}\le R/2$ for all $t$, and every
cluster point of $(\theta_t)_{t\ge0}$ is a stationary point
of $f$ in $B(\bar\theta,r)$. Moreover, for every $t\ge0$,
\begin{equation}
\label{eq:prox-rate}
  \norm{\theta_t-\bar\theta}
  \le q^t\,\frac{R}{2}+r+\sqrt{\frac{\Delta_r}{\mu_f}},
  \qquad
  q:=\Big(1+\frac{\min\{\alpha\mu_f,1\}^2}{200}\Big)^{-1/2},
\end{equation}
where $\Delta_r:=\sup_{\norm{\theta-\bar\theta}\le2r}\big(f(\theta)-f(\bar\theta)\big)$.
\end{theorem}

Theorem~\ref{thm:prox-abstract} controls all iterates and all their cluster points, although Condition~\ref{cond:annular} imposes nothing on $f$ inside $B(\bar\theta,r)$.

The proof is given in Appendix~\ref{app:algorithm}.
Its key step is a lower bound on the length of a step.
If $2r\le\norm{\theta_t-\bar\theta}\le R/2$, then
\[
  \norm{\theta_{t+1}-\theta_t}\ge\min\Big\{\frac14,\frac{\alpha\mu_f}{10}\Big\}\norm{\theta_t-\bar\theta}.
\]
Indeed, by Ekeland's variational principle there is a point within distance $\norm{\theta_{t+1}-\theta_t}$ of $\theta_{t+1}$ at which $f$ has a subgradient of norm at most $5\norm{\theta_{t+1}-\theta_t}/\alpha$.
If the step were shorter than this bound, the point would lie in the set $\{\theta:r\le\norm{\theta-\bar\theta}\le R\}$ and would contradict strong metric subregularity.
The step is thus at least a fixed fraction of the distance to $\bar\theta$, and this fraction is independent of $r$.
In this way, strong metric subregularity on the annulus turns into progress of the algorithm.
Each step decreases $f$ by at least $\norm{\theta_{t+1}-\theta_t}^2/(2\alpha)$, and the lower bound on the step therefore gives
\[
  f(\theta_{t+1})-f(\bar\theta)
  \le q^2\{f(\theta_t)-f(\bar\theta)\}.
\]
Quadratic growth together with \eqref{eq:init-cond} then gives $\norm{\theta_t-\bar\theta}\le q^tR/2$ as long as the iterates satisfy $\norm{\theta_t-\bar\theta}\ge2r$.
Once an iterate enters $B(\bar\theta,2r)$, all later iterates satisfy $f(\theta_t)-f(\bar\theta)\le\Delta_r$, since $f(\theta_t)$ is nonincreasing in $t$, and quadratic growth gives $\norm{\theta_t-\bar\theta}\le r+\sqrt{\Delta_r/\mu_f}$ for them.
The factor $q$ is independent of $r$ as well. For $\Fn$, the radius $r_n$ decreases as the sample size grows, and the rate of convergence stays the same.

In practice, the subproblems in \eqref{eq:prox-iter} are solved approximately.
Let $\phi_t(\theta):=f(\theta;\theta_t)+\norm{\theta-\theta_t}^2/(2\alpha)$ denote the objective of the subproblem at iteration $t$.
The following corollary shows that Theorem~\ref{thm:prox-abstract} remains valid when $\theta_{t+1}$ minimizes $\phi_t$ up to a gap $\delta_t$ that is small relative to $\norm{\theta_{t+1}-\theta_t}^2$.

\begin{corollary}[Inexact solutions of the subproblems]
\label{cor:inexact}
Under the assumptions of Theorem~\ref{thm:prox-abstract}, suppose that each iterate $\theta_{t+1}$ satisfies
\[
 \phi_t(\theta_{t+1})-\inf\phi_t\le\delta_t
 \le\frac{\norm{\theta_{t+1}-\theta_t}^2}{128\alpha}.
\]
Then the conclusions of Theorem~\ref{thm:prox-abstract} hold with
$q=(1+\min\{\alpha\mu_f,1\}^2/1200)^{-1/2}$.
\end{corollary}

For LAD subproblems, Appendix~\ref{app:inexact} gives a computable upper bound $\delta_t$ on $\phi_t(\theta_{t+1})-\inf\phi_t$ through a primal--dual gap.
The condition of the corollary can therefore be checked during the iteration.
Lemma~\ref{lem:inexact-companion} shows that there is a point within distance
$h_t:=(\norm{\theta_{t+1}-\theta_t}^2+\alpha\delta_t)^{1/2}$
of $\theta_{t+1}$ at which $f$ has a subgradient of norm at most $5h_t/\alpha$.
We call $5h_t/\alpha$ the \emph{certificate} of the iterate $\theta_{t+1}$.
Our algorithm stops the iteration when the certificate falls below a prescribed tolerance.
The certificate is computed from the iterates and the primal--dual gap alone, and it involves none of the quantities $\bar\theta$, $\mu_f$, $r$ and $R$ of Condition~\ref{cond:annular}.

\subsection{Linear convergence for the empirical risk}
\label{sec:prox-pr}

We now apply Theorem~\ref{thm:prox-abstract} to the iteration \eqref{eq:pla} for $\Fn$.
Recall from Theorem~\ref{thm:landscape} that, on the event $\Ecal_n$ of Theorem~\ref{thm:uniform}, the empirical risk $\Fn$ has quadratic growth and strong metric subregularity around $s\thetastar$ on the set $r_n\le\norm{\theta-s\thetastar}\le\Rz\norm{\thetastar}$, where $r_n$ is of order $\Kn/\norm{\thetastar}$.

\begin{theorem}[Linear convergence of the prox-linear method]
\label{thm:prox-pr}
Let Assumptions~\ref{ass:loss}--\ref{ass:ident} hold and suppose $r_n<\Rz\norm{\thetastar}/4$. There exist constants $c_0>0$ and $C_2>0$, which depend only on $\bar\mu/\mu$ and $\Rz$, such that the following holds on the event $\Ecal_n$ of Theorem~\ref{thm:uniform}. If $\dist(\theta_0,\Thetastar)\le c_0\norm{\thetastar}$ and $s\in\{-1,1\}$ is such that $\norm{\theta_0-s\thetastar}=\dist(\theta_0,\Thetastar)$, then the iterates \eqref{eq:pla} with any $\alpha\in(0,1/K_n]$ satisfy, for all $t\ge0$,
\begin{equation}
\label{eq:pla-rate}
  \norm{\theta_t-s\thetastar}\le q^t\,\frac{\Rz\norm{\thetastar}}{2}+C_2\,r_n,
  \qquad q=\Big(1+\frac{\min\{\alpha\mu/4,1\}^2}{200}\Big)^{-1/2},
\end{equation}
and every cluster point of $(\theta_t)_{t\ge0}$ is a stationary point of $\Fn$ in $B(s\thetastar,r_n)$.
\end{theorem}

The proof is given in Appendix~\ref{app:algorithm}, together with the values of $c_0$ and $C_2$.
In the rest of the paper, $c_0$ and $C_2$ denote the constants of Theorem~\ref{thm:prox-pr}.
In the proof, Theorem~\ref{thm:prox-abstract} is applied to $f=\Fn$ with $\bar\theta=s\thetastar$, $r=r_n$ and $R=\Rz\norm{\thetastar}$, and Condition~\ref{cond:annular} holds by Theorem~\ref{thm:landscape}.

The term $C_2r_n$ in \eqref{eq:pla-rate} is of the order of the bound \eqref{eq:rate} for the stationary points of $\Fn$.
After a number of iterations of order $\log(\norm{\thetastar}/r_n)$, the iterates are therefore within a constant multiple of $r_n$ of $s\thetastar$.
The factor $q$ is smallest for the largest stepsize $\alpha=1/K_n$.
For this stepsize and $C_1\Kn\le1$, the factor $q$ is bounded away from one by a constant that depends only on $\lambda$ and $\lvs\sX^2\norm{\thetastar}^2$.
Every cluster point of the iterates is a stationary point of $\Fn$ near $s\thetastar$, and the bound \eqref{eq:rate} of Theorem~\ref{thm:rate} applies to it.

The certificate of Section~\ref{sec:prox-general} connects the computation with the inference of Section~\ref{sec:inference}.
Theorem~\ref{thm:lad-clt} applies to points that are stationary up to a tolerance of order $o(n^{-1/2})$, and the certificate bounds this tolerance by a computed quantity.
Corollary~\ref{cor:certified-clt} shows that an iterate whose certificate is of order $o(n^{-1/2})$ has the limiting normal distribution of Theorem~\ref{thm:lad-clt}, and that the covariance estimate remains consistent at this iterate.
The confidence region \eqref{eq:main-confidence} is therefore asymptotically valid at the output of the algorithm, and whether the optimization error is small enough for this purpose is checked from the data.

\subsection{Initialization}
\label{sec:init}

Theorem~\ref{thm:prox-pr} requires an initial point $\theta_0$ within distance $c_0\norm{\thetastar}$ of the signal set $\Thetastar=\{\thetastar,-\thetastar\}$.
In this subsection, we assume $X\sim N(0,I_d)$ and show that the spectral initialization of \citet{DuchiRu19} gives such a point.
Under dense noise every response is perturbed, and the noise may have no moments.
Write $\thetastar=\norm{\thetastar}\vstar$ with $\vstar:=\thetastar/\norm{\thetastar}$.
We call $\vstar$ the \emph{direction} and $\norm{\thetastar}$ the \emph{magnitude} of the signal.
Algorithm~\ref{alg:init} estimates the direction first and the magnitude second.
Let $\hat m:=y_{(\lceil n/2\rceil)}$ be the sample median of $y_1,\dots,y_n$.

\begin{algorithm}[h]
\caption{Spectral initialization using responses below the median}
\label{alg:init}
\begin{algorithmic}[1]
\State Compute $\hat Q:=\frac1n\sum_{i=1}^n\ind{y_i\le\hat m}\,X_iX_i^\top$.
\State Let $\hat v\in\Sphere^{d-1}$ be a unit eigenvector of $\hat Q$ for its smallest eigenvalue.
\State Let $\hat t\in\argmin_{t\ge0}\ \frac1n\sum_{i=1}^n\Psi\big(y_i-t\inner{X_i}{\hat v}^2\big)$ and set $\hat r:=\sqrt{\hat t}$.
\State \textbf{Output} $\theta_0:=\hat r\,\hat v$.
\end{algorithmic}
\end{algorithm}

Steps 1 and 2 estimate the direction.
Since $y_i=\norm{\thetastar}^2\inner{X_i}{\vstar}^2+\xi_i$, a response below the median tends to have a small value of $\inner{X_i}{\vstar}^2$.
The matrix $\hat Q$ averages $X_iX_i^\top$ over these observations.
Its quadratic form is therefore smaller in the direction $\vstar$ than in the directions orthogonal to $\vstar$, and $\hat v$ estimates $\pm\vstar$.
The population version of this statement is as follows.
For $\tau\in\R$, define
\begin{equation}
\label{eq:phi}
  \phi(\tau):=\E\big[\big(1-\inner{X}{\vstar}^2\big)
  \ind{y\le\tau}\big],\qquad
  \phi_*:=\min_{\tau\in[q_{1/4},q_{3/4}]}\phi(\tau),
\end{equation}
where $q_{1/4}$ and $q_{3/4}$ are the quartiles of $y$.
For $X\sim N(0,I_d)$,
\[
  \E\big[XX^\top\ind{y\le\tau}\big]=\P(y\le\tau)I_d-\phi(\tau)\vstar\vstar^\top.
\]
Hence $\vstar$ is an eigenvector of this matrix, and its eigenvalue is smaller than all other eigenvalues by $\phi(\tau)$.
Lemma~\ref{lem:phi} shows that $\phi_*>0$ for every distribution of the noise.
The reason is that $\E[(1-\inner{X}{\vstar}^2)\ind{\inner{X}{\vstar}^2\le a}]$ is positive for every $a>0$ and zero for $a\le0$, and that $\phi(\tau)$ is the average of this quantity over the noise, with $a=(\tau-\xi)/\norm{\thetastar}^2$.
The minimum over $[q_{1/4},q_{3/4}]$ is taken since the threshold $\hat m$ is random and lies in this interval with high probability.

Step 3 estimates the magnitude.
It minimizes the empirical risk $\Fn$ over the points $\sqrt t\,\hat v$, $t\ge0$.
This is a convex problem in $t$, since $\Psi$ is convex and its argument $y_i-t\inner{X_i}{\hat v}^2$ is affine in $t$.

For $X\sim N(0,I_d)$, Assumptions~\ref{ass:design} and~\ref{ass:ident} hold with $\sX^2=8/3$ and $\lambda=9/64$, and the constants $\mu$, $\bar\mu$ and $\Rz$ of Theorem~\ref{thm:population} and the error $\eps_n=2C_1\sX^2\norm{\thetastar}\Kn$ of Section~\ref{sec:annular-two-properties} are evaluated at these values in the following theorem.

\begin{theorem}[Initialization]
\label{thm:init}
Let Assumptions~\ref{ass:loss}--\ref{ass:ident} hold with $X\sim N(0,I_d)$ and $d\ge2$.
There is an event contained in the event $\Ecal_n$ of Theorem~\ref{thm:uniform}, of probability at least $1-2e^{-n/8}-2n^{-d}$, on which the following statements hold.
\begin{enumerate}[label=(\roman*),nosep]
\item The direction estimate satisfies
\begin{equation}
\label{eq:init-dir}
  \dist\big(\hat v,\{\pm\vstar\}\big)\le e_n:=\frac{16C_0\Kn}{\phi_*},
\end{equation}
where $C_0$ is the constant of Lemma~\ref{lem:uniform-cov}.
\item Let $h_n:=8(1+\bar\mu/\mu)\norm{\thetastar}e_n+8\eps_n/\mu$. If $h_n+\norm{\thetastar}e_n<\Rz\norm{\thetastar}$, then the minimization in Step 3 has a solution, and every output $\theta_0=\hat r\,\hat v$ of Algorithm~\ref{alg:init} satisfies
\begin{equation}
\label{eq:init-amp}
  |\hat r-\norm{\thetastar}|\le h_n,\qquad
  \dist(\theta_0,\Thetastar)\le h_n+\norm{\thetastar}e_n.
\end{equation}
\end{enumerate}
\end{theorem}

The bounds $e_n$ and $h_n$ are of order $\Kn$. Hence there is a constant $C$ that does not depend on $n$ and $d$ such that $n\ge Cd\log n$ implies $h_n+\norm{\thetastar}e_n\le c_0\norm{\thetastar}$ and $r_n<\Rz\norm{\thetastar}/4$.
The output $\theta_0$ of Algorithm~\ref{alg:init} then satisfies the requirement of Theorem~\ref{thm:prox-pr}.
A sample size of order $d\log n$ therefore suffices for the initialization, with no moment condition on the noise.

Our algorithm runs the prox-linear iteration \eqref{eq:pla} from the output $\theta_0$ of Algorithm~\ref{alg:init}, with the stepsize $\alpha=1/K_n$ and the stopping rule of Section~\ref{sec:prox-general}.
With probability at least $1-2e^{-n/8}-2n^{-d}$, its iterates satisfy $\dist(\theta_t,\Thetastar)\le C(q^t\norm{\thetastar}+\Kn/\norm{\thetastar})$ for all $t\ge0$.
Both the initial point and the stepsize are computed from the data. The algorithm therefore does not depend on tuning.

Algorithm~\ref{alg:init} uses the same $n$ observations for the threshold $\hat m$, the direction $\hat v$ and the magnitude $\hat r$, and no sample splitting is needed.
For the threshold, the proof bounds the difference between $n^{-1}\sum_iX_iX_i^\top\ind{y_i\le\tau}$ and its expectation uniformly over $\tau\in\R$, by Lemma~\ref{lem:uniform-cov}.
The median can therefore be replaced by any threshold that lies in an interval on which $\phi$ is bounded away from zero.
For the magnitude, the bound in Theorem~\ref{thm:landscape}(i) holds simultaneously for all $\theta$ with $\dist(\theta,\Thetastar)\le\Rz\norm{\thetastar}$, and in particular at the points $\sqrt t\,\hat v$.

\section{Stability under contamination}
\label{sec:misspec}

In this section, we study the case in which the model $y=\inner{X}{\thetastar}^2+\xi$ of \eqref{eq:model2} holds only approximately.
We allow the conditional distribution of $y$ given $X=x$ to differ from the one in \eqref{eq:model2} by at most $\zeta$ in total variation, for every $x$.
We show that the rate of the stationary points in Section~\ref{sec:empirical} and the convergence of the algorithm in Section~\ref{sec:algorithm} remain valid, with an additional error of order $\zeta/\norm{\thetastar}$.

Let $P_0$ denote the distribution of $(X,y)$ under \eqref{eq:model2}.
For a distribution $P$ of $(X,y)$ on $\R^d\times\R$, let $P_X$ be the distribution of $X$ and let $P_{y|x}$ be a regular conditional distribution of $y$ given $X=x$.
For probability measures $Q,Q'$ on $\R$, let $\norm{Q-Q'}_{\TV}:=\sup_A|Q(A)-Q'(A)|$. For $\zeta\in[0,1]$, define
\[
\Pcal_\zeta:=\Big\{P:\ P_X=P_{0,X},\ \ \norm{P_{y|x}-P_{0,y|x}}_{\TV}\le\zeta\ \text{ for }P_X\text{-almost every }x\Big\}.
\]
The class $\Pcal_\zeta$ contains the contamination model of \citet{Huber64} for the response.
The contaminating distribution is allowed to depend on $x$.

For $P\in\Pcal_\zeta$, let
\[
 \Fpop^P(\theta):=\E_P\big[\Psi\big(y-\inner{X}{\theta}^2\big)-\Psi\big(y-\inner{X}{\thetastar}^2\big)\big]
\]
be the population risk under $P$, and hence $\Fpop^{P_0}=\Fpop$.
In this section, $\Fn$ denotes the empirical risk of $n$ independent observations with distribution $P$.
The following theorem uses the signal set $\Thetastar=\{\thetastar,-\thetastar\}$, the constants $\mu$ and $\Rz$ of Theorem~\ref{thm:population}, the error $\eps_n=2C_1\sX^2\norm{\thetastar}\Kn$ and the radius $r_n=4\eps_n/\mu$ of Section~\ref{sec:annular-two-properties}, and the constants $c_0$, $C_2$ and $q$ of Theorem~\ref{thm:prox-pr}.

\begin{theorem}[Stability under contamination]
\label{thm:misspec}
Let Assumptions~\ref{ass:loss}--\ref{ass:ident} hold for $P_0$, let $\zeta\in[0,1]$ and $P\in\Pcal_\zeta$.
\begin{enumerate}[label=(\roman*),nosep]
\item For every $\theta\in\R^d$,
\begin{equation}
\label{eq:misspec-hausdorff}
  \dH\big(\partial\Fpop^P(\theta),\partial\Fpop(\theta)\big)\le4\opnorm{\Sigma}\,\zeta\,\norm{\theta}\le4\sX^2\,\zeta\,\norm{\theta} .
\end{equation}
\item For $s\in\{-1,1\}$ and $\theta$ with $\norm{\theta-s\thetastar}\le\Rz\norm{\thetastar}$,
\[
  \min_{v\in\partial\Fpop^P(\theta)}\inner{v}{\theta-s\thetastar}\ge\mu\norm{\theta-s\thetastar}^2-\eps_\zeta\norm{\theta-s\thetastar},
\]
where $\eps_\zeta:=8\sX^2\zeta\norm{\thetastar}$.
Consequently, every stationary point $\theta_P$ of $\Fpop^P$ with $\dist(\theta_P,\Thetastar)\le\Rz\norm{\thetastar}$ satisfies
\begin{equation}
\label{eq:misspec-bias}
  \dist(\theta_P,\Thetastar)\le\frac{\eps_\zeta}{\mu}=\frac{8}{\lvs\lambda\sX^2}\cdot\frac{\zeta}{\norm{\thetastar}} .
\end{equation}
\item Let $\Ecal_n^P$ be the event of Theorem~\ref{thm:uniform} for the pair $(\Fn,\Fpop^P)$, which has probability at least $1-n^{-d}$. On $\Ecal_n^P$, Theorem~\ref{thm:landscape}, Theorem~\ref{thm:rate} and Theorem~\ref{thm:prox-pr} hold with $\eps_n$ replaced by $\eps_n+\eps_\zeta$ and $r_n$ replaced by $r_{n,\zeta}:=4(\eps_n+\eps_\zeta)/\mu$. In particular, if $r_{n,\zeta}<\Rz\norm{\thetastar}/4$ and $\dist(\theta_0,\Thetastar)\le c_0\norm{\thetastar}$, then the prox-linear iterates \eqref{eq:pla} satisfy, on $\Ecal_n^P$,
\begin{equation}
\label{eq:misspec-pla}
  \dist(\theta_t,\Thetastar)\le q^t\,\frac{\Rz\norm{\thetastar}}{2}+C_2\,r_{n,\zeta},\qquad t\ge0 .
\end{equation}
\end{enumerate}
\end{theorem}

The proof is given in Appendix~\ref{app:misspec}.
Its key step is part (i).
The bound \eqref{eq:misspec-hausdorff} depends on $P$ only through $\zeta$, and it involves no moment of the response and no factor of the dimension.
The reason is that $\Psi$ is $1$-Lipschitz, and hence the subgradients of $\theta\mapsto\Psi(y-\inner{X}{\theta}^2)$ are bounded in norm by $2|\inner{X}{\theta}|\norm{X}$ for every value of $y$.
Part (iii) follows from part (i) and Theorem~\ref{thm:uniform}, which requires Assumptions~\ref{ass:loss} and~\ref{ass:design} only and therefore applies to observations with distribution $P$.

Parts (ii) and (iii) show that contamination acts as an additional error of order $\zeta$.
The radius
\[
  r_{n,\zeta}=\frac{8}{\lvs\lambda\sX^2}\cdot\frac{C_1\Kn+4\zeta}{\norm{\thetastar}}
\]
in part (iii) contains a term with $C_1\Kn$, which tends to zero as $n$ grows, and a term with $4\zeta$, which does not.
Contamination therefore produces a bias and does not change the rate, and the error still tends to zero if $\zeta\to0$ as $n\to\infty$.
The bias $\eps_\zeta/\mu$ is proportional to $\zeta/\norm{\thetastar}$, and hence it is larger for weaker signals.

\begin{remark}[Maximal bias under contamination]
The maximal bias of the stationary points over the class $\Pcal_\zeta$ is at most linear in $\zeta$, with a constant that does not depend on the dimension.
In the formulation of \citet{DonohoLi88}, the maximal bias is
\[
 b(\zeta):=\sup_{P\in\Pcal_\zeta}\sup\{\dist(\theta_P,\Thetastar):
 0\in\partial\Fpop^P(\theta_P),\ \dist(\theta_P,\Thetastar)\le\Rz\norm{\thetastar}\},
\]
and \eqref{eq:misspec-bias} gives $b(\zeta)\le8\zeta/(\lvs\lambda\sX^2\norm{\thetastar})$.
The set of stationary points in this supremum is nonempty for every $P\in\Pcal_\zeta$ when $4\eps_\zeta/\mu<\Rz\norm{\thetastar}$, that is, when $\zeta<\Rz\,\lvs\lambda\sX^2\norm{\thetastar}^2/32$.
Indeed, Theorem~\ref{thm:misspec}(ii) then shows that $\Fpop^P$ is larger on the boundary of each ball $\bB(s\thetastar,\Rz\norm{\thetastar})$ than at its center.
A minimizer of $\Fpop^P$ over the closed ball therefore lies in its interior and is a stationary point of $\Fpop^P$.
\end{remark}

The initialization of Section~\ref{sec:init} is stable under contamination as well.
In the following theorem, the bounds $e_n$ and $h_n$ of Theorem~\ref{thm:init} are replaced by $e_{n,\zeta}$ and $h_{n,\zeta}$, which contain an additional term of order $\zeta$.

\begin{theorem}[Convergence under contamination]
\label{thm:contam-init}
Suppose that $P_0$ satisfies the assumptions of Theorem~\ref{thm:init}, and let $\phi_*$ be defined in \eqref{eq:phi} under $P_0$. Let $0\le\zeta<1/4$, and let the observations be independent with distribution $P\in\Pcal_\zeta$.
There is an event of probability at least $1-2n^{-d}-2\exp\{-2n(1/4-\zeta)^2\}$ on which the following statements hold.
\begin{enumerate}[label=(\roman*),nosep]
\item The direction estimate of Algorithm~\ref{alg:init} satisfies
\[
 \dist(\hat v,\{\pm\vstar\})\le e_{n,\zeta}:=\frac{16C_0\Kn+3\zeta}{\phi_*}.
\]
\item Let $h_{n,\zeta}:=8(1+\bar\mu/\mu)\norm{\thetastar}e_{n,\zeta}+8(\eps_n+\eps_\zeta)/\mu$. If $h_{n,\zeta}+\norm{\thetastar} e_{n,\zeta}<\Rz \norm{\thetastar}$, then the minimization in Step 3 has a solution, and
\[
 |\hat r-\norm{\thetastar}|\le h_{n,\zeta},\qquad
 \dist(\theta_0,\Thetastar)\le h_{n,\zeta}+\norm{\thetastar} e_{n,\zeta}.
\]
\item If in addition $h_{n,\zeta}+\norm{\thetastar} e_{n,\zeta}\le c_0\norm{\thetastar}$ and $r_{n,\zeta}<\Rz \norm{\thetastar}/4$, then the prox-linear iterates \eqref{eq:pla} started at $\theta_0$ satisfy, for all $t\ge0$,
\[
 \dist(\theta_t,\Thetastar)\le q^t\,\frac{\Rz \norm{\thetastar}}{2}+C_2r_{n,\zeta}.
\]
\end{enumerate}
\end{theorem}

Theorem~\ref{thm:contam-init} shows that, for $\zeta<1/4$, the algorithm of Section~\ref{sec:algorithm} converges under contamination as well.
The algorithm does not use the value of $\zeta$.
The condition $\zeta<1/4$ is used to show that the sample median $\hat m$ lies between the quartiles $q_{1/4}$ and $q_{3/4}$ of $y$ under $P_0$ with high probability.

\section{Numerical experiments}
\label{sec:experiments}

In this section, we examine recovery under dense noise and contamination, the scaling of the error in the sample size, the coverage of the confidence region \eqref{eq:main-confidence}, and the reconstruction of an image. The LAD estimates are computed by the algorithm of Section~\ref{sec:algorithm}, which is denoted by PLA in the tables. The recovery error of an estimate $\hat\theta$ is its distance $\dist(\hat\theta,\Thetastar)$ to the signal set $\Thetastar=\{\thetastar,-\thetastar\}$. Repetitions are drawn from independent random streams, as described in Appendix~\ref{app:numerics}. Tables report Monte Carlo standard errors in parentheses.

\subsection{Gaussian measurements and contamination}
\label{sec:recovery-experiment}
The sensing vectors are independent $N(0,I_d)$, and the signal is uniform on the unit sphere. The noise has scale $0.2$ and follows a Gaussian, Laplace, Student-$t_3$ or Cauchy distribution. Independently for each observation, with probability $\zeta$ the noise $\xi_i$ is replaced by the constant $10$, that is, $y_i=(X_i^\top\thetastar)^2+10$. This shift is fifty times the noise scale and moves the contaminated responses far above the uncontaminated ones.

The prox-linear method uses $\alpha=(2\opnorm{\Sigma_n})^{-1}$ and at most $120$ outer iterations. We solve the convex subproblems by constraint generation and evaluate the primal--dual gap on all observations. Appendix~\ref{app:numerics} provides the details. Every continuing step satisfies $\delta_t\le\norm{\theta_{t+1}-\theta_t}^2/(128\alpha)$ as required in Corollary \ref{cor:inexact}. We use the stopping rule of Section~\ref{sec:prox-general} with tolerance $10^{-3}$, that is, the iteration stops when $5h_t/\alpha\le10^{-3}$ with $h_t=(\norm{\theta_{t+1}-\theta_t}^2+\alpha\delta_t)^{1/2}$. Across both experiments here, this criterion
was met in all $840$ trials, with a median of $10$ and a
maximum of $40$ outer iterations.

We compare recovery with nonlinear least squares, median-truncated Wirtinger flow (MTWF, \citealt{ZhangChLi18}), and truncated amplitude flow (TAF, \citealt{WangGiEl18}). All methods start from the same initial estimate provided by
Algorithm~\ref{alg:init} (reported as Init.\ in
Table~\ref{tab:robustness}) and use the updates and constants
specified in Appendix~\ref{app:numerics}, with a maximum of
$1000$ iterations. For TAF, the observed amplitudes are
$\sqrt{\max\{y_i,0\}}$, whereas LAD, least squares and
MTWF use the original responses without truncating
negative values.

\begin{table}[t]
\caption{Mean recovery errors multiplied by $10^3$, with Monte Carlo standard errors in parentheses. The sensing vectors are Gaussian, $d=32$, $n=1536$, and each cell uses $30$ repetitions.}
\label{tab:robustness}
\centering
\small\setlength{\tabcolsep}{4pt}
\begin{tabular}{lrrrrrr}
\toprule
Noise & $\zeta$ & Init. & PLA & LS & MTWF & TAF \\
\midrule
Gaussian & 0.00 & 101.1 (2.1) & 18.9 (0.5) & \textbf{14.6} (0.3) & 25.3 (0.7) & 27.6 (0.6) \\
Gaussian & 0.05 & 105.7 (3.0) & \textbf{18.9} (0.4) & 198.9 (5.3) & 25.5 (0.6) & 29.3 (0.7) \\
Gaussian & 0.10 & 114.3 (2.6) & \textbf{22.1} (0.5) & 335.5 (9.7) & 26.2 (0.6) & 30.9 (0.7) \\
Gaussian & 0.15 & 128.3 (3.1) & \textbf{24.9} (0.7) & 428.1 (8.8) & 27.1 (0.6) & 35.8 (1.4) \\
\midrule
Laplace & 0.00 & 106.0 (2.4) & \textbf{17.4} (0.6) & 20.6 (0.5) & 32.4 (0.9) & 35.0 (0.8) \\
Laplace & 0.05 & 108.7 (2.6) & \textbf{19.4} (0.5) & 211.8 (5.7) & 34.1 (0.9) & 35.9 (1.0) \\
Laplace & 0.10 & 115.8 (3.1) & \textbf{20.9} (0.6) & 324.4 (8.4) & 35.6 (0.9) & 37.6 (1.4) \\
Laplace & 0.15 & 132.0 (3.2) & \textbf{23.1} (0.7) & 437.4 (8.2) & 35.9 (0.9) & 38.8 (0.8) \\
\midrule
Student-$t_3$ & 0.00 & 104.4 (2.8) & \textbf{20.3} (0.6) & 23.9 (0.8) & 34.9 (0.9) & 36.9 (0.9) \\
Student-$t_3$ & 0.05 & 117.9 (3.1) & \textbf{21.3} (0.6) & 209.8 (5.0) & 34.4 (0.8) & 38.1 (0.8) \\
Student-$t_3$ & 0.10 & 121.6 (3.6) & \textbf{24.3} (0.5) & 333.5 (6.0) & 36.4 (1.0) & 38.6 (0.9) \\
Student-$t_3$ & 0.15 & 129.7 (3.3) & \textbf{27.9} (0.6) & 426.5 (9.8) & 39.5 (0.6) & 43.8 (0.9) \\
\midrule
Cauchy & 0.00 & 137.8 (2.5) & \textbf{24.3} (0.6) & 1417.9 (149.3) & 55.4 (1.5) & 71.5 (1.8) \\
Cauchy & 0.05 & 140.3 (4.0) & \textbf{26.6} (0.7) & 1093.2 (177.5) & 60.8 (1.8) & 76.9 (2.0) \\
Cauchy & 0.10 & 150.6 (3.9) & \textbf{30.7} (0.8) & 1349.8 (276.6) & 68.8 (1.5) & 75.6 (1.8) \\
Cauchy & 0.15 & 158.1 (3.5) & \textbf{36.4} (1.2) & 1186.3 (131.3) & 82.1 (3.9) & 75.0 (2.1) \\
\bottomrule
\end{tabular}
\end{table}

For the recovery experiment under dense noise and
contamination, we use $d=32$, $n=1536$ and
$\zeta\in\{0,0.05,0.10,0.15\}$, with $30$ repetitions per
configuration. As shown in Table~\ref{tab:robustness}, PLA
has the smallest mean recovery error in every configuration
except uncontaminated Gaussian noise, where least squares
is more accurate. Under Cauchy noise, its error is less than half of the errors of MTWF and TAF.

\begin{figure}[t]
\centering
\figfile{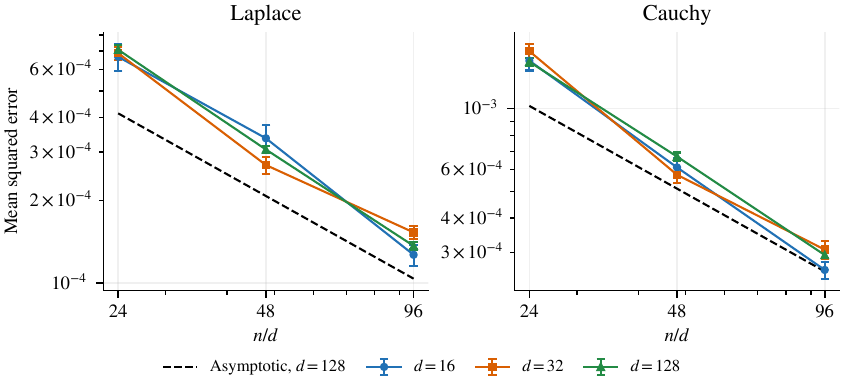}{.7\linewidth}
\caption{Mean squared recovery error of the LAD estimate over $20$ repetitions. Error bars give one Monte Carlo standard error. The dashed curve is $(d-2/3)/(16f^2_\xi(0)n)$ at $d=128$.}
\label{fig:scaling}
\end{figure}

To examine the rate of recovery, we use $d\in\{16,32,128\}$,
$n/d\in\{24,48,96\}$, Laplace or Cauchy noise, and $20$
repetitions per configuration. Figure~\ref{fig:scaling}
shows that the mean squared error decreases with the sample
size at a rate consistent with $d/n$, and that the empirical
curves approach their asymptotic counterparts as $n$
increases. The numerical values and their Monte Carlo
standard errors are reported in Table~\ref{tab:scaling-details}
of Appendix~\ref{app:numerics}. Appendix~\ref{sec:rademacher} repeats it with a Rademacher design.

\subsection{Local inference}
\label{sec:inference-experiment}
The inference experiment uses $d=4$, $\thetastar=(1,0,0,0)^\top$, independent Gaussian sensing vectors and Gaussian, Laplace or Cauchy noise of scale one. We use $n\in\{2^{12},2^{14},2^{16},2^{18}\}$ and $1000$ independent repetitions per configuration. The prox-linear stopping criterion uses the tolerance $\tau_n=0.025n^{-4/5}$, with at most $1000$ outer iterations. The term $\sqrt n\tau_n$ in the remainder bound of Corollary~\ref{cor:certified-clt} is then $o(n^{-1/4})$.

We estimate $f_\xi(0)$ by $\max\{n^{-1},3\hat f_{h_n}-3\hat f_{2h_n}+\hat f_{3h_n}\}$, the triangular-kernel combination of Proposition~\ref{prop:richardson}, with the bandwidth $h_n=n^{-1/8}$ of Corollary~\ref{cor:studentize}. Applied to the true errors, this combination of bandwidths cancels the linear and quadratic bias terms of the kernel estimate, including the linear term produced by the cusp of the Laplace density. Since $\norm{\thetastar}=1$, the limit of the mean squared error stated after Theorem~\ref{thm:lad-clt} gives the asymptotic RMSE $\{(d-2/3)/(16f^2_\xi(0)n)\}^{1/2}$. Table~\ref{tab:coverage} compares it with the observed RMSE and reports coverage of the $95\%$ confidence region. Table~\ref{tab:coverage-oracle} of Appendix~\ref{app:numerics} gives the coverage of the region that uses the true limiting covariance.

\begin{table}[t]
\caption{Asymptotic and observed root mean squared recovery errors (RMSE) and coverage of the nominal $95\%$ plug-in confidence region \eqref{eq:main-confidence}. Each configuration uses $1000$ repetitions. }
\label{tab:coverage}
\centering
\small\setlength{\tabcolsep}{3pt}
\begin{tabular}{lrrrr}
\toprule
Noise & $n$ & Asymptotic RMSE & Observed RMSE & Coverage \% \\
\midrule
Gaussian & $2^{12}$ & 0.01788 & 0.01848 (0.00021) & 93.6 (0.8) \\
Gaussian & $2^{14}$ & 0.00894 & 0.00908 (0.00011) & 94.4 (0.7) \\
Gaussian & $2^{16}$ & 0.00447 & 0.00438 (0.00005) & 95.9 (0.6) \\
Gaussian & $2^{18}$ & 0.00223 & 0.00223 (0.00003) & 96.3 (0.6) \\
\midrule
Laplace & $2^{12}$ & 0.01426 & 0.01504 (0.00018) & 91.4 (0.9) \\
Laplace & $2^{14}$ & 0.00713 & 0.00736 (0.00009) & 93.8 (0.8) \\
Laplace & $2^{16}$ & 0.00357 & 0.00364 (0.00004) & 94.9 (0.7) \\
Laplace & $2^{18}$ & 0.00178 & 0.00178 (0.00002) & 94.1 (0.7) \\
\midrule
Cauchy & $2^{12}$ & 0.02241 & 0.02246 (0.00027) & 93.4 (0.8) \\
Cauchy & $2^{14}$ & 0.01120 & 0.01123 (0.00013) & 93.2 (0.8) \\
Cauchy & $2^{16}$ & 0.00560 & 0.00552 (0.00007) & 95.0 (0.7) \\
Cauchy & $2^{18}$ & 0.00280 & 0.00284 (0.00003) & 94.7 (0.7) \\
\bottomrule
\end{tabular}
\end{table}
The empirical mean of $\norm{\sqrt n(\hat\theta_n^+-\thetastar)-H^{-1}Z_n}$, the remainder in \eqref{eq:uniform-bahadur}, multiplied by $n^{1/4}$, lies between $2.60$ and $2.68$, between $2.08$ and $2.16$, and between $3.25$ and $3.34$ across the four sample sizes for Gaussian, Laplace and Cauchy noise, respectively. This scaling agrees with Proposition~\ref{prop:bahadur-rate}. Appendix~\ref{sec:multistart} shows that runs from six starting points typically return the same point up to numerical precision. Appendix~\ref{sec:iterations} shows that after three iterations the coverage and the RMSE equal those of the final estimate.

\subsection{Real image reconstruction}
\begin{figure}[t]
\centering
\figfile{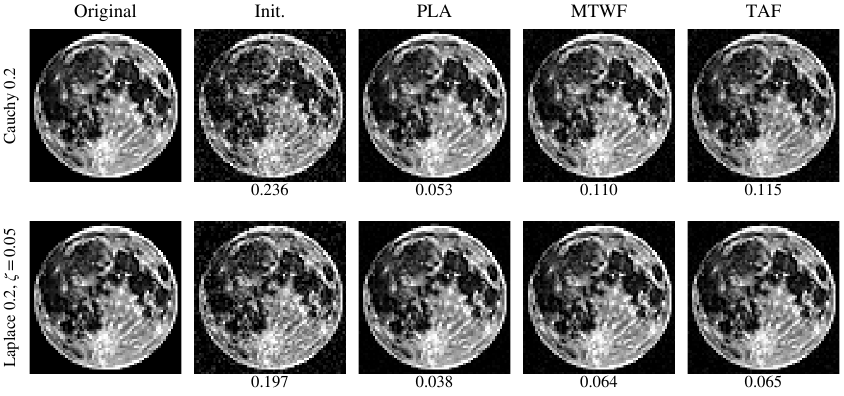}{\linewidth}
\caption{Reconstruction from $n=15d$ randomized Hadamard measurements, with $d=4096$. Numbers below the images are recovery errors before clipping.}
\label{fig:image}
\end{figure}

We reconstruct a real $64\times64$ grayscale image shown in Figure~\ref{fig:image} from noisy measurements. The signal $\thetastar$ consists of its $d=4096$ pixel values, stacked columnwise and normalized to unit Euclidean norm. Following the measurement construction in \citet{DuchiRu19}, we take $X_1,\dots,X_n$ to be the columns of $\big[(\Omega D_1)^\top,\dots, (\Omega D_k)^\top\big]$, $n=kd$,
where $\Omega$ is the unnormalized $d\times d$ Walsh--Hadamard matrix and the $D_j$ are independent diagonal matrices with Rademacher entries. Thus $\Sigma_n=I_d$ and the prox-linear stepsize is $1/2$. This design has the form of the coded diffraction patterns of \citet{CandesLiSo15}, which can be realized in optical imaging, with $\Omega$ in place of the Fourier transform and the $D_j$ as the random masks. This experiment complements the independent Gaussian designs with a fast structured sensing operator.

The image experiment uses $k\in\{5,10,15\}$, with $k=15$ for the displayed reconstructions. Every method is run at each of the three measurement ratios. We consider four noise settings, namely Laplace noise of scale $0.2$ or $0.5$, Cauchy noise of scale $0.2$, and Laplace noise of scale $0.2$ with contamination at $\zeta=0.05$ as in Section~\ref{sec:recovery-experiment}. Each setting has $20$ independent repetitions. All methods start from the estimate in Algorithm~\ref{alg:init}. The prox-linear subproblems are solved through their box-constrained dual, using matrix-free Hadamard products and the same inner gap and termination criteria as in the Gaussian experiments. The maximum outer budget is $480$ iterations. Recovery errors are computed from the estimates before their pixel values are clipped for display. The stopping criterion is met in all $240$ runs. PLA has the smallest mean recovery error in every configuration in Table~\ref{tab:image}. Table~\ref{tab:image-paired} reports the paired error differences and their standard errors. Table~\ref{tab:image-contamination} reports the errors for $\zeta=0.10$. Figure~\ref{fig:image} shows the reconstructions at $n/d=15$.

\begin{table}[t]
\caption{Mean image recovery errors multiplied by $10^3$, with Monte Carlo standard errors in parentheses. Each configuration uses $20$ independent repetitions.}
\label{tab:image}
\centering
\small\setlength{\tabcolsep}{4pt}
\begin{tabular}{lrrrrr}
\toprule
Noise setting & $n/d$ & Init. & PLA & MTWF & TAF \\
\midrule
Laplace $0.2$ & 5 & 367.5 (1.2) & \textbf{75.9} (0.3) & 106.0 (0.4) & 104.1 (0.4) \\
Laplace $0.2$ & 10 & 235.2 (0.8) & \textbf{45.7} (0.1) & 73.0 (0.2) & 71.3 (0.2) \\
Laplace $0.2$ & 15 & 186.7 (0.5) & \textbf{34.9} (0.1) & 59.2 (0.2) & 58.2 (0.2) \\
\midrule
Laplace $0.5$ & 5 & 491.8 (1.6) & \textbf{194.8} (0.8) & 264.5 (1.3) & 234.5 (0.8) \\
Laplace $0.5$ & 10 & 310.5 (1.0) & \textbf{115.3} (0.4) & 179.8 (0.7) & 153.4 (0.4) \\
Laplace $0.5$ & 15 & 247.4 (0.7) & \textbf{87.9} (0.3) & 145.5 (0.4) & 125.3 (0.4) \\
\midrule
Cauchy $0.2$ & 5 & 469.8 (1.5) & \textbf{133.7} (0.7) & 226.9 (1.5) & 217.0 (1.4) \\
Cauchy $0.2$ & 10 & 296.5 (0.8) & \textbf{71.1} (0.2) & 142.0 (0.7) & 139.6 (0.4) \\
Cauchy $0.2$ & 15 & 236.4 (0.8) & \textbf{52.5} (0.2) & 111.3 (0.4) & 114.8 (0.5) \\
\midrule
Laplace $0.2$, $\zeta=0.05$ & 5 & 384.4 (1.3) & \textbf{90.6} (0.4) & 111.5 (0.3) & 118.4 (0.5) \\
Laplace $0.2$, $\zeta=0.05$ & 10 & 245.8 (0.8) & \textbf{51.2} (0.1) & 75.5 (0.3) & 77.4 (0.3) \\
Laplace $0.2$, $\zeta=0.05$ & 15 & 195.9 (0.5) & \textbf{38.5} (0.1) & 61.7 (0.1) & 62.6 (0.2) \\
\bottomrule
\end{tabular}
\end{table}

\section{Discussion}
\label{sec:discussion}

In this paper, we study robust estimation for phase retrieval with dense, heavy-tailed noise, where the empirical risk is nonsmooth and nonconvex. We show that the population risk grows quadratically around the signal set $\Thetastar=\{\thetastar,-\thetastar\}$, and that the empirical risk has the same growth outside a ball around each point of $\Thetastar$ of radius of order $\sqrt{d\log n/n}/\norm{\thetastar}$. Every stationary point of the empirical risk in a neighborhood of $\Thetastar$ lies in one of these balls, whose radius is locally minimax up to a logarithmic factor. These stationary points, and the points that are stationary up to a tolerance of order $o(n^{-1/2})$, have the same asymptotic linear representation, which gives confidence regions for the signal. These guarantees require neither a global minimizer of the empirical risk nor a moment of the noise, and they hold under Cauchy noise. To compute such a stationary point, we propose a tuning-free algorithm that starts from a spectral initialization and applies prox-linear updates. For Gaussian measurements, the initialization guarantees an initial point near $\Thetastar$, and the algorithm converges linearly. Its stopping rule is computed from the iterates, and it shows when the optimization error is small enough for the confidence regions to apply to the output. Under contamination, the estimation error grows at most linearly in the contamination level.

The paper shows how the geometry of an empirical risk around a population parameter determines both the progress of an optimization algorithm and the statistical accuracy of its output. Two parts of this analysis are not specific to phase retrieval. The convergence theorem of Section~\ref{sec:prox-general} holds for every weakly convex function that has quadratic growth and strong metric subregularity outside a ball, which is the form in which an empirical risk inherits these properties from its population risk. The limit theorem of Section~\ref{sec:inference} is stated for the LAD loss and a fixed dimension. Its proof rests on properties that are not specific to the LAD loss or to quadratic measurements. A similar approach therefore gives the limiting distribution of the approximate stationary points of other nonsmooth nonconvex $M$-estimators.

The analysis suggests several questions. For noiseless measurements, the risk is sharp and the prox-linear method converges quadratically \citep{DuchiRu19}. Under dense noise, the risk has quadratic growth and the method converges linearly. An open question is how these two regimes connect as the noise scale tends to zero. A global population analysis under dense noise would complement the local theory. An online counterpart would also be of interest. For stochastic variational inequalities whose solution map has a smooth localization, \citet{DavisDrJiang24} show that averaged stochastic forward--backward iterates behave like the sample average approximation. Whether a streaming method attains the limiting covariance of the stationary points without such a localization is open. An initialization guarantee for anisotropic designs, and uniform bounds that track the anisotropy of the design more sharply, would extend the computational and statistical guarantees. An extension to complex-valued signals, which are identified only up to a global phase \citep{CandesLiSo15}, and to Poisson noise, whose distribution depends on the sensing vector \citep{ChenCa17}, would bring the theory closer to optical applications.

\putbib[refs]
\end{bibunit}
\clearpage
\begin{appendices}
\begin{bibunit}[apalike]
\section{Proofs for Section~\ref{sec:setup}}
\label{app:variational}

\subsection{Proof of Lemma~\ref{lem:wc-facts}}

Let $f_\rho:=f+\frac\rho2\norm{\cdot}^2$, a finite convex function on $\R^d$, and recall $\partial f(\theta)=\partial f_\rho(\theta)-\rho\theta$.

\emph{Part (a).} For a finite convex function on $\R^d$ the subdifferential is nonempty, convex and compact at every point \citep[Theorem~23.4]{Rockafellar70}, and its graph is closed \citep[Theorem~24.4]{Rockafellar70}. Translation by the continuous map $\theta\mapsto-\rho\theta$ preserves these properties.

\emph{Part (b).} Since $\frac\rho2\norm{\theta+su}^2=\frac\rho2\norm{\theta}^2+s\rho\inner{\theta}{u}+\frac{\rho s^2}{2}\norm{u}^2$, the directional derivative $\dirder{f}{\theta}{u}$ exists if and only if $\dirder{f_\rho}{\theta}{u}$ does, and then $\dirder{f}{\theta}{u}=\dirder{f_\rho}{\theta}{u}-\rho\inner{\theta}{u}$. For finite convex $f_\rho$ the directional derivative exists, is finite, and equals $\max_{v\in\partial f_\rho(\theta)}\inner{v}{u}$ \citep[Theorem~23.4]{Rockafellar70}. Hence $\dirder{f}{\theta}{u}=\max_{v\in\partial f_\rho(\theta)}\inner{v-\rho\theta}{u}=\max_{w\in\partial f(\theta)}\inner{w}{u}$. The formula for the minimum follows by replacing $u$ with $-u$. For the distance formula let $K:=\partial f(\theta)$. If $0\in K$ both sides vanish (the right-hand side is $\le0$ by taking $v=0$ and $=0$ at $u=0$). If $0\notin K$, let $v_0$ be the projection of $0$ onto $K$. Then $\inner{v-v_0}{v_0}\ge0$ for all $v\in K$, and hence with $u_0:=v_0/\norm{v_0}$ one has $\min_{v\in K}\inner{v}{u_0}=\norm{v_0}=\dist(0,K)$, while for every $\norm{u}\le1$, $\min_{v\in K}\inner{v}{u}\le\inner{v_0}{u}\le\norm{v_0}$.

\emph{Part (c).} For a nonempty compact convex $K$, $0\in K$ if and only if $\max_{v\in K}\inner{v}{u}\ge0$ for every $u$, by the separating hyperplane theorem. Apply this with $K=\partial f(\theta)$ and (b). If $\theta$ is a local minimizer then $f(\theta+su)\ge f(\theta)$ for small $s>0$, and hence $\dirder{f}{\theta}{u}\ge0$ for every $u$.

\emph{Part (d).} Let $\varphi(t):=f_\rho(\theta_t)$, $t\in\R$, a finite convex function of one variable with right derivative $\varphi'_+(t)=\dirder{f_\rho}{\theta_t}{\theta_1-\theta_0}$. The right derivative of a finite convex function on $\R$ is nondecreasing and finite, hence bounded on $[0,1]$, and $\varphi(1)-\varphi(0)=\int_0^1\varphi'_+(t)\,dt$ \citep[Corollary~24.2.1]{Rockafellar70}. Since $\dirder{f_\rho}{\theta_t}{\theta_1-\theta_0}=\dirder{f}{\theta_t}{\theta_1-\theta_0}+\rho\inner{\theta_t}{\theta_1-\theta_0}$ and $\int_0^1\rho\inner{\theta_t}{\theta_1-\theta_0}\,dt=\frac\rho2(\norm{\theta_1}^2-\norm{\theta_0}^2)=f_\rho(\theta_1)-f(\theta_1)-f_\rho(\theta_0)+f(\theta_0)$, the first identity follows. The second holds since $\varphi'_+=\varphi'_-$ except at countably many $t$, and $\varphi'_-(t)=-\dirder{f_\rho}{\theta_t}{\theta_0-\theta_1}$, which by (b) equals $\rho\inner{\theta_t}{\theta_1-\theta_0}+\min_{v\in\partial f(\theta_t)}\inner{v}{\theta_1-\theta_0}$.

\emph{Part (e).} By Ekeland's variational principle \citep[Theorem~1.1]{Ekeland74}, see also \citet[Theorem~2.1.1]{BorweinZhu05}, applied to the continuous function $f$, bounded below, with $\epsilon=\tau$ and proximity radius $\tau/\gamma$, there is $\tilde\theta$ with $f(\tilde\theta)\le f(\theta)$, $\norm{\tilde\theta-\theta}\le\tau/\gamma$, and $f(\vartheta)+\gamma\norm{\vartheta-\tilde\theta}>f(\tilde\theta)$ for all $\vartheta\ne\tilde\theta$. Thus $\tilde\theta$ minimizes $h:=f+\gamma\norm{\cdot-\tilde\theta}$, which is $\rho$-weakly convex, and hence $0\in\partial h(\tilde\theta)$ by (c). By the sum rule for finite convex functions \citep[Theorem~23.8]{Rockafellar70}, $\partial(f_\rho+\gamma\norm{\cdot-\tilde\theta})(\tilde\theta)=\partial f_\rho(\tilde\theta)+\gamma\bB(0,1)$, hence $\partial h(\tilde\theta)=\partial f(\tilde\theta)+\gamma\bB(0,1)$ and $\dist(0,\partial f(\tilde\theta))\le\gamma$. \qed

\subsection{Proof of Lemma~\ref{lem:selection}}

Let $f_j$ be $\rho$-weakly convex (a common $\rho$ may be used, since $\rho$-weak convexity implies $\rho'$-weak convexity for $\rho'\ge\rho$ and $\partial f_j$ does not depend on $\rho$). Fix $\theta\in\Ocal$ and $u\in\Sphere^{d-1}$, and let $s_0>0$ be such that $\theta+su\in\Ocal$ for $s\in[0,s_0]$. For $j=1,2$ consider the finite convex function $\varphi_j(s):=f_j(\theta+su)+\frac\rho2\norm{\theta+su}^2$, $s\in\R$. Its one-sided derivatives are, by Lemma~\ref{lem:wc-facts}(b),
\[
  \varphi_j'^{+}(s)=\dirder{f_j}{\theta+su}{u}+\rho\inner{\theta+su}{u},\qquad
  \varphi_j'^{-}(s)=-\dirder{f_j}{\theta+su}{-u}+\rho\inner{\theta+su}{u},
\]
and $\varphi_j'^{-}(s)\le\varphi_j'^{+}(s)$. Since $g_j(\theta+su)\in\partial f_j(\theta+su)$, Lemma~\ref{lem:wc-facts}(b) gives
\begin{equation}
\label{eq:sandwich}
  \varphi_j'^{-}(s)\le\inner{g_j(\theta+su)}{u}+\rho\inner{\theta+su}{u}\le\varphi_j'^{+}(s),\qquad s\in[0,s_0].
\end{equation}
For a finite convex function of one variable the right derivative is right-continuous and $\varphi_j'^{-}(s)\to\varphi_j'^{+}(0)$ as $s\downarrow0$ \citep[Theorem~24.1]{Rockafellar70}. Letting $s\downarrow0$ in \eqref{eq:sandwich} therefore gives $\inner{g_j(\theta+su)}{u}\to\dirder{f_j}{\theta}{u}$, and hence
\[
  \big|\dirder{f_1}{\theta}{u}-\dirder{f_2}{\theta}{u}\big|=\lim_{s\downarrow0}\big|\inner{g_1(\theta+su)-g_2(\theta+su)}{u}\big|\le\sup_{\vartheta\in\Ocal}\norm{g_1(\vartheta)-g_2(\vartheta)} .
\]
By Lemma~\ref{lem:wc-facts}(b), $\dirder{f_j}{\theta}{\cdot}$ is the support function of the nonempty compact convex set $\partial f_j(\theta)$, and for such sets $\dH(K_1,K_2)=\sup_{\norm{u}=1}|h_{K_1}(u)-h_{K_2}(u)|$ \citep[Lemma~1.8.14]{Schneider14}. Taking the supremum over $u\in\Sphere^{d-1}$ and then over $\theta\in\Ocal$ proves the claim. \qed

\subsection{Proof of Lemma~\ref{lem:structure}}

Throughout, $r(\theta)=y-\inner{X}{\theta}^2$ and $\nabla r(\theta)=-2\inner{X}{\theta}X$. For $\theta,\theta'\in\R^d$ the exact expansion of the quadratic gives
\begin{equation}
\label{eq:quad-expansion}
  r(\theta')=r(\theta)+\inner{\nabla r(\theta)}{\theta'-\theta}-\inner{X}{\theta'-\theta}^2 .
\end{equation}

\emph{Part (i) and the inclusion $g(\theta)\in\partial\Fpop(\theta)$.} Finiteness of $\Fpop$ was noted after \eqref{eq:F}. Fix $\theta,\theta'$ and set $\varsigma:=\Psi'_+(r(\theta))$, a Borel function of $(X,y)$ with $|\varsigma|\le1$. The subgradient inequality for $\Psi$ at $r(\theta)$ and \eqref{eq:quad-expansion} give, pointwise,
\begin{align*}
  \Psi(r(\theta'))-\Psi(r(\thetastar))&\ \ge\ \Psi(r(\theta))-\Psi(r(\thetastar))+\varsigma\inner{\nabla r(\theta)}{\theta'-\theta}-\varsigma\inner{X}{\theta'-\theta}^2\\
  &\ \ge\ \Psi(r(\theta))-\Psi(r(\thetastar))+\varsigma\inner{\nabla r(\theta)}{\theta'-\theta}-\inner{X}{\theta'-\theta}^2 .
\end{align*}
All terms are integrable, since $|\varsigma\inner{\nabla r(\theta)}{\theta'-\theta}|\le2|\inner{X}{\theta}||\inner{X}{\theta'-\theta}|$ and $\E\norm{X}^2<\infty$. Taking expectations,
\[
 \begin{aligned}\Fpop(\theta')&\ge\Fpop(\theta)+\inner{g(\theta)}{\theta'-\theta}-(\theta'-\theta)^\top\Sigma(\theta'-\theta)\ge\Fpop(\theta)+\inner{g(\theta)}{\theta'-\theta}-\opnorm{\Sigma}\norm{\theta'-\theta}^2.\end{aligned}
\]
With $\rho:=2\opnorm{\Sigma}$ and $\Fpop_\rho:=\Fpop+\frac\rho2\norm{\cdot}^2$ this reads $\Fpop_\rho(\theta')\ge\Fpop_\rho(\theta)+\inner{g(\theta)+\rho\theta}{\theta'-\theta}$ for all $\theta,\theta'$, since $\frac\rho2\norm{\theta'}^2-\frac\rho2\norm{\theta}^2-\frac\rho2\norm{\theta'-\theta}^2=\rho\inner{\theta}{\theta'-\theta}$. A function admitting an affine minorant that is exact at every point is convex. Hence $\Fpop_\rho$ is convex, i.e., $\Fpop$ is $\rho$-weakly convex, and $g(\theta)+\rho\theta\in\partial\Fpop_\rho(\theta)$, i.e., $g(\theta)\in\partial\Fpop(\theta)$. The same argument with the empirical measure in place of the distribution of $(X,y)$ gives the statements for $\Fn$ and $g_n$.

\emph{Part (ii).} Fix $\theta,u$ and $s\in(0,1]$. By \eqref{eq:quad-expansion} with $\theta'=\theta+su$, $r(\theta+su)=r(\theta)+sb-s^2w$ with $b:=\inner{\nabla r(\theta)}{u}$ and $w:=\inner{X}{u}^2$. Hence
\[
\begin{aligned}\frac{\Psi(r(\theta+su))-\Psi(r(\theta))}{s}&=\frac{\Psi(r(\theta)+sb)-\Psi(r(\theta))}{s}+\frac{\Psi(r(\theta)+sb-s^2w)-\Psi(r(\theta)+sb)}{s}.\end{aligned}
\]
The first term converges to $\Psi'(r(\theta);b)$ as $s\downarrow0$, by convexity of $\Psi$. The second is bounded by $sw\to0$. The whole quotient is bounded in absolute value by $(|b|+w)\le (2|\inner{X}{\theta}||\inner{X}{u}|+\inner{X}{u}^2)$, which is integrable. Since $\Fpop(\theta+su)-\Fpop(\theta)=\E[\Psi(r(\theta+su))-\Psi(r(\theta))]$, dominated convergence yields $\dirder{\Fpop}{\theta}{u}=\E[\Psi'(r(\theta);\inner{\nabla r(\theta)}{u})]$. The formula for $\Fn$ is the same computation with the empirical measure (a finite sum).

\emph{Part (iii).} The inclusions were shown in (i). For \eqref{eq:subdiff-Fn}, let $K$ denote the right-hand side. It is the image of the compact convex set $\prod_i\partial\Psi(r_i(\theta))\subseteq\R^n$ under a linear map, hence compact and convex, and its support function is
\begin{align*}
  h_K(u)&=\max_{\varsigma_i\in\partial\Psi(r_i(\theta)),\,i\le n}\ \frac1n\sum_{i=1}^n\varsigma_i\inner{\nabla r_i(\theta)}{u}=\frac1n\sum_{i=1}^n\ \max_{\varsigma_i\in\partial\Psi(r_i(\theta))}\varsigma_i\inner{\nabla r_i(\theta)}{u}\\
  &=\frac1n\sum_{i=1}^n\Psi'\big(r_i(\theta);\inner{\nabla r_i(\theta)}{u}\big)=\dirder{\Fn}{\theta}{u},
\end{align*}
by (ii). By Lemma~\ref{lem:wc-facts}(b), $\dirder{\Fn}{\theta}{\cdot}$ is the support function of $\partial\Fn(\theta)$. Two nonempty compact convex sets with the same support function coincide, and hence $\partial\Fn(\theta)=K$.

\emph{Part (iv).} By \eqref{eq:quad-expansion}, $r_i(\theta')+\inner{\nabla r_i(\theta')}{\theta-\theta'}-r_i(\theta)=\inner{X_i}{\theta-\theta'}^2$, and hence by the Lipschitz property of $\Psi$,
\[
  |\Fn(\theta;\theta')-\Fn(\theta)|\le\frac1n\sum_{i=1}^n\inner{X_i}{\theta-\theta'}^2=(\theta-\theta')^\top\Sigma_n(\theta-\theta')\le \opnorm{\Sigma_n}\norm{\theta-\theta'}^2 .
\]
Convexity of $\theta\mapsto\Fn(\theta;\theta')$ is clear, as $\Psi$ is convex and the argument is affine in $\theta$. \qed

\section{Proofs for Section~\ref{sec:population}}
\label{app:population}

Throughout this appendix Assumptions~\ref{ass:loss}--\ref{ass:ident} are in force. We write $\kappa_Z:=\uvs+1/\Tw$.

\begin{lemma}[Properties of $Z$]
\label{lem:Z}
\begin{enumerate}[label=(\alph*),nosep]
\item The function $Z$ is convex, $1$-Lipschitz, $Z(0)=0$ and $Z\ge0$ on $\R$. Moreover, for all $t\in\R$,
\[
  \lvs t^2\ind{|t|\le\Tw}\ \le\ Z(t)\ \le\ \kappa_Z\,t^2,\qquad Z(2t)\le4\kappa_Z\,t^2 .
\]
\item Let $\varsigma:\R\to\R$ be Borel with $\varsigma(a)\in\partial\Psi(a)$ for all $a$, and let $z_\varsigma(t):=\E[\varsigma(\xi+t)]$. Then $0\le t\,z_\varsigma(t)\le Z(2t)$ and $|z_\varsigma(t)|\le4\kappa_Z|t|$ for all $t\in\R$.
\item The loss is bounded below, $\inf_\R\Psi>-\infty$. Consequently $\Fn\ge\inf\Psi$ on $\R^d$.
\end{enumerate}
\end{lemma}

\begin{proof}
\emph{Part (a).} Convexity and the Lipschitz property are inherited from $\Psi$ by integration, and $Z(0)=0$. By \eqref{eq:Z-bounds}, $Z\ge0$ on $[-\Tw,\Tw]$, and hence $0$ is a local, hence global, minimizer of the convex function $Z$, and $Z\ge0$ on $\R$. This gives the lower bound. For $|t|\le\Tw$ the upper bound is \eqref{eq:Z-bounds}. For $|t|>\Tw$, $Z(t)\le |t|=t^2/|t|<t^2/\Tw$. The bound on $Z(2t)$ is the upper bound evaluated at $2t$.

\emph{Part (b).} Fix $t$ and $a\in\R$. The subgradient inequality for $\Psi$ at $a+t$, applied with the points $a+2t$ and $a$, gives $\Psi(a+2t)-\Psi(a+t)\ge\varsigma(a+t)\,t\ge\Psi(a+t)-\Psi(a)$. Taking $a=\xi$ and expectations, $Z(2t)-Z(t)\ge t\,z_\varsigma(t)\ge Z(t)\ge0$, whence $0\le tz_\varsigma(t)\le Z(2t)\le4\kappa_Zt^2$ by (a). For $t\ne0$ this gives $|z_\varsigma(t)|\le4\kappa_Z|t|$. For $t=0$, note that $z_+(t):=\E\Psi'_+(\xi+t)$ is nondecreasing in $t$, and hence $z_+(0)\le z_+(t)\le4\kappa_Zt$ for every $t>0$, whence $z_+(0)\le0$. Symmetrically $z_-(0)\ge0$ for $z_-(t):=\E\Psi'_-(\xi+t)$. Since $z_-(0)\le z_\varsigma(0)\le z_+(0)$, we get $z_\varsigma(0)=0$.

\emph{Part (c).} If $\inf\Psi=-\infty$, then, $\Psi$ being convex on $\R$, either $\Psi(u)\to-\infty$ as $u\to\infty$ or as $u\to-\infty$. By symmetry consider the former. Then $\Psi'_+(u)<0$ for every $u$ (otherwise $\Psi$ would be nondecreasing on a half-line), and hence $\Psi$ is strictly decreasing and $Z(t)=\E[\Psi(\xi+t)-\Psi(\xi)]<0$ for $t>0$, contradicting (a).
\end{proof}

\subsection{Proof of Theorem~\ref{thm:population}}

By symmetry it suffices to treat $s=1$: indeed $r(-\theta)=r(\theta)$ implies $\Fpop(-\theta)=\Fpop(\theta)$, $\nabla r(-\theta)=-\nabla r(\theta)$ and hence $\dirder{\Fpop}{-\theta}{u}=\dirder{\Fpop}{\theta}{-u}$ and $\partial\Fpop(-\theta)=-\partial\Fpop(\theta)$, and hence all three statements for $\theta$ near $-\thetastar$ follow from those for $-\theta$ near $\thetastar$. Fix $\theta$ with $\norm{\delta}\le\Rz\norm{\thetastar}$, $\delta=\theta-\thetastar$, and write $W:=W(\theta)=\inner{X}{\thetastar}^2-\inner{X}{\theta}^2$ and $U:=\inner{X}{\delta}^2$. Assumption~\ref{ass:design} implies the moment bounds $\E\inner{X}{u}^{2k}\le k!\,\sX^{2k}\norm{u}^{2k}$ for every $u\in\R^d$ and integer $k\ge1$, since $t^k\le k!\,(e^t-1)$ for $t\ge0$. In particular $\E\inner{X}{u}^2\le\sX^2\norm{u}^2$, $\E\inner{X}{u}^4\le2\sX^4\norm{u}^4$ and $\E\inner{X}{u}^6\le6\sX^6\norm{u}^6$. The fourth-moment bound and the Cauchy--Schwarz inequality give $\lambda\le2$ in Assumption~\ref{ass:ident}, and hence $\Rz<1$. Consequently $\norm{\delta}\le\norm{\thetastar}$ and $\norm{\theta+\thetastar}\le3\norm{\thetastar}$. We also use the identities
\begin{equation}
\label{eq:W-identities}
\begin{aligned} W&=-\inner{X}{\delta}\inner{X}{\theta+\thetastar}=-2\inner{X}{\thetastar}\inner{X}{\delta}-\inner{X}{\delta}^2,\\ \inner{\nabla r(\theta)}{\delta}&=-2\inner{X}{\theta}\inner{X}{\delta}=W-U.\end{aligned}
\end{equation}

\paragraph{Proof of \eqref{eq:pop-qg}}
By \eqref{eq:F-excess} and Lemma~\ref{lem:Z}(a),
\[
  \Fpop(\theta)-\Fpop(\thetastar)=\E Z(W)\ge\lvs\,\E\big[W^2\ind{|W|\le\Tw}\big]\ge\lvs\Big(\E W^2-\frac{\E|W|^3}{\Tw}\Big),
\]
where we used $W^2\ind{|W|>\Tw}\le|W|^3/\Tw$.
Assumption~\ref{ass:ident} gives
\[
 \E[\inner{X}{\thetastar}^2\inner{X}{\delta}^2]\ge\lambda\sX^4\norm{\thetastar}^2\norm{\delta}^2.
\]
Expanding $W^2$ by \eqref{eq:W-identities} and using $\E\inner{X}{\delta}^4\ge0$,
\begin{align*}
  \E W^2&\ge4\lambda\sX^4\norm{\thetastar}^2\norm{\delta}^2-4\big|\E[\inner{X}{\thetastar}\inner{X}{\delta}^3]\big|\\
  &\ge4\lambda\sX^4\norm{\thetastar}^2\norm{\delta}^2-4\sqrt{\E\inner{X}{\thetastar}^2}\sqrt{\E\inner{X}{\delta}^6}\\
  &\ge4\lambda\sX^4\norm{\thetastar}^2\norm{\delta}^2-4\sqrt6\,\sX^4\norm{\thetastar}\norm{\delta}^3 .
\end{align*}
By the Cauchy--Schwarz inequality, $\E|W|^3\le\sqrt{\E\inner{X}{\delta}^6\,\E\inner{X}{\theta+\thetastar}^6}\le6\sX^6\norm{\delta}^3\norm{\theta+\thetastar}^3\le162\,\sX^6\norm{\thetastar}^3\norm{\delta}^3$. Hence
\[
  \Fpop(\theta)-\Fpop(\thetastar)\ge\lvs\norm{\delta}^2\Big(4\lambda\sX^4\norm{\thetastar}^2-\Big[4\sqrt6\,\sX^4\norm{\thetastar}+\frac{162\,\sX^6\norm{\thetastar}^3}{\Tw}\Big]\norm{\delta}\Big).
\]
Since $\norm{\delta}\le\Rz\norm{\thetastar}\le\frac{\lambda}{81}\cdot\frac{\Tw}{\Tw+\sX^2\norm{\thetastar}^2}\norm{\thetastar}$ and $4\sqrt6<162$, the bracket times $\norm{\delta}$ is at most $162\sX^4\norm{\thetastar}^2\big(1+\sX^2\norm{\thetastar}^2/\Tw\big)\Rz\le2\lambda\sX^4\norm{\thetastar}^2$. Therefore $\Fpop(\theta)-\Fpop(\thetastar)\ge2\lvs\lambda\sX^4\norm{\thetastar}^2\norm{\delta}^2=2\mu\norm{\delta}^2$.

\paragraph{Proof of \eqref{eq:pop-msr}}
By Lemma~\ref{lem:wc-facts}(b) and Lemma~\ref{lem:structure}(ii), with $\Psi'(a;b)=\max_{\varsigma\in\partial\Psi(a)}\varsigma b$ and \eqref{eq:W-identities},
\[
  \min_{v\in\partial\Fpop(\theta)}\inner{v}{\delta}=-\dirder{\Fpop}{\theta}{-\delta}=-\E\Big[\max_{\varsigma\in\partial\Psi(\xi+W)}\varsigma\,(U-W)\Big]=\E\Big[\min_{\varsigma\in\partial\Psi(\xi+W)}\varsigma\,(W-U)\Big].
\]
Since $U\ge0$, for every $a$ one has 
\[
\min_{\varsigma\in\partial\Psi(a)}\varsigma(W-U)\ge\min_{\varsigma\in\partial\Psi(a)}\varsigma W-U\max_{\varsigma\in\partial\Psi(a)}\varsigma=\min_{\varsigma\in\partial\Psi(a)}\varsigma W-U\Psi'_+(a).
\]
The subgradient inequality at $a=\xi+W$ gives $\varsigma W\ge\Psi(\xi+W)-\Psi(\xi)$ for every $\varsigma\in\partial\Psi(\xi+W)$. Both $|\min_\varsigma\varsigma W|\le |W|$ and $U\Psi'_+(\xi+W)\le U$ are integrable, and hence
\[
  \min_{v\in\partial\Fpop(\theta)}\inner{v}{\delta}\ge\E\big[\Psi(\xi+W)-\Psi(\xi)\big]-\E\big[U\,\Psi'_+(\xi+W)\big]=\Fpop(\theta)-\Fpop(\thetastar)-\E\big[U\,z_+(W)\big],
\]
where $z_+(t)=\E\Psi'_+(\xi+t)$ and we used that $U,W$ are functions of $X$, independent of $\xi$. By Lemma~\ref{lem:Z}(b), $|z_+(t)|\le4\kappa_Z|t|$, and hence by the Cauchy--Schwarz inequality
\begin{align*}
  \big|\E[U z_+(W)]\big|&\le4\kappa_Z\,\E\big[\inner{X}{\delta}^2\,|\inner{X}{\delta}|\,|\inner{X}{\theta+\thetastar}|\big]\\
  &\le4\kappa_Z\sqrt{\E\inner{X}{\delta}^6}\sqrt{\E\inner{X}{\theta+\thetastar}^2}\le12\sqrt6\,\kappa_Z\sX^4\norm{\thetastar}\norm{\delta}^3 .
\end{align*}
Combining with \eqref{eq:pop-qg} and $\norm{\delta}\le\Rz\norm{\thetastar}\le\frac{\lvs\lambda}{81\kappa_Z}\norm{\thetastar}$, and since $12\sqrt6<81$,
\[
  \min_{v\in\partial\Fpop(\theta)}\inner{v}{\delta}\ge2\mu\norm{\delta}^2-12\sqrt6\,\kappa_Z\sX^4\norm{\thetastar}\norm{\delta}^3\ge2\mu\norm{\delta}^2-\lvs\lambda\sX^4\norm{\thetastar}^2\norm{\delta}^2=\mu\norm{\delta}^2 .
\]
Finally, $\dist(0,\partial\Fpop(\theta))\ge\min_{v\in\partial\Fpop(\theta)}\inner{v}{\delta/\norm{\delta}}\ge\mu\norm{\delta}$ for $\delta\ne0$ by Lemma~\ref{lem:wc-facts}(b), and the inequality is trivial for $\delta=0$. In particular $0\notin\partial\Fpop(\theta)$ for $0<\norm{\delta}\le\Rz\norm{\thetastar}$, which proves the uniqueness claim.

\paragraph{Proof of the first bound in \eqref{eq:pop-upper}}
By the Cauchy--Schwarz inequality and \eqref{eq:W-identities}, $\E W^2\le\sqrt{\E\inner{X}{\delta}^4\,\E\inner{X}{\theta+\thetastar}^4}\le2\sX^4\norm{\delta}^2\norm{\theta+\thetastar}^2\le18\sX^4\norm{\thetastar}^2\norm{\delta}^2$. Lemma~\ref{lem:Z}(a) then gives
\[
  \Fpop(\theta)-\Fpop(\thetastar)=\E Z(W)\le\kappa_Z\E W^2\le18\kappa_Z\sX^4\norm{\thetastar}^2\norm{\delta}^2\le\bar\mu\norm{\delta}^2.
\]

\paragraph{Proof of the second bound in \eqref{eq:pop-upper}}
Fix a unit vector $u$ and define $b:=-2\inner{X}{\theta}\inner{X}{u}$. By Lemma~\ref{lem:structure}(ii), $\dirder{\Fpop}{\theta}{u}=\E[\Psi'(\xi+W;b)]$, where $\Psi'(\xi+W;b)$ equals $b\Psi'_+(\xi+W)$ if $b\ge0$ and $b\Psi'_-(\xi+W)$ if $b<0$. By independence and Lemma~\ref{lem:Z}(b), $|\E[\Psi'(\xi+W;b)\mid X]|\le4\kappa_Z|W||b|=8\kappa_Z|W|\,|\inner{X}{\theta}\inner{X}{u}|$.
Consequently, by the Cauchy--Schwarz inequality and $\E\inner{X}{a}^4\le2\sX^4\norm{a}^4$, $a\in\R^d$, applied to both factors,
\begin{align*}
 |\dirder{\Fpop}{\theta}{u}|&\le8\kappa_Z
 (\E W^2)^{1/2}\big(\E[\inner{X}{\theta}^2\inner{X}{u}^2]\big)^{1/2}\\
 &\le16\kappa_Z\sX^4\norm{\delta}\norm{\theta+\thetastar}\norm{\theta}
 \le96\kappa_Z\sX^4\norm{\thetastar}^2\norm{\delta}\le\bar\mu\norm{\delta}.
\end{align*}
Here $\norm{\theta}\le2\norm{\thetastar}$ and $\norm{\theta+\thetastar}\le3\norm{\thetastar}$. Taking the supremum of the support function over unit directions proves the assertion. \qed

\section{Proofs for Section~\ref{sec:uniform}: uniform convergence of subdifferentials}
\label{app:uniform}

Throughout, the observations $Z_i=(X_i,y_i)$ are independent copies of $Z=(X,y)$. The matrices $M_n(A)$ and $M(A)$ are defined in \eqref{eq:MnA}. For a real random variable $Y$, $\norm{Y}_{\psi_1}:=\inf\{c>0:\E\exp(|Y|/c)\le2\}$. Assumption~\ref{ass:design} states that $\norm{\inner{X}{u}^2}_{\psi_1}\le\sX^2$ for every unit $u$.

\subsection{Two combinatorial lemmas}

\begin{lemma}[VC dimension of the residual class]
\label{lem:vc}
Let $\Wcal:=\{A_{\theta,t}:\theta\in\R^d,\ t\in\R\}$ with $A_{\theta,t}=\{(x,y')\in\R^d\times\R:\ y'-\inner{x}{\theta}^2\ge t\}$. Then no set of $8(d+1)$ points of $\R^d\times\R$ is shattered by $\Wcal$. In particular $\vc(\Wcal)<8(d+1)\le16d$.
\end{lemma}

\begin{proof}
We use Warren's theorem \citep[Theorem~3]{Warren68}: if $p_1,\dots,p_m$ are real polynomials in $k$ variables of degree at most $\ell$, and $m\ge k$, then at most $(4e\ell m/k)^k$ strict sign vectors $(\sgn p_1(z),\dots,\sgn p_m(z))\in\{-1,1\}^m$ are realized at points where no polynomial vanishes.

Suppose that $N:=8(d+1)$ points $(x_j,y'_j)$, $j\le N$, are shattered by $\Wcal$, and consider the polynomials $p_j(\theta,t):=y'_j-\inner{x_j}{\theta}^2-t$ in the $k=d+1$ variables $(\theta,t)$, each of degree $\ell=2$. For every $S\subseteq[N]$ there is $(\theta_S,t_S)$ with $p_j(\theta_S,t_S)\ge0$ for $j\in S$ and $p_j(\theta_S,t_S)<0$ for $j\notin S$. Choose $\epsilon_S>0$ smaller than $\min_{j\notin S}|p_j(\theta_S,t_S)|$ (any $\epsilon_S>0$ if $S=[N]$). Then $p_j(\theta_S,t_S-\epsilon_S)=p_j(\theta_S,t_S)+\epsilon_S$ is positive for $j\in S$ and negative for $j\notin S$. Hence all $2^N$ sign vectors are realized on the set where no $p_j$ vanishes, and Warren's theorem gives $2^N\le(8eN/(d+1))^{d+1}=(64e)^{d+1}$. But $\log_2(64e)=6+\log_2e<7.45<8$, and hence $(64e)^{d+1}<2^{8(d+1)}=2^N$, a contradiction. A class that shatters no set of $N$ points shatters no set of more than $N$ points, and hence $\vc(\Wcal)<N$.
\end{proof}

\begin{lemma}[Countable approximation]
\label{lem:countable}
Let $\Wcal_0:=\{A_{\theta,t}:\theta\in\mathbb Q^d,\ t\in\mathbb Q\}$. For every $(\theta,t)\in\R^d\times\R$ there is a sequence $(\theta_k,t_k)$ in $\mathbb Q^d\times\mathbb Q$ with $\indA{A_{\theta_k,t_k}}\to\indA{A_{\theta,t}}$ pointwise on $\R^d\times\R$. Likewise, for the class $\Wcal_1:=\{\{(x,y'):y'\le\tau\}:\tau\in\R\}$ of VC dimension one, the subclass with $\tau\in\mathbb Q$ has the same property.
\end{lemma}

\begin{proof}
Choose $\theta_k\in\mathbb Q^d$ with $\norm{\theta_k-\theta}\le k^{-2}$ and $t_k\in\mathbb Q\cap[t-2/k,t-1/k]$. Fix $(x,y')$ and let $a:=\norm{x}^2(2\norm{\theta}+1)$, and hence $|\inner{x}{\theta_k}^2-\inner{x}{\theta}^2|\le\norm{x}^2\norm{\theta_k-\theta}(\norm{\theta_k}+\norm{\theta})\le a/k^2$ for all $k\ge1$. If $y'-\inner{x}{\theta}^2\ge t$, then $y'-\inner{x}{\theta_k}^2\ge t-a/k^2\ge t-1/k\ge t_k$ for all $k\ge a$, and hence the indicators equal $1$ eventually. If $y'-\inner{x}{\theta}^2=t-\gamma$ with $\gamma>0$, then $y'-\inner{x}{\theta_k}^2\le t-\gamma+a/k^2<t-2/k\le t_k$ as soon as $a/k^2+2/k<\gamma$, and hence the indicators equal $0$ eventually. For $\Wcal_1$ take rational $\tau_k\downarrow\tau$. Then $\ind{y'\le\tau_k}\to\ind{y'\le\tau}$ for every $y'$.
\end{proof}

\subsection{Proof of Lemma~\ref{lem:uniform-cov}}

The countable approximation assumption and dominated convergence give
\[
 \sup_{A\in\Wcal}\opnorm{M_n(A)-M(A)}
 =\sup_{A\in\Wcal_0}\opnorm{M_n(A)-M(A)},
\]
and hence this supremum is measurable. Apply \citet[Theorem~9]{Ruan26} with $\mathcal Z_1=\R^d$, $\mathcal Z_2=B(0,1)$, $z_{2,0}=0$, and
\[
 w(v;Z)=XX^\top v,\qquad w(0;Z)=0.
\]
For unit $u$ and $v\ne v'$, let $b=(v-v')/\norm{v-v'}$. Assumption~\ref{ass:design} and Cauchy--Schwarz imply
\begin{align*}
 \E\exp\Bigl(\frac{\bigl|\inner{u}{w(v;Z)-w(v';Z)}\bigr|}
 {\sX^2\norm{v-v'}}\Bigr)
 &\le\E\exp\Bigl(\frac{\inner{X}{u}^2+\inner{X}{b}^2}{2\sX^2}\Bigr)\\
 &\le\bigl(\E e^{\inner{X}{u}^2/\sX^2}
                 \E e^{\inner{X}{b}^2/\sX^2}\bigr)^{1/2}\le2.
\end{align*}
Thus the increment parameter is $\sigma=\sX^2$, the center parameter is zero, and both parameter maps are continuous. The process in that theorem satisfies
\[
 K_n(a,v,t)-K(a,v,t)
 =\Bigl(M_n\bigl(\{q(a;Z)\ge t\}\bigr)
       -M\bigl(\{q(a;Z)\ge t\}\bigr)\Bigr)v.
\]
Consequently, for $\delta\in(0,1)$, with probability at least $1-\delta$,
\begin{align*}
 \sup_{A\in\Wcal}\opnorm{M_n(A)-M(A)}
 &=\sup_{a,t,\,\norm{v}<1}\norm{K_n(a,v,t)-K(a,v,t)}\\
 &\le C\sX^2\max\bigl\{\Delta,\Delta^2\bigr\},
 \qquad \text{where }
 \Delta^2=\frac{d+\vc(\Wcal)\log n+\log(1/\delta)}{n}.
\end{align*}
Taking $\delta=n^{-d}$ and using $n\ge2$ proves the lemma after increasing the absolute constant. For the residual class take $q(a;(x,y'))=y'-\inner{x}{a}^2$. For the response half-lines take $q(a;(x,y'))=-y'$, independent of $a$. Neither choice requires a moment condition on $y$. \qed

\subsection{Proof of Theorem~\ref{thm:uniform}}

Let $\Ecal_n$ be the event that $\sup_{A\in\Wcal}\opnorm{M_n(A)-M(A)}\le C_0\sX^2\big(\sqrt{17d\log n/n}+17d\log n/n\big)\le17C_0\sX^2\Kn$, which has probability at least $1-n^{-d}$ by Lemmas~\ref{lem:vc}, \ref{lem:countable} and~\ref{lem:uniform-cov} with $V=16d$. We show that \eqref{eq:uniform} holds on $\Ecal_n$ with $C_1:=102C_0$.

\emph{The sample covariance.} For fixed $\theta$, $\indA{A_{\theta,t}}\uparrow1$ pointwise as $t\to-\infty$, and hence $M_n(A_{\theta,t})\to\Sigma_n$ and $M(A_{\theta,t})\to\Sigma$ by dominated convergence (the entries of $XX^\top$ are dominated by $\norm{X}^2$). Hence $\opnorm{\Sigma_n-\Sigma}\le\sup_{A\in\Wcal}\opnorm{M_n(A)-M(A)}\le17C_0\sX^2\Kn$ on $\Ecal_n$.

\emph{The selections as mixtures.} Let $\ell:=\Psi'_+$, a nondecreasing right-continuous function with $|\ell|\le1$, and let $\ell(\pm\infty):=\lim_{a\to\pm\infty}\ell(a)$. Let $\nu$ be the Lebesgue--Stieltjes measure of $\ell$, the finite Borel measure on $\R$ with $\nu((a,b])=\ell(b)-\ell(a)$ for $a<b$. Then $\nu(\R)=\ell(+\infty)-\ell(-\infty)\le2$ and, by right-continuity, $\nu((-\infty,a])=\ell(a)-\ell(-\infty)$, i.e.,
\[
  \ell(a)=\ell(-\infty)+\int\ind{a\ge t}\,\nu(dt)\qquad\text{for all }a\in\R .
\]
Since $\{r_i(\theta)\ge t\}=\{Z_i\in A_{\theta,t}\}$ and $\nabla r_i(\theta)=-2X_iX_i^\top\theta$, the selection $g_n$ of \eqref{eq:selections} satisfies
\[
  g_n(\theta)=-\frac2n\sum_{i=1}^n\ell(r_i(\theta))X_iX_i^\top\theta=-2\Big[\ell(-\infty)\Sigma_n+\int M_n(A_{\theta,t})\,\nu(dt)\Big]\theta .
\]
Likewise $g(\theta)=-2\E[\ell(r(\theta))XX^\top]\theta$, and by the Fubini--Tonelli theorem, applicable entrywise since $\E\int\ind{r(\theta)\ge t}|X_jX_k|\,\nu(dt)\le2\,\E|X_jX_k|<\infty$,
\[
  \E\big[\ell(r(\theta))XX^\top\big]=\ell(-\infty)\Sigma+\int M(A_{\theta,t})\,\nu(dt).
\]
Subtracting gives \eqref{eq:mixture}, and therefore, on $\Ecal_n$, for every $\theta\in\R^d$,
\begin{equation}
\label{eq:gn-g-bound}
\begin{split}
 \norm{g_n(\theta)-g(\theta)}
 &\le2\norm{\theta}\Big[|\ell(-\infty)|\opnorm{\Sigma_n-\Sigma}
       +\nu(\R)\sup_{A\in\Wcal}\opnorm{M_n(A)-M(A)}\Big]\\
 &\le6\norm{\theta}\cdot17C_0\sX^2\Kn.
\end{split}
\end{equation}

\emph{From selections to subdifferentials.} By Lemma~\ref{lem:structure}, $\Fn$ and $\Fpop$ are weakly convex and $g_n(\theta)\in\partial\Fn(\theta)$, $g(\theta)\in\partial\Fpop(\theta)$ for every $\theta$. Fix $\varrho>0$ and apply Lemma~\ref{lem:selection} on the open ball $\Ocal=B(0,\varrho)$: by \eqref{eq:gn-g-bound}, on $\Ecal_n$,
\[
  \sup_{\norm{\theta}<\varrho}\dH\big(\partial\Fn(\theta),\partial\Fpop(\theta)\big)\le\sup_{\norm{\theta}<\varrho}\norm{g_n(\theta)-g(\theta)}\le102C_0\sX^2\,\varrho\,\Kn .
\]
Given $\theta\ne0$ this holds for every $\varrho>\norm{\theta}$. Letting $\varrho\downarrow\norm{\theta}$ yields
\[
  \dH\big(\partial\Fn(\theta),\partial\Fpop(\theta)\big)\le C_1\sX^2\norm{\theta}\Kn,\qquad C_1:=102C_0 .
\] For $\theta=0$ both subdifferentials equal $\{0\}$, since $\nabla r_i(0)=0$ and $\nabla r(0)=0$ make all directional derivatives in Lemma~\ref{lem:structure}(ii) vanish. This proves \eqref{eq:uniform} on $\Ecal_n$. \qed

\section{Proofs for empirical landscape and rates of stationary points}
\label{app:empirical}

\subsection{Proof of Theorem~\ref{thm:landscape}}

Work on $\Ecal_n$ and fix $s\in\{-1,1\}$ and $\theta$ with $\norm{\delta}\le\Rz\norm{\thetastar}$, $\delta=\theta-s\thetastar$. Since $\Rz<1$, $\norm{\theta}\le(1+\Rz)\norm{\thetastar}\le2\norm{\thetastar}$, and hence \eqref{eq:uniform} gives $\dH(\partial\Fn(\theta),\partial\Fpop(\theta))\le2C_1\sX^2\norm{\thetastar}\Kn=\eps_n$. By Lemma~\ref{lem:wc-facts}(b) and the identification of support functions with directional derivatives, for every $v\in\partial\Fn(\theta)$,
\begin{align*}
 \inner{v}{\delta}&\ge\min_{w\in\partial\Fn(\theta)}\inner{w}{\delta}
 =-\dirder{\Fn}{\theta}{-\delta}\\
 &\ge-\dirder{\Fpop}{\theta}{-\delta}-\eps_n\norm{\delta}
 =\min_{w\in\partial\Fpop(\theta)}\inner{w}{\delta}-\eps_n\norm{\delta}
 \ge\mu\norm{\delta}^2-\eps_n\norm{\delta},
\end{align*}
where we used $|\dirder{\Fn}{\theta}{u}-\dirder{\Fpop}{\theta}{u}|\le\dH(\partial\Fn(\theta),\partial\Fpop(\theta))\norm{u}$ and \eqref{eq:pop-msr}. Similarly $\inner{v}{\delta}\le\dirder{\Fn}{\theta}{\delta}\le\dirder{\Fpop}{\theta}{\delta}+\eps_n\norm{\delta}\le\bar\mu\norm{\delta}^2+\eps_n\norm{\delta}$, since $\dirder{\Fpop}{\theta}{\delta}=\max_{w\in\partial\Fpop(\theta)}\inner{w}{\delta}\le\bar\mu\norm{\delta}^2$ by the second bound in \eqref{eq:pop-upper}. This is (i).

For (ii), if $r_n\le\norm{\delta}$ then $\eps_n\norm{\delta}=\frac{\mu r_n}{4}\norm{\delta}\le\frac\mu4\norm{\delta}^2$, and hence by (i) $\min_{v\in\partial\Fn(\theta)}\inner{v}{\delta/\norm{\delta}}\ge\frac{3\mu}{4}\norm{\delta}\ge\frac\mu2\norm{\delta}$, and Lemma~\ref{lem:wc-facts}(b) gives $\dist(0,\partial\Fn(\theta))\ge\frac\mu2\norm{\delta}$.

For (iii), let $\theta_\tau:=s\thetastar+\tau\delta$, $\tau\in[0,1]$. Then $\theta_\tau-s\thetastar=\tau\delta$ and $\norm{\theta_\tau-s\thetastar}\le\Rz\norm{\thetastar}$, and hence (i) applies at $\theta_\tau$: for every $v\in\partial\Fn(\theta_\tau)$, $\inner{v}{\tau\delta}\ge\mu\tau^2\norm{\delta}^2-\eps_n\tau\norm{\delta}$, i.e., $\inner{v}{\delta}\ge\mu\tau\norm{\delta}^2-\eps_n\norm{\delta}$ for $\tau>0$, and likewise $\inner{v}{\delta}\le\bar\mu\tau\norm{\delta}^2+\eps_n\norm{\delta}$. By Lemma~\ref{lem:wc-facts}(d),
\[
  \Fn(\theta)-\Fn(s\thetastar)=\int_0^1\min_{v\in\partial\Fn(\theta_\tau)}\inner{v}{\delta}\,d\tau\ge\int_0^1\big(\mu\tau\norm{\delta}^2-\eps_n\norm{\delta}\big)d\tau=\frac\mu2\norm{\delta}^2-\eps_n\norm{\delta},
\]
which is at least $\frac\mu4\norm{\delta}^2$ when $\norm{\delta}\ge4\eps_n/\mu=r_n$. Using the first identity in Lemma~\ref{lem:wc-facts}(d) instead, $\Fn(\theta)-\Fn(s\thetastar)=\int_0^1\dirder{\Fn}{\theta_\tau}{\delta}\,d\tau\le\frac{\bar\mu}{2}\norm{\delta}^2+\eps_n\norm{\delta}$. \qed

\subsection{Proof of Theorem~\ref{thm:rate}}

On $\Ecal_n$, let $\hat\theta\in\Scal_n\cap\Ncal_{\Rz}$ and let $s$ be such that $\norm{\hat\theta-s\thetastar}=\dist(\hat\theta,\Thetastar)\le\Rz\norm{\thetastar}$. Taking $v=0$ in Theorem~\ref{thm:landscape}(i) gives $\mu\norm{\hat\theta-s\thetastar}^2\le\eps_n\norm{\hat\theta-s\thetastar}$, and hence $\dist(\hat\theta,\Thetastar)\le\eps_n/\mu$. For the existence claim, fix $s$ and let $\hat\theta$ minimize the continuous function $\Fn$ over the compact ball $\bB(s\thetastar,\Rz\norm{\thetastar})$. By Theorem~\ref{thm:landscape}(iii), $\Fn(\theta)>\Fn(s\thetastar)\ge\Fn(\hat\theta)$ for every $\theta$ with $r_n\le\norm{\theta-s\thetastar}\le\Rz\norm{\thetastar}$, and hence $\hat\theta\in B(s\thetastar,r_n)$, an open subset of the ball. Thus $\hat\theta$ is a local minimizer of $\Fn$ on $\R^d$ and hence a stationary point of $\Fn$ by Lemma~\ref{lem:wc-facts}(c). Substituting $\eps_n/\mu=2C_1\Kn/(\lvs\lambda\sX^2\norm{\thetastar})$ gives \eqref{eq:rate}. \qed

\subsection{Rate at $\eta$-stationary points}
Let $\hat\theta\in\Ncal_{\Rz}$ with $\dist(0,\partial\Fn(\hat\theta))\le\eta$, let $s$ satisfy $\norm{\hat\theta-s\thetastar}=\dist(\hat\theta,\Thetastar)$, put $\delta=\hat\theta-s\thetastar$, and let $v$ be the minimum-norm element of $\partial\Fn(\hat\theta)$. Theorem~\ref{thm:landscape}(i) gives
$\mu\norm{\delta}^2-\eps_n\norm{\delta}\le\inner{v}{\delta}\le\eta\norm{\delta}$.
Dividing by $\norm{\delta}$ when it is positive proves \eqref{eq:approx-rate}. When $\delta=0$, \eqref{eq:approx-rate} holds directly. The same argument under contamination replaces $\eps_n$ by $\eps_n+\eps_\zeta$.

\section{Proofs for sharp local minimax bounds}
\label{app:minimax}

The distance $\dist(u,\{\pm v\})=\min\{\norm{u-v},\norm{u+v}\}$ satisfies the triangle inequality. All estimators in this appendix are measurable functions of the observations. A measurable minimizer over a compact parameter set can be selected since the empirical risk is continuous in the parameter and measurable in the observations.

\subsection{Proof of Proposition~\ref{prop:lower}}

Write $\Theta_{\rm loc}:=\bB(\theta_0,\rho)$, and let $P_\theta^{\otimes n}$ denote the $n$-fold product of $P_\theta$. We first reduce the sign-invariant error to the Euclidean error on $\Theta_{\rm loc}$. Given any estimate, choose its sign so that the resulting vector $w$ satisfies $\inner{w}{\theta_0}\ge0$, and project $w$ onto $\Theta_{\rm loc}$ to obtain $\hat\theta$. For $\theta\in\Theta_{\rm loc}$, if $\inner{w}{\theta}\ge0$, projection gives $\norm{\hat\theta-\theta}\le\norm{w-\theta}=\dist(w,\{\pm\theta\})$. If $\inner{w}{\theta}<0$, then
\[
 \dist(w,\{\pm\theta\})=\norm{w+\theta}
 \ge\frac{\inner{w+\theta}{\theta_0}}{\norm{\theta_0}}
 \ge\norm{\theta_0}-\rho\ge2\rho\ge\norm{\hat\theta-\theta}.
\]
Both operations are measurable. Thus it suffices to lower-bound the expected error of estimators taking values in $\Theta_{\rm loc}$.

Assumption~\ref{ass:design} also gives the fourth-moment bound
\[
 \E\inner{X}{v}^4\le\kappa_4\sX^4\norm{v}^4,
 \qquad \kappa_4:=\sup_{t>0}\frac{t^2}{e^t-1}<\frac{13}{20}.
\]
Indeed, apply $t^2\le\kappa_4(e^t-1)$ to $t=\inner{X}{v}^2/(\sX^2\norm{v}^2)$. The numerical bound follows by differentiation. Put $q=\sqrt{f_\xi}$ and use $h^2(P,Q)=\int(\sqrt{dP}-\sqrt{dQ})^2$. The Sobolev translation inequality gives
\[
 \int\{q(u-t)-q(u)\}^2du\le t^2\int|q'(u)|^2du=I_\xi t^2/4.
\]
Disintegration over the common distribution of $X$ and the Cauchy--Schwarz inequality therefore yield
\[
 h^2(P_u,P_v)\le\frac{I_\xi}{4}\E\big[\inner{X}{u-v}^2\inner{X}{u+v}^2\big]
 \le\frac{\kappa_4 I_\xi\sX^4}{4}\norm{u-v}^2\norm{u+v}^2.
\]
For product measures, $h^2(P^{\otimes n},Q^{\otimes n})\le nh^2(P,Q)$. The total-variation bound
\[
 \norm{P-Q}_{\TV}\le h(P,Q)\sqrt{1-h^2(P,Q)/4}
\]
follows by applying Cauchy--Schwarz to $(\sqrt{dP}-\sqrt{dQ})(\sqrt{dP}+\sqrt{dQ})$.

Set
\[
 \begin{gathered}
 h_0:=\frac13\min\Bigl\{\rho,\frac{1}{\sqrt{I_\xi}\sX^2\norm{\theta_0}}\sqrt{\frac dn}\Bigr\},
 \quad \delta:=\frac{h_0}{\sqrt d},\quad
 \theta_\omega:=\theta_0+\delta\sum_{j=1}^d\omega_je_j,
 \quad\omega\in\{-1,1\}^d,
 \end{gathered}
\]
where $(e_j)$ is an orthonormal basis. Let $\omega^{(j)}$ denote $\omega$ with its $j$th sign reversed, and put $Q_\omega:=P_{\theta_\omega}^{\otimes n}$ and $m_{\omega,j}:=(\theta_\omega+\theta_{\omega^{(j)}})/2$. The distributions $Q_\omega$ and $Q_{\omega^{(j)}}$ satisfy
\[
 h^2(Q_\omega,Q_{\omega^{(j)}})
 \le x_{\omega,j}:=4\kappa_4 nI_\xi\sX^4\delta^2\norm{m_{\omega,j}}^2.
\]
The definition of $h_0$ gives $h_0\le\norm{\theta_0}/12$ and $nI_\xi\sX^4\delta^2\norm{\theta_0}^2\le1/9$, and hence every $x_{\omega,j}\le(4\kappa_4/9)(13/12)^2<2$. Their average over all $(\omega,j)$ is
\[
 \bar x=4\kappa_4 nI_\xi\sX^4\delta^2
 \{\norm{\theta_0}^2+(d-1)\delta^2\}
 \le\frac{4\kappa_4}{9}\Bigl(1+\frac1{144}\Bigr)
 <\frac{377}{1296}.
\]
The function $x\mapsto\sqrt{x-x^2/4}$ is increasing and concave on $[0,2]$. Hence the average total-variation distance between $Q_\omega$ and $Q_{\omega^{(j)}}$ satisfies
\[
 \overline{\TV}:=\frac1{d2^d}\sum_\omega\sum_{j=1}^d
 \norm{Q_\omega-Q_{\omega^{(j)}}}_{\TV}
 \le\sqrt{\bar x-\bar x^2/4}<\frac{13}{25}.
\]

For an estimator $\hat\theta\in\Theta_{\rm loc}$, put $\hat z_j=\inner{\hat\theta-\theta_0}{e_j}$. Integrating against $\min\{dQ_\omega,dQ_{\omega^{(j)}}\}$, whose total mass is $1-\norm{Q_\omega-Q_{\omega^{(j)}}}_{\TV}$, and using $|z-\delta|+|z+\delta|\ge2\delta$ gives
\[
 \frac12\bigl\{\E_{Q_\omega}|\hat z_j-\delta\omega_j|
 +\E_{Q_{\omega^{(j)}}}|\hat z_j+\delta\omega_j|\bigr\}
 \ge\delta\bigl(1-\norm{Q_\omega-Q_{\omega^{(j)}}}_{\TV}\bigr).
\]
Average over $\omega$, sum over $j$, and use $\norm{v}\ge d^{-1/2}\sum_j|\inner{v}{e_j}|$. Then
\[
 \sup_{\theta\in\Theta_{\rm loc}}\E_\theta\norm{\hat\theta-\theta}
 \ge\frac1{2^d}\sum_\omega\E_{\theta_\omega}\norm{\hat\theta-\theta_\omega}
 \ge h_0(1-\overline{\TV})\ge\frac{12}{25}h_0.
\]
Since $\frac{12}{25}h_0=\frac4{25}\min\{\rho,(\sqrt{I_\xi}\sX^2\norm{\theta_0})^{-1}\sqrt{d/n}\}$, the initial reduction proves \eqref{eq:minimax-lower} for all $d,n\ge1$. \qed

\subsection{Noise scale and Fisher information}
\label{app:noise-comparison}

Suppose $\xi$ has median zero, its density $f_\xi$ is continuous at zero with $f_\xi(0)>0$, and $\sqrt{f_\xi}\in H^1(\R)$. Absolute continuity of $f_\xi$ and the Cauchy--Schwarz inequality give
\[
 2f_\xi(0)=\Bigl|\int_\R\sgn(u)f_\xi'(u)\,du\Bigr|
 \le\Bigl(\int_{\{f_\xi>0\}}\frac{f_\xi'(u)^2}{f_\xi(u)}\,du\Bigr)^{1/2}
 =\sqrt{I_\xi}.
\]
Here $f_\xi$ vanishes at both infinities, since its derivative is integrable. Hence $I_\xi\ge4f^2_\xi(0)$. On a sufficiently small interval, Example~\ref{ex:lad} allows $\lvs\ge f_\xi(0)/2$, and hence $I_\xi\le C f^2_\xi(0)$ gives $I_\xi\asymp\lvs^2$, the comparability used after \eqref{eq:minimax-lower}. For $f_\xi(u)=s^{-1}f(u/s)$, both $I_\xi$ and $f^2_\xi(0)$ scale as $s^{-2}$.

To examine log-concavity, consider the smooth symmetric densities
\[
 f_q(u)=\frac{q}{2\Gamma(1/q)}e^{-|u|^q},\qquad q=2,4,6,\ldots.
\]
They are log-concave and have square-root densities in $H^1(\R)$. Substitution $v=u^q$ gives
\[
 I_q=q^2\frac{\Gamma(2-1/q)}{\Gamma(1/q)},\qquad
 \frac{I_q}{f_q(0)^2}=4\Gamma(2-1/q)\Gamma(1/q)\sim4q.
\]
This ratio is unbounded within the log-concave class, even though for each fixed $q$ it is invariant under changes of scale. The comparability $I_\xi\asymp\lvs^2$ is needed only to compare the high-probability rate \eqref{eq:rate} with the lower bound \eqref{eq:minimax-lower}. The upper bound on the mean squared error is proved separately below for constrained empirical minimization.

\subsection{An upper bound without a logarithmic loss}
\label{app:local-chaining}

The next lemma uses increments of the loss, whose envelope is independent of the response. It therefore applies when $\E\Psi(y)=\infty$.

\begin{lemma}[Localized loss deviations]
\label{lem:loss-local}
Let Assumptions~\ref{ass:loss}--\ref{ass:design} hold, fix $u\in\R^d$, and write
$\ell_v(X,y)=\Psi(y-\inner{X}{v}^2)-\Psi(y-\inner{X}{u}^2)$.
For every $r>0$ and $t\ge0$, with probability at least $1-2e^{-t}$,
\[
 \sup_{\norm{v-u}\le r}|(P_n-P)\ell_v|
 \le C \sX^2(\norm{u}+r)r
 \Bigl\{\sqrt{\frac{d+t}{n}}+\frac{d+t}{n}\Bigr\}.
\]
Here and below $C$ denotes a universal constant.
\end{lemma}

\begin{proof}
Write $\Bcal:=\bB(u,r)$ and $\Delta:=\sX^2(\norm{u}+r)$.

\emph{Step 1: sub-exponential increments.} Since $\Psi$ is $1$-Lipschitz, for all $v,w\in\Bcal$,
\begin{equation}
\label{eq:loss-increment}
 |\ell_v-\ell_w|\le\big|\inner{X}{v}^2-\inner{X}{w}^2\big|
 =\big|\inner{X}{v-w}\inner{X}{v+w}\big|\qquad\text{pointwise.}
\end{equation}
For nonzero $a,b\in\R^d$ put $U:=\inner{X}{a}/(\sX\norm a)$ and $V:=\inner{X}{b}/(\sX\norm b)$, and hence $\E e^{U^2}\le2$ and $\E e^{V^2}\le2$ by Assumption~\ref{ass:design}. From $|UV|\le(U^2+V^2)/2$ and the Cauchy--Schwarz inequality,
\[
 \E\exp\Bigl(\frac{\big|\inner{X}{a}\inner{X}{b}\big|}{\sX^2\norm a\norm b}\Bigr)
 =\E e^{|UV|}\le\big(\E e^{U^2}\big)^{1/2}\big(\E e^{V^2}\big)^{1/2}\le2,
\]
and hence $\norm{\inner{X}{a}\inner{X}{b}}_{\psi_1}\le\sX^2\norm a\norm b$. Applying this with $a=v-w$ and $b=v+w$, using $\norm{v+w}\le2(\norm u+r)$ and the monotonicity of $\norm\cdot_{\psi_1}$ under pointwise domination in \eqref{eq:loss-increment},
\[
 \norm{\ell_v-\ell_w}_{\psi_1}\le2\Delta\norm{v-w},\qquad v,w\in\Bcal .
\]
For any $Y$ one has $\E|Y|\le\norm Y_{\psi_1}$ and $\norm{c}_{\psi_1}=|c|/\log2$ for a constant $c$, and hence subtracting the expectation increases the bound by at most $1+1/\log2\le3$ and
$\norm{\ell_v-\ell_w-\E(\ell_v-\ell_w)}_{\psi_1}\le6\Delta\norm{v-w}$.
Bernstein's inequality for averages of independent mean-zero sub-exponential variables therefore provides an absolute constant $C_2$ such that, for every fixed pair $v,w\in\Bcal$ and every $s\ge0$,
\begin{equation}
\label{eq:pair-bernstein}
 \P\bigl(\big|(P_n-P)(\ell_v-\ell_w)\big|
 >C_2\Delta\norm{v-w}\Big\{\sqrt{\tfrac sn}+\tfrac sn\Big\}\bigr)\le2e^{-s}.
\end{equation}

\emph{Step 2: nets and links.} Set $T_0:=\{u\}$ and, for $k\ge1$, let $T_k\subseteq\Bcal$ be a minimal $r2^{-k}$-net of $\Bcal$, and hence that
$|T_k|\le(1+2^{k+1})^d\le2^{(k+2)d}$.
For $v\in\Bcal$ let $\pi_k(v)$ be a nearest point of $T_k$ to $v$. Thus $\pi_0(v)=u$, $\norm{v-\pi_0(v)}\le r$ and $\norm{v-\pi_k(v)}\le r2^{-k}$ for $k\ge1$. Consequently
\[
 \norm{\pi_k(v)-\pi_{k-1}(v)}\le r2^{-k}+r2^{-(k-1)}=3r\,2^{-k},\qquad k\ge1 .
\]
Call such a pair a \emph{level-$k$ link}. The number of distinct level-$k$ links is at most
$|T_k|\,|T_{k-1}|\le2^{(2k+3)d}\le e^{4dk}$, since $(2k+3)\log2\le4k$ for $k\ge1$.

\emph{Step 3: chaining.} Fix $t\ge0$ and apply \eqref{eq:pair-bernstein} to every level-$k$ link with $s=s_k:=t+5dk$. Since $d\ge1$, the union bound over all links and all levels fails with probability at most
\[
 \sum_{k\ge1}2\,e^{4dk}e^{-t-5dk}\le2e^{-t}\sum_{k\ge1}e^{-k}=\frac{2e^{-t}}{e-1}\le2e^{-t},
\]
and we work on the complementary event from now on. Fix $v\in\Bcal$. By \eqref{eq:loss-increment},
\[
 \big|(P_n-P)\big(\ell_v-\ell_{\pi_k(v)}\big)\big|
 \le(P_n+P)\big|\ell_v-\ell_{\pi_k(v)}\big|
 \le2r2^{-k}(\norm u+r)\big\{P_n\norm X^2+\E\norm X^2\big\}\longrightarrow0
\]
as $k\to\infty$, since $\E\norm X^2<\infty$. Since $\ell_u\equiv0$ gives $(P_n-P)\ell_{\pi_0(v)}=0$, telescoping along the chain $\pi_0(v),\pi_1(v),\dots$ yields
\[
 \big|(P_n-P)\ell_v\big|
 \le\sum_{k\ge1}\big|(P_n-P)\big(\ell_{\pi_k(v)}-\ell_{\pi_{k-1}(v)}\big)\big|
 \le3C_2\Delta r\sum_{k\ge1}2^{-k}\Big\{\sqrt{\tfrac{s_k}n}+\tfrac{s_k}n\Big\}.
\]
It remains to evaluate the two series. Using $\sqrt{s_k}\le\sqrt t+\sqrt{5dk}$, $\sum_{k\ge1}2^{-k}=1$, $\sum_{k\ge1}2^{-k}\sqrt k\le1.36$ and the Cauchy--Schwarz inequality,
\[
 \sum_{k\ge1}2^{-k}\sqrt{s_k}\le\sqrt t+1.36\sqrt{5d}\le\sqrt t+3.05\sqrt d\le\sqrt{1+3.05^2}\,\sqrt{d+t}\le4\sqrt{d+t},
\]
while $\sum_{k\ge1}k2^{-k}=2$ gives
$\sum_{k\ge1}2^{-k}s_k=t+10d\le10(d+t)$.
Hence, on the same event, simultaneously for all $v\in\Bcal$,
\[
 \big|(P_n-P)\ell_v\big|\le30\,C_2\,\Delta\,r
 \Bigl\{\sqrt{\frac{d+t}{n}}+\frac{d+t}{n}\Bigr\},
\]
which is the assertion with $C=30C_2$. Finally, \eqref{eq:loss-increment} and $\E\norm X^2<\infty$ make $v\mapsto P_n\ell_v$ and $v\mapsto P\ell_v$ continuous on $\Bcal$, and hence the supremum over $\Bcal$ equals the supremum over a countable dense subset and is a random variable.
\end{proof}

\begin{proposition}[Local mean squared error of constrained empirical minimization]
\label{prop:local-upper}
Let $\Theta=\bB(\theta_0,\rho)$, $\theta_0\ne0$, $0<\rho\le \norm{\theta_0}/4$, and let $\hat\theta$ minimize $\Fn$ over $\Theta$. Suppose that Assumptions~\ref{ass:loss}--\ref{ass:design} hold, and that for every true parameter $u\in\Theta$ the corresponding population risk satisfies
\begin{equation}
 \Fpop_u(v)-\Fpop_u(u)\ge m\norm{v-u}^2
 \quad(v\in\Theta)\label{eq:uniform-local-curvature}
\end{equation}
with a common $m>0$. Then
\[
 \sup_{u\in\Theta}\E_u\norm{\hat\theta-u}^2
 \le C\min\Bigl\{\rho^2,\frac{\sX^4 \norm{\theta_0}^2}{m^2}
 \Bigl(\frac dn+\frac{d^2}{n^2}\Bigr)\Bigr\}.
\]
\end{proposition}

\begin{proof}
Fix $u\in\Theta$. Set $B=\sX^2 \norm{\theta_0}$, $z=d+t$, and
$r_0=C_* (B/m)(\sqrt{z/n}+z/n)$, with $C_*$ sufficiently large. If $r_0\ge2\rho$, the error is bounded by $2\rho$ deterministically. Otherwise cover $\{v\in\Theta:\norm{v-u}>r_0\}$ by shells
$2^k r_0<\norm{v-u}\le\min\{2^{k+1}r_0,2\rho\}$, $k\ge0$.
Apply Lemma~\ref{lem:loss-local} with radius $\min\{2^{k+1}r_0,2\rho\}$ and tail parameter $t_k=2^k(d+t)$. Here $\norm{u}+2\rho\le7\norm{\theta_0}/4$. Except on an event of probability at most
$\sum_{k\ge0}2e^{-2^k(d+t)}\le C e^{-t}$, the supremum of $|(P_n-P)\ell_v|$ on the $k$th shell is at most
\[
 C B\,2^k r_0\Bigl\{\sqrt{\frac{2^k z}{n}}+\frac{2^k z}{n}\Bigr\}
 \le C B\,4^k r_0\{\sqrt{z/n}+z/n\}
 <m4^k r_0^2.
\]
On the $k$th shell, \eqref{eq:uniform-local-curvature} gives $P\ell_v\ge m4^kr_0^2$, and hence $P_n\ell_v>0$ there. Since $P_n\ell_{\hat\theta}\le0$, we have $\norm{\hat\theta-u}\le r_0$. Integrating the derivative of $(B/m)^2\{(d+t)/n+(d+t)^2/n^2\}$ against $\min\{1,Ce^{-t}\}$ gives
$\E_u\norm{\hat\theta-u}^2\le C(B/m)^2(d/n+d^2/n^2)$. Combining with the deterministic bound $4\rho^2$ and taking the supremum over $u$ proves the result.
\end{proof}

\subsection{Proof of Corollary~\ref{cor:minimax}}

For each of the three noise families, take $\Tw=\sigma_\xi$ and $\lvs=c_-/\sigma_\xi$, $\uvs=c_+/\sigma_\xi$, where
\[
 (c_-,c_+)=
 \begin{cases}
 (e^{-1/2}/\sqrt{2\pi},\,1/\sqrt{2\pi}),&\text{Gaussian},\\
 (e^{-1}/2,\,1/2),&\text{Laplace},\\
 (1/(2\pi),\,1/\pi),&\text{Cauchy}.
 \end{cases}
\]
Example~\ref{ex:lad} verifies Assumption~\ref{ass:loss-noise}. For standard Gaussian design, $\sX^2=8/3$ and $\lambda=9/64$ at every nonzero true parameter. Define
\[
 R_-:=\frac{\lambda}{81}\min\Bigl\{
 \frac{\sigma_\xi}{\sigma_\xi+\sX^2(\norm{\theta_0}+\rho)^2},\frac{c_-}{c_++1}\Bigr\}.
\]
If $2\rho\le R_-(\norm{\theta_0}-\rho)$, Theorem~\ref{thm:population} applies to every pair $u,v\in\Theta$ and gives \eqref{eq:uniform-local-curvature} with $m=2c_-(\norm{\theta_0}-\rho)^2/\sigma_\xi$. The bounds
$3\norm{\theta_0}/4\le\norm{u}\le5\norm{\theta_0}/4$ for $u\in\Theta$ and
$\sigma_\xi/(\sigma_\xi+C\norm{\theta_0}^2)\ge c'\min\{1,\sigma_\xi/\norm{\theta_0}^2\}$ show that this condition follows from
$\rho\le c\min\{\norm{\theta_0},\sigma_\xi/\norm{\theta_0}\}$ for a sufficiently small absolute $c>0$, uniformly over the three families.
For $n\ge d$, Proposition~\ref{prop:local-upper} bounds the mean squared error of the constrained LAD estimator by $C\min\{\rho^2,\sigma_\xi^2d/(n\norm{\theta_0}^2)\}$.
For $n<d$, the deterministic bound $\norm{\hat\theta-u}\le2\rho$ suffices, since $\rho^2\le\sigma_\xi^2/\norm{\theta_0}^2\le\sigma_\xi^2d/(n\norm{\theta_0}^2)$ upon taking $c\le1$. Finally, the location Fisher information equals $1/\sigma_\xi^2$ for Gaussian and Laplace noise and $1/(2\sigma_\xi^2)$ for Cauchy noise. Their square-root densities belong to $H^1(\R)$, and hence Proposition~\ref{prop:lower} and Jensen's inequality supply the matching lower bound for the mean squared error. The upper bound for expected distance follows by Cauchy--Schwarz, and its lower bound is Proposition~\ref{prop:lower}. \qed

\section{Proofs for asymptotic normality of local stationary points}
\label{app:asymptotic}

Throughout this appendix we use the notation and the setting of Section~\ref{sec:inference}, with $d$ fixed. The supremum in \eqref{eq:uniform-bahadur} is defined as zero when $\Scal_n(\eta_n)$ is empty. A sequence $\hat\theta_n\in\Scal_n(\eta_n)$ means a measurable choice from this set, defined arbitrarily when the set is empty.

\subsection{Proof of Theorem~\ref{thm:lad-clt}}

\begin{proof}
Write $g_v(x,y)=-2\ell(y-\inner{x}{v}^2)\inner{x}{v}x$, where $\ell(t)=1$ for $t\ge0$ and $-1$ otherwise. Lemma~\ref{lem:structure} gives $P_ng_v\in\partial\Fn(v)$ and $Pg_v\in\partial\Fpop(v)$.

\emph{Uniform consistency.} Theorem~\ref{thm:rate} supplies nonempty local stationary sets with probability tending to one. By \eqref{eq:approx-rate},
\[
 \sup_{\theta\in\Scal_n(\eta_n)}\norm{\theta^+-\thetastar}
 \le(\eps_n+\eta_n)/\mu=O(\sqrt{\log n/n})
\]
on $\Ecal_n$ for all sufficiently large $n$. All model constants are fixed here.

\emph{Subdifferential diameter.} Almost surely, every parameter interpolates at most $d$ responses. To see this, fix any $d+1$ observations and condition on their sensing vectors. Their response vector has a joint Lebesgue density by independence and the density assumption on $\xi$. The image of the smooth map
$v\mapsto(\inner{X_i}{v}^2)_{i\in I}$ from $\R^d$ to $\R^{d+1}$ has Lebesgue measure zero: restrict to each compact ball, where the map is Lipschitz, and cover by cubes of side tending to zero. A finite union over the subsets $I$ proves the claim. Formula \eqref{eq:subdiff-Fn} thus gives, for any fixed $M<\infty$,
\begin{equation}
\label{eq:diam-clt}
 \sup_{\norm{v}\le M}\diam\partial\Fn(v)
 \le\frac{4dM}{n}\max_{i\le n}\norm{X_i}^2
 =O_P(\log n/n)=o_P(n^{-1/2}).
\end{equation}
The last bound uses that $d$ is fixed and that $\max_{i\le n}\norm{X_i}^2=O_P(\log n)$ under Assumption~\ref{ass:design}. Since $P_ng_{\theta^+}\in\partial\Fn(\theta^+)$ and $\partial\Fn(\theta^+)$ contains an element of norm at most $\eta_n$, \eqref{eq:diam-clt} implies
\[
 \sup_{\theta\in\Scal_n(\eta_n)}\norm{P_ng_{\theta^+}}
 \le\eta_n+o_P(n^{-1/2})=o_P(n^{-1/2}).
\]

\emph{Stochastic equicontinuity.} Since $\ell$ jumps at zero, $g_{v_k}(x,y)$ does not necessarily converge to $g_v(x,y)$ when rational $v_k\to v$ and $y=\inner{x}{v}^2$. A supremum over rational $v$ is therefore not necessarily equal to the supremum over all $v$. To obtain a pointwise measurable class, we shift the residual. For each coordinate $j$, consider the class
\[
 \{(x,y)\mapsto-2x_j\inner{x}{v}\ell(y-\inner{x}{v}^2-t):
       \norm{v}\le M,\ t\in\R\},
\]
which contains the $j$th coordinate of $g_v$ at $t=0$. Every element is a pointwise limit of elements with rational $(v,t)$, obtained by approximating $v$ by rational vectors with error $O(k^{-2})$ and $t$ by rational values from below at distance of order $k^{-1}$, as in the proof of Lemma~\ref{lem:countable}. The class is therefore pointwise measurable. It has finite VC-subgraph dimension. Indeed, the subgraph inequality splits according to the sign of $y-\inner{x}{v}^2-t$ into a fixed number of polynomial inequalities in the $d+1$ parameters $(v,t)$, and the polynomial sign-pattern argument of Lemma~\ref{lem:vc} gives a polynomial shatter bound. The envelope $2M\norm{x}^2$ is square integrable. The VC entropy bound and the uniform-entropy Donsker theorem \citep[Sections~2.5--2.6]{VanDerVaartWe96} therefore apply. Moreover $g_v\to g_{\thetastar}$ in $L^2(P)$ as $v\to\thetastar$, by dominated convergence and $\P(\xi=0)=0$. Asymptotic equicontinuity and the uniform consistency already proved yield
\[
\sup_{\theta\in\Scal_n(\eta_n)}
 \norm{\sqrt n(P_n-P)(g_{\theta^+}-g_{\thetastar})}\longrightarrow_P0.
\]

\emph{Population differentiation.} Let $G_\xi$ be the noise distribution function and $S_v=\inner{X}{v}^2-\inner{X}{\thetastar}^2$. Since the conditional residual has a density,
\[
 Pg_v=4\E\big[\{G_\xi(S_v)-1/2\}\inner{X}{v}X\big].
\]
Continuity of $f_\xi$ at zero implies
$G_\xi(s)-1/2=f_\xi(0)s+s\omega(s)$, where $\omega(s)\to0$ as $s\to0$ and $\omega$ is bounded on $\R$. The latter follows from local boundedness of the density and $|G_\xi(s)-1/2|\le1/2$ away from zero. For $\delta=v-\thetastar$, the identity
$S_v=2\inner{X}{\thetastar}\inner{X}{\delta}+\inner{X}{\delta}^2$
and $\E\norm X^4<\infty$ give
\begin{equation}
\label{eq:score-expansion}
 Pg_v=8f_\xi(0)A\delta+o(\norm{\delta})=H\delta+o(\norm{\delta}).
\end{equation}
The terms beyond the displayed linear term in $4f_\xi(0)\E[S_v\inner{X}{v}X]$ are $O(\norm{\delta}^2)$ on a fixed ball. The norm of the remaining integrand divided by $\norm{\delta}$ is bounded by $C\norm{X}^4|\omega(S_v)|$, which tends to zero pointwise and has an integrable dominating function. This proves the Fr\'echet remainder in \eqref{eq:score-expansion}, uniformly in the direction of $\delta$.

\emph{Linearization.} Since $Pg_{\thetastar}=0$ and $\sqrt nP_ng_{\thetastar}=-Z_n$, the preceding steps imply, uniformly on $\Scal_n(\eta_n)$,
\[
 H(\theta^+-\thetastar)+o(\norm{\theta^+-\thetastar})
 =n^{-1/2}Z_n+o_P(n^{-1/2}).
\]
The matrix $H$ is positive definite by Assumption~\ref{ass:ident}. By the uniform consistency, with probability tending to one the term $o(\norm{\theta^+-\thetastar})$ is at most $\frac12\lambda_{\min}(H)\norm{\theta^+-\thetastar}$ on $\Scal_n(\eta_n)$. Hence
$\sup_{\theta\in\Scal_n(\eta_n)}\norm{\theta^+-\thetastar}=O_P(n^{-1/2})$, the term $o(\norm{\theta^+-\thetastar})$ is $o_P(n^{-1/2})$, and \eqref{eq:uniform-bahadur} follows. Finally $\sgn(\xi)$ has mean zero and square one, independently of $X$, and hence $Z_n\Longrightarrow N(0,4A)$ by the multivariate central limit theorem. Thus $H^{-1}(4A)H^{-1}=A^{-1}/(16f^2_\xi(0))$, proving \eqref{eq:lad-clt}.
\end{proof}

\begin{corollary}[Asymptotic mean squared error]
\label{cor:asymptotic-risk}
Under Theorem~\ref{thm:lad-clt}, let $\hat\theta_n$ be any measurable choice from $\Scal_n(\eta_n)$ when this set is nonempty, and set $\hat\theta_n=0$ on the complementary event. Then
\begin{equation}
\label{eq:asymptotic-risk}
 n\E\dist(\hat\theta_n,\Thetastar)^2
 \longrightarrow\frac{\tr(A^{-1})}{16f^2_\xi(0)}.
\end{equation}
For Gaussian sensing vectors this limit is
$(d-2/3)/\{16f^2_\xi(0)\norm{\thetastar}^2\}$.
\end{corollary}

\begin{proof}
We establish uniform integrability of $n\dist(\hat\theta_n,\Thetastar)^2$. Write $\mathbb G_n=\sqrt n(P_n-P)$. A fixed VC-subgraph class $\mathcal H$ with envelope $D\in L^p(P)$, $p\ge2$, satisfies
\begin{equation}
\label{eq:vc-moment-risk}
 \E^*\Bigl[\sup_{h\in\mathcal H}|\mathbb G_n h|^p\Bigr]
 \le C_p\E D^p,
\end{equation}
with a constant independent of $n$. Indeed, symmetrization bounds the left-hand side by $2^p\E^*R_n^p$, where $R_n:=\sup_{h\in\mathcal H}|n^{-1/2}\sum_{i=1}^n\epsilon_ih(X_i,y_i)|$ for independent Rademacher signs $\epsilon_i$. Conditionally on the data, the VC entropy integral bounds the mean of $R_n$ by $C(P_nD^2)^{1/2}$, and changing $\epsilon_i$ changes $R_n$ by at most $2D(X_i,y_i)/\sqrt n$. The bounded-difference inequality therefore bounds the conditional $p$th moment of $R_n$ by $C_p(P_nD^2)^{p/2}$, and Jensen's inequality, $\E(P_nD^2)^{p/2}\le\E D^p$, gives \eqref{eq:vc-moment-risk}. Outer moments are used since the suprema over the full classes are not necessarily measurable.

Apply this bound to the coordinate score classes from the proof of Theorem~\ref{thm:lad-clt}. Their envelopes are $C\norm X^2$, which have moments of every order. The population bound \eqref{eq:pop-msr} and the subdifferential diameter bound used in \eqref{eq:diam-clt} give
\[
 \sup_{\theta\in\Scal_n(\eta_n)}\sqrt n\norm{\theta^+-\thetastar}
 \le C\Bigl\{
 \sup_{\norm v\le M}\norm{\mathbb G_n g_v}
 +\sqrt n\eta_n+\frac{\max_{i\le n}\norm{X_i}^2}{\sqrt n}\Bigr\}
\]
whenever the stationary set is nonempty, for a fixed $M$. The right side has bounded fourth moments, uniformly for all sufficiently large $n$. For its last term, use
$\E\max_i\norm{X_i}^8\le n\E\norm X^8$.

It remains to control the event that the set is empty. Fix $\rho_0\in(0,\Rz\norm{\thetastar})$. The class
\[
 \{(x,y)\mapsto|y-\inner{x}{v}^2|-|y-\inner{x}{\thetastar}^2|:
       \norm{v-\thetastar}\le\rho_0\}
\]
also has fixed VC-subgraph dimension and envelope $C\norm X^2$. By \eqref{eq:pop-qg}, $\Fpop(v)-\Fpop(\thetastar)\ge2\mu\rho_0^2$ for $\norm{v-\thetastar}=\rho_0$. If the supremum of $|P_nh-Ph|$ over this class is smaller than $\mu\rho_0^2$, then $\Fn(v)>\Fn(\thetastar)$ for $\norm{v-\thetastar}=\rho_0$, and hence the minimum of $\Fn$ over the ball lies in its interior and is a local stationary point. Applying \eqref{eq:vc-moment-risk} and Markov's inequality therefore gives
\[
 \P\{\Scal_n(\eta_n)=\varnothing\}\le C_q n^{-q}
 \quad\text{for every fixed }q\ge1.
\]
On this event $n^2\dist(\hat\theta_n,\Thetastar)^4=n^2\norm{\thetastar}^4$, and taking $q>2$ shows that the contribution of this event to the fourth moment tends to zero. Thus $\sqrt n\dist(\hat\theta_n,\Thetastar)$ has uniformly bounded fourth moments. Theorem~\ref{thm:lad-clt} and uniform integrability prove \eqref{eq:asymptotic-risk}. Taking the trace of the Gaussian covariance gives the final formula.
\end{proof}

\begin{proposition}[Rate of the stochastic linearization remainder]
\label{prop:bahadur-rate}
Under Theorem~\ref{thm:lad-clt}, suppose in addition that $f_\xi$ is Lipschitz on a neighborhood of zero. Then
\begin{equation}
\label{eq:bahadur-rate}
 \sup_{\theta\in\Scal_n(\eta_n)}
 \norm{\sqrt n(\theta^+-\thetastar)-H^{-1}Z_n}
 =O_P\big(n^{-1/4}+\sqrt n\eta_n\big).
\end{equation}
For the measurable choice in Corollary~\ref{cor:asymptotic-risk}, the mean-square bound is
\begin{equation}
\label{eq:bahadur-l2}
 \E\norm{\sqrt n(\hat\theta_n^+-\thetastar)-H^{-1}Z_n}^2
 \le C\big(n^{-1/2}+n\eta_n^2\big)
\end{equation}
for all sufficiently large $n$. Consequently,
\begin{equation}
\label{eq:risk-remainder}
 \Bigl|n\E\dist(\hat\theta_n,\Thetastar)^2
       -\frac{\tr(A^{-1})}{16f^2_\xi(0)}\Bigr|
 \le C\big(n^{-1/4}+\sqrt n\eta_n\big).
\end{equation}
The constants may depend on the dimension and on the distribution of $(X,y)$.
\end{proposition}

\begin{proof}
We use the score $g_v$ from the proof of Theorem~\ref{thm:lad-clt} and, for $t\in\R$, its shifted version
\[
 g_{v,t}(x,y):=-2\ell(y-\inner{x}{v}^2-t)\inner{x}{v}x,
 \qquad g_{v,0}=g_v .
\]
For $0<r\le1$, $\norm{v-\thetastar}\le r$ and $|t|\le r$, the residual $y-\inner{X}{v}^2-t=\xi-S_v-t$ can differ in sign from $\xi$ only if $|\xi|\le|S_v|+|t|\le Cr(1+\norm X^2)$. Hence every coordinate of $g_{v,t}-g_{\thetastar}$ has the envelope
\[
 D_r(X,\xi)=Cr\norm X^2+C\norm X^2\ind{|\xi|\le Cr(1+\norm X^2)}.
\]
Local boundedness of the noise density implies $\P(|\xi|\le s)\le Cs$ for all $s\ge0$. Independence and the design moment bounds therefore give
\[
 \E D_r^2\le C r^2\E\norm X^4+C r\E\big[(1+\norm X^2)\norm X^4\big]\le Cr.
\]
As in the proof of Theorem~\ref{thm:lad-clt}, the jump of $\ell$ means that the supremum over $\norm{v-\thetastar}\le r$ in \eqref{eq:local-score-modulus} below is not necessarily measurable, and we bound it through a countable class. Let $\mathcal G_r$ be the class of coordinates of $g_{v,t}-g_{\thetastar}$ with rational $v$ and $t$ such that $\norm{v-\thetastar}\le r$ and $|t|\le r$. As in the proof of Lemma~\ref{lem:countable}, take rational $v_k$ in the ball with $\norm{v_k-v}\le k^{-2}$ and rational $t_k\in[-2/k,-1/k]$, and hence $\norm{v_k-\thetastar}\le r$ and $|t_k|\le r$ for $k\ge2/r$. Then $g_{v_k,t_k}\to g_v$ pointwise, as in that proof, and dominated convergence with the envelope $D_r$ gives $(P_n-P)g_{v_k,t_k}\to(P_n-P)g_v$. The supremum over $\norm{v-\thetastar}\le r$ is therefore at most the supremum over $\mathcal G_r$. The class $\mathcal G_r$ has bounded VC-subgraph dimension, as in the proof of Theorem~\ref{thm:lad-clt}, and its uniform entropy integral relative to the envelope $D_r$ is bounded independently of $r$. Symmetrization and the uniform entropy maximal inequality \citep[Sections~2.5--2.6]{VanDerVaartWe96}, applied to $\mathcal G_r$, yield
\begin{equation}
\label{eq:local-score-modulus}
 \E^*\sup_{\norm{v-\thetastar}\le r}
 \norm{\sqrt n(P_n-P)(g_v-g_{\thetastar})}\le C\sqrt r.
\end{equation}

By Theorem~\ref{thm:lad-clt}, $\sup_{\theta\in\Scal_n(\eta_n)}\norm{\theta^+-\thetastar}=O_P(n^{-1/2})$. Applying \eqref{eq:local-score-modulus} with $r=Mn^{-1/2}$ and letting $M\to\infty$ gives $\sup_{\theta\in\Scal_n(\eta_n)}\norm{\sqrt n(P_n-P)(g_{\theta^+}-g_{\thetastar})}=O_P(n^{-1/4})$. The local Lipschitz condition gives
$G_\xi(s)-1/2=f_\xi(0)s+O(s^2)$, with a global remainder bound of this form after enlarging its constant. Substitution in the population score shows
\[
 Pg_v=H(v-\thetastar)+O(\norm{v-\thetastar}^2).
\]
Consequently, after multiplication by $\sqrt n$, the population remainder is $O_P(n^{-1/2})$. After the same scaling, the subdifferential diameter in \eqref{eq:diam-clt} is $O_P(n^{-1/2}\log n)$, and the subgradient of norm at most $\eta_n$ at an $\eta_n$-stationary point contributes at most $\sqrt n\eta_n$. The linearization in the proof of Theorem~\ref{thm:lad-clt} then proves \eqref{eq:bahadur-rate}.

\emph{Mean-square control.} Put
\[
 T_n(r)=\sup_{\norm{v-\thetastar}\le r}
 \norm{\mathbb G_n(g_v-g_{\thetastar})},\qquad
 V_n=\sup_{\theta\in\Scal_n(\eta_n)}\sqrt n\norm{\theta^+-\thetastar},
\]
with $V_n=0$ when the stationary set is empty. The proof of Corollary~\ref{cor:asymptotic-risk} gives $\E^*V_n^4\le C$. The same conditional Rademacher argument, applied to $\mathcal G_r$ and its envelope $D_r$, gives
\[
 \E^*T_n(r)^4\le C\E(P_nD_r^2)^2
 \le C\{(\E D_r^2)^2+n^{-1}\E D_r^4\}
 \le C(r^2+r/n)
\]
for radii bounded by a fixed constant. The last inequality uses local boundedness of the density and the design moments, exactly as for $\E D_r^2$.

Partition according to $V_n\le1$ and $2^{j-1}<V_n\le2^j$. Markov's inequality and $\E^*V_n^4\le C$ give $\P(V_n>2^{j-1})\le C2^{-4j}$, and the Cauchy--Schwarz inequality yields
\begin{align*}
 &\E^*\sup_{\theta\in\Scal_n(\eta_n)}
       \norm{\mathbb G_n(g_{\theta^+}-g_{\thetastar})}^2\le Cn^{-1/2}
   +C\sum_{j\ge1}\big(2^j n^{-1/2}+2^{j/2}n^{-3/4}\big)2^{-2j}
 \le Cn^{-1/2}.
\end{align*}
The sum has finitely many terms, since $2^jn^{-1/2}$ exceeds the radius $\Rz\norm{\thetastar}$ of the basin $\Ncal_{\Rz}$ for large $j$, and bounding it by the infinite series gives the display. After multiplication by $\sqrt n$, the population remainder has $L^2$ norm $O(n^{-1/2})$, since $\E^*V_n^4\le C$. After the same scaling, the subdifferential diameter has $L^2$ norm $O(n^{-1/2}\log n)$ by the sub-Gaussian tail bound for $\max_i\norm{X_i}^2$. The linearization therefore proves \eqref{eq:bahadur-l2} on the event that the stationary set is nonempty.

On the complementary event, the zero fallback and the bounded fourth moment of $Z_n$ give a contribution bounded by
$C\{n\P(\Scal_n(\eta_n)=\varnothing)+\P(\Scal_n(\eta_n)=\varnothing)^{1/2}\}$. The probability bound in the proof of Corollary~\ref{cor:asymptotic-risk} makes this contribution $O(n^{-1/2})$. Finally $H^{-1}Z_n$ has second moment $\tr(A^{-1})/(16f^2_\xi(0))$ for every $n$. Since $\dist(\hat\theta_n,\Thetastar)=\norm{\hat\theta_n^+-\thetastar}$ and $|\norm a^2-\norm b^2|\le\norm{a-b}(\norm a+\norm b)$, the Cauchy--Schwarz inequality, \eqref{eq:bahadur-l2} and the bounded second moments give \eqref{eq:risk-remainder}.
\end{proof}

\begin{corollary}[Normal approximation for scalar contrasts]
\label{cor:normal-approximation}
Under Proposition~\ref{prop:bahadur-rate}, let $\hat\theta_n$ be the measurable choice used in \eqref{eq:bahadur-l2}. For $u\in\R^d\setminus\{0\}$, define
\[
 \sigma_u^2=\frac{u^\top A^{-1}u}{16f^2_\xi(0)},\qquad
 T_{n,u}=\frac{\sqrt n\,u^\top(\hat\theta_n^+-\thetastar)}{\sigma_u}.
\]
Let $G\sim N(0,1)$ have distribution function $\Phi$, and write $d_W(U,V)=\sup_{\operatorname{Lip}(g)\le1}|\E g(U)-\E g(V)|$. For all sufficiently large $n$,
\begin{align}
 d_W(T_{n,u},G)&\le C\{n^{-1/4}+\sqrt n\eta_n\},\label{eq:normal-wasserstein}\\
 \sup_{t\in\R}|\P(T_{n,u}\le t)-\Phi(t)|
 &\le C\{n^{-1/4}(\log n)^{3/4}+\sqrt n\eta_n\}.\label{eq:normal-berry-esseen}
\end{align}
The bounds hold uniformly over $u\ne0$, with $C$ depending only on the fixed model.
\end{corollary}

\begin{proof}
Put $L_{n,u}=u^\top H^{-1}Z_n/\sigma_u$. The Cauchy--Schwarz inequality and \eqref{eq:bahadur-l2} give
\[
 d_W(T_{n,u},L_{n,u})\le\E|T_{n,u}-L_{n,u}|
 \le C\{n^{-1/4}+\sqrt n\eta_n\}.
\]
The variable $L_{n,u}$ is $n^{-1/2}$ times a sum of $n$ independent, identically distributed variables with mean zero, variance one and finite fourth moment, by Assumption~\ref{ass:design}. The normal approximation bound in \citet[Theorem~3.2]{Ross11} gives $d_W(L_{n,u},G)\le C n^{-1/2}$. The triangle inequality proves \eqref{eq:normal-wasserstein}. Uniformity in $u$ follows from $\sigma_u\ge c\norm u$ and the design moment bounds.

For \eqref{eq:normal-berry-esseen}, we strengthen the remainder bound to an event of probability at least $1-Cn^{-3}$. Use the score $g_v$ and the empirical process $\mathbb G_n$ from the proofs of Theorem~\ref{thm:lad-clt} and Corollary~\ref{cor:asymptotic-risk}. The concentration inequality below is stated for countable classes, whereas the scores are indexed by real parameters and jump where a residual vanishes. We therefore apply it to the countable classes with rational parameters and shifted residuals from the proofs of Theorem~\ref{thm:lad-clt} and Proposition~\ref{prop:bahadur-rate}, whose suprema dominate the suprema over all real parameters, as shown there. For such a countable class $\mathcal H$ of mean-zero coordinate scores with envelope $C(1+\norm X^2)$, put
\[
 S_{\mathcal H}=\sup_{h\in\mathcal H}|\mathbb G_n h|,\qquad
 v_{\mathcal H}^2=\sup_{h\in\mathcal H}\E h^2.
\]
The sub-Gaussian design assumption gives
$\norm{\max_{i\le n}(1+\norm{X_i}^2)}_{\psi_1}\le C\log n$.
By \citet[Theorem~4]{Adamczak08}, we obtain, for $t\ge1$,
\begin{equation}
\label{eq:score-tail-normal}
 \P\Bigl\{S_{\mathcal H}>
 C\Bigl(\E S_{\mathcal H}+v_{\mathcal H}\sqrt t+
 \frac{t\log n}{\sqrt n}\Bigr)\Bigr\}\le4e^{-t}.
\end{equation}
For the local increments $g_v-g_{\thetastar}$ with $\norm{v-\thetastar}\le r$, the countable class is $\mathcal G_r$, with envelope $D_r\le C(1+\norm X^2)$.

For the countable score class on the basin $\Ncal_{\Rz}$, \eqref{eq:vc-moment-risk} gives $\E S_{\mathcal H}\le C$ and $v_{\mathcal H}^2\le C$. Apply \eqref{eq:score-tail-normal} with $t=4\log n$ to each coordinate. Also, $\max_i\norm{X_i}^2\le C\log n$ except on an event of probability $Cn^{-3}$. Inequality \eqref{eq:pop-msr} and the diameter bound \eqref{eq:diam-clt} yield
\[
 \sup_{\theta\in\Scal_n(\eta_n)}\sqrt n\norm{\theta^+-\thetastar}
 \le C\Bigl\{\sqrt n\eta_n+\sqrt{\log n}
             +\frac{\log^2 n}{\sqrt n}\Bigr\}
 \le C\sqrt{\log n}
\]
on this event, using $\sqrt n\eta_n\to0$. Thus all the sign representatives lie within radius $r=C\sqrt{\log n/n}$ of $\thetastar$.

For the mean-zero elements of $\mathcal G_r$ on this ball, the proof of Proposition~\ref{prop:bahadur-rate} gives $v_{\mathcal H}^2\le\E D_r^2\le Cr$ and $\E S_{\mathcal H}\le C\sqrt r$. A second application of \eqref{eq:score-tail-normal}, again with $t=4\log n$, gives
\[
 \sup_{\norm{v-\thetastar}\le r}
 \norm{\mathbb G_n(g_v-g_{\thetastar})}
 \le C\Bigl\{n^{-1/4}(\log n)^{3/4}
              +\frac{\log^2 n}{\sqrt n}\Bigr\}
\]
except on an event of probability $Cn^{-3}$. The population expansion has remainder $C\sqrt n r^2$, and the subdifferential diameter contributes at most $C\log n/\sqrt n$. Substitution in the linearization proves
\[
\P^*\Bigl\{\sup_{\theta\in\Scal_n(\eta_n)}
 \norm{\sqrt n(\theta^+-\thetastar)-H^{-1}Z_n}
 >C\{n^{-1/4}(\log n)^{3/4}+\sqrt n\eta_n\}\Bigr\}
 \le Cn^{-3}.
\]
The term $\log^2 n/\sqrt n$ is absorbed for sufficiently large $n$. Corollary~\ref{cor:asymptotic-risk} also bounds the probability of an empty stationary set by $Cn^{-3}$.

Set $b_n=C\{n^{-1/4}(\log n)^{3/4}+\sqrt n\eta_n\}$. The preceding bounds imply $\P(|T_{n,u}-L_{n,u}|>b_n)\le Cn^{-3}$. The classical Berry--Esseen inequality gives
$\sup_t|\P(L_{n,u}\le t)-\Phi(t)|\le C n^{-1/2}$.
Using the inclusions at thresholds $t-b_n$ and $t+b_n$, and $\sup_t\Phi'(t)\le(2\pi)^{-1/2}$, gives
\[
 \sup_t|\P(T_{n,u}\le t)-\Phi(t)|
 \le C n^{-1/2}+Cn^{-3}+b_n/\sqrt{2\pi},
\]
which proves \eqref{eq:normal-berry-esseen}.
\end{proof}

The fourth-root term comes from the $L^2(P)$ modulus of the score. Finer distributional approximations for regression quantiles are developed by \citet{Portnoy12}.

\begin{corollary}[Comparison with Fisher information]
\label{cor:information}
Under Theorem~\ref{thm:lad-clt}, suppose the noise is Gaussian $N(0,\sigma_\xi^2)$, Laplace$(0,\sigma_\xi)$ or Cauchy$(0,\sigma_\xi)$, with fixed $\sigma_\xi>0$. Write $\mathcal I_\theta$ for the Fisher information in one observation $(X,y)$ at $\thetastar$, with the noise distribution held fixed. Then
\[
 \mathcal I_\theta=4I_\xi A,\qquad
 \frac{A^{-1}}{16f^2_\xi(0)}=c_\xi\mathcal I_\theta^{-1},\qquad
 c_\xi=\begin{cases}
 \pi/2,&\text{Gaussian},\\
 1,&\text{Laplace},\\
 \pi^2/8,&\text{Cauchy}.
 \end{cases}
\]
In particular, under Laplace noise the common limiting covariance of local LAD stationary points equals the inverse Fisher information.
\end{corollary}

\begin{proof}
For the location score $\ell_\xi(u)=-f_\xi'(u)/f_\xi(u)$, defined almost everywhere, the parameter score at $\thetastar$ is $2\ell_\xi(\xi)\inner{X}{\thetastar}X$. Independence gives its second-moment matrix $4I_\xi A$. The location information is $\sigma_\xi^{-2}$ for Gaussian and Laplace noise and $(2\sigma_\xi^2)^{-1}$ for Cauchy noise. The respective densities at zero are $(\sigma_\xi\sqrt{2\pi})^{-1}$, $(2\sigma_\xi)^{-1}$ and $(\pi\sigma_\xi)^{-1}$. Substituting these values into $c_\xi=I_\xi/(4f^2_\xi(0))$ proves the formula.
\end{proof}

\begin{corollary}[Consistent covariance estimation]
\label{cor:studentize}
Under Theorem~\ref{thm:lad-clt}, let $K$ be a bounded Lipschitz function of compact support with $\int K(u)\,du=1$ and choose $h_n\downarrow0$ with $\sqrt n h_n^2\to\infty$. Set
\[
 \hat f_\xi(0)=\frac1{nh_n}\sum_{i=1}^n
 K\Bigl(\frac{y_i-\inner{X_i}{\hat\theta_n}^2}{h_n}\Bigr),\qquad
 \hat A=\frac1n\sum_{i=1}^n\inner{X_i}{\hat\theta_n}^2X_iX_i^\top.
\]
Then $\hat f_\xi(0)\to_P f_\xi(0)$, $\hat A\to_P A$, and $
 16n\hat f^2_\xi(0)(\hat\theta_n^+-\thetastar)^\top
 \hat A(\hat\theta_n^+-\thetastar)\Longrightarrow\chi_d^2$.
 
Thus the corresponding ellipsoid and its negative give an asymptotic confidence set for $\Thetastar$. The bandwidth $h_n=n^{-1/8}$ satisfies the stated conditions, with $\sqrt n h_n^2=n^{1/4}$.
\end{corollary}

\begin{proof}
The kernel estimate using the true errors is consistent by continuity of $f_\xi$ at zero and $nh_n\to\infty$. The Lipschitz property of $K$ bounds its difference from $\hat f_\xi(0)$ by
\[
 \frac{C}{h_n^2}\frac1n\sum_i
 |\inner{X_i}{\hat\theta_n^+-\thetastar}\inner{X_i}{\hat\theta_n^++\thetastar}|
 \le\frac{C\opnorm{\Sigma_n}}{h_n^2}
 \norm{\hat\theta_n^+-\thetastar}\norm{\hat\theta_n^++\thetastar}=o_P(1).
\]
The law of large numbers for the fourth moments of $X$ and consistency of $\hat\theta_n^+$ give $\hat A\to_P A$. Positive definiteness holds with probability tending to one, and the final assertion follows from Theorem~\ref{thm:lad-clt} and Slutsky's theorem.
\end{proof}

\begin{proposition}[Density estimation by Richardson extrapolation]
\label{prop:richardson}
Let $K(u)=(1-|u|)_+$ and write $\hat f_h$ for its residual density estimate at bandwidth $h$. Define
\begin{equation}
\label{eq:richardson-density}
 \tilde f_h=3\hat f_h-3\hat f_{2h}+\hat f_{3h},\qquad
 W(u)=3K(u)-\frac32K(u/2)+\frac13K(u/3).
\end{equation}
Under Corollary~\ref{cor:studentize}, the estimate $\tilde f_{h_n}$ is consistent for $f_\xi(0)$ and yields the same limiting confidence region. Its positive version $\max\{n^{-1},\tilde f_{h_n}\}$ has the same limit.

Suppose the symmetrized noise density has the local expansion
\[
 \frac{f_\xi(t)+f_\xi(-t)}2=f_\xi(0)+a_1t+a_2t^2+O(t^3),\qquad t\downarrow0.
\]
For the estimate $\tilde f_h^{\,\circ}$ evaluated at the true errors,
\[
\E\tilde f_h^{\,\circ}=f_\xi(0)+O(h^3),\qquad
 \operatorname{Var}(\tilde f_h^{\,\circ})
 =\frac{35f_\xi(0)}{18nh}+o\big((nh)^{-1}\big).
\]
If $f_\xi$ is four times continuously differentiable near zero, its bias is
$f_\xi^{(4)}(0)h^4/10+o(h^4)$. For Laplace noise of scale $\sigma_\xi$, its bias is
$-f_\xi(0)h^3/(10\sigma_\xi^3)+O(h^4)$.
\end{proposition}

\begin{proof}
The kernel $W$ is bounded, Lipschitz and supported on $[-3,3]$. A change of variables gives
\[
 \int W=1,\qquad \int |u|W(u)\,du=\int u^2W(u)\,du=0.
\]
Thus Corollary~\ref{cor:studentize} applies directly. Consistency and $f_\xi(0)>0$ also justify the positive version. The triangular kernel has absolute moments
$\int |u|^jK(u)\,du=2/\{(j+1)(j+2)\}$. Consequently
\[
 \int |u|^3W(u)\,du=\frac35,\qquad
 \int u^4W(u)\,du=\frac{12}5,\qquad
 \int W(u)^2\,du=\frac{35}{18}.
\]
Expanding $\int W(u)f_\xi(hu)\,du$ proves the bias assertions. Under Laplace noise the cubic coefficient in the symmetrized density is $-f_\xi(0)/(6\sigma_\xi^3)$. Under four derivatives, symmetry removes the odd powers, and the fourth-order coefficient is $(12/5)/24=1/10$. Finally independence gives
\[
 \operatorname{Var}(\tilde f_h^{\,\circ})
 =\frac1{nh}\int W(u)^2f_\xi(hu)\,du
   -\frac1n\Bigl\{\int W(u)f_\xi(hu)\,du\Bigr\}^2.
\]
Continuity at zero and compact support prove the variance expansion.
\end{proof}

For Laplace noise, the uncorrected triangular estimate at the true errors has bias $-f_\xi(0)h/(3\sigma_\xi)+O(h^2)$. The two-scale combination $2\hat f_h-\hat f_{2h}$ cancels its linear term. The three-scale combination in \eqref{eq:richardson-density} cancels both the linear and quadratic terms and applies to all three noise distributions used in the inference experiment.

\section{Proofs for Sections~\ref{sec:prox-general} and~\ref{sec:prox-pr}}
\label{app:algorithm}

\subsection{Proof of Theorem~\ref{thm:prox-abstract}}

Throughout, $f$ is $\rho$-weakly convex and bounded below, \eqref{eq:model-accuracy} holds, $\alpha\in(0,1/K]$, and $\phi_t(\theta):=f(\theta;\theta_t)+\frac{1}{2\alpha}\norm{\theta-\theta_t}^2$ denotes the $t$-th subproblem, a $\frac1\alpha$-strongly convex function with minimizer $\theta_{t+1}$. By \eqref{eq:model-accuracy} and $K\le1/\alpha$,
\begin{equation}
\label{eq:phi-sandwich}
  f(\theta)\le\phi_t(\theta)\le f(\theta)+\frac1\alpha\norm{\theta-\theta_t}^2\qquad\text{for all }\theta,\qquad\text{and}\qquad\phi_t(\theta_t)=f(\theta_t).
\end{equation}

\begin{lemma}[Descent]
\label{lem:descent}
For every $t\ge0$ and $\theta\in\R^d$,
\[
  f(\theta_{t+1})+\frac{1}{2\alpha}\norm{\theta-\theta_{t+1}}^2\le f(\theta)+\frac1\alpha\norm{\theta-\theta_t}^2 .
\]
In particular $f(\theta_{t+1})+\frac{1}{2\alpha}\norm{\theta_{t+1}-\theta_t}^2\le f(\theta_t)$, the sequence $f(\theta_t)$ is nonincreasing, and $\sum_{t\ge0}\norm{\theta_{t+1}-\theta_t}^2\le2\alpha\,(f(\theta_0)-\inf f)<\infty$.
\end{lemma}

\begin{proof}
Strong convexity of $\phi_t$ gives $\phi_t(\theta)\ge\phi_t(\theta_{t+1})+\frac{1}{2\alpha}\norm{\theta-\theta_{t+1}}^2$ for all $\theta$. Combine with \eqref{eq:phi-sandwich}: $f(\theta)+\frac1\alpha\norm{\theta-\theta_t}^2\ge\phi_t(\theta)\ge f(\theta_{t+1})+\frac{1}{2\alpha}\norm{\theta-\theta_{t+1}}^2$. The choice $\theta=\theta_t$ gives the second claim, and summing it gives the third.
\end{proof}

\begin{lemma}[Near-stationary companion points]
\label{lem:ekeland-step}
For every $t\ge0$ there exists $\tilde\theta_t\in\R^d$ with
\[
  \norm{\tilde\theta_t-\theta_{t+1}}\le\norm{\theta_{t+1}-\theta_t}\qquad\text{and}\qquad\dist\big(0,\partial f(\tilde\theta_t)\big)\le\frac5\alpha\norm{\theta_{t+1}-\theta_t}.
\]
In particular $\norm{\tilde\theta_t-\theta_t}\le2\norm{\theta_{t+1}-\theta_t}$.
\end{lemma}

\begin{proof}
Let $Q_t(\theta):=f(\theta)+\big(\frac K2+\frac{1}{2\alpha}\big)\norm{\theta-\theta_t}^2$, which is weakly convex and bounded below. By \eqref{eq:model-accuracy}, $Q_t\ge\phi_t\ge\phi_t(\theta_{t+1})$ on $\R^d$, hence
\[
\begin{aligned}Q_t(\theta_{t+1})-\inf Q_t&\le Q_t(\theta_{t+1})-\phi_t(\theta_{t+1})\\ &=f(\theta_{t+1})-f(\theta_{t+1};\theta_t)+\frac K2\norm{\theta_{t+1}-\theta_t}^2\le K\norm{\theta_{t+1}-\theta_t}^2.\end{aligned}
\]
By the sum rule for a weakly convex function and a smooth convex quadratic \citep[Theorem~23.8]{Rockafellar70}, $\partial Q_t(\theta)=\partial f(\theta)+(K+\frac1\alpha)(\theta-\theta_t)$ for all $\theta$. If $\tau:=K\norm{\theta_{t+1}-\theta_t}^2=0$, then $\theta_{t+1}=\theta_t$ (recall $K>0$) minimizes $Q_t$, and hence $0\in\partial Q_t(\theta_{t+1})=\partial f(\theta_{t+1})$, and $\tilde\theta_t:=\theta_{t+1}$ works. If $\tau>0$, apply Lemma~\ref{lem:wc-facts}(e) to $Q_t$ at $\theta_{t+1}$ with $\gamma:=K\norm{\theta_{t+1}-\theta_t}$: there is $\tilde\theta_t$ with $\norm{\tilde\theta_t-\theta_{t+1}}\le\tau/\gamma=\norm{\theta_{t+1}-\theta_t}$ and $\dist(0,\partial Q_t(\tilde\theta_t))\le\gamma$. Since $\norm{\tilde\theta_t-\theta_t}\le2\norm{\theta_{t+1}-\theta_t}$,
\[
\begin{aligned}\dist\big(0,\partial f(\tilde\theta_t)\big)&\le\dist\big(0,\partial Q_t(\tilde\theta_t)\big)+\Big(K+\frac1\alpha\Big)\norm{\tilde\theta_t-\theta_t}\le\Big(3K+\frac2\alpha\Big)\norm{\theta_{t+1}-\theta_t}\le\frac5\alpha\norm{\theta_{t+1}-\theta_t},\end{aligned}
\]
using $K\le1/\alpha$.
\end{proof}

From now on assume in addition Condition~\ref{cond:annular} and \eqref{eq:init-cond}.

\begin{lemma}[Confinement]
\label{lem:confinement}
The iterates satisfy $\norm{\theta_t-\bar\theta}\le R/2$ for every $t\ge0$.
\end{lemma}

\begin{proof}
We argue by induction. The case $t=0$ is \eqref{eq:init-cond}. Assume $\norm{\theta_t-\bar\theta}\le R/2$ and suppose, for contradiction, that $\norm{\theta_{t+1}-\bar\theta}\ge R/2$. Since $r\le R/4<R/2\le R$, Condition~\ref{cond:annular} and \eqref{eq:phi-sandwich} give $\phi_t(\vartheta)\ge f(\vartheta)\ge f(\bar\theta)+\mu_f R^2/4$ for every $\vartheta$ with $\norm{\vartheta-\bar\theta}=R/2$. On the other hand, by Lemma~\ref{lem:descent} and \eqref{eq:init-cond}, $\phi_t(\theta_t)=f(\theta_t)\le f(\theta_0)<f(\bar\theta)+\mu_f R^2/4$. In particular $\norm{\theta_t-\bar\theta}<R/2$. The segment from $\theta_t$ to $\theta_{t+1}$ contains a point $\vartheta$ with $\norm{\vartheta-\bar\theta}=R/2$, and by convexity of $\phi_t$ and $\phi_t(\theta_{t+1})=\min\phi_t\le\phi_t(\theta_t)$,
\[
  f(\bar\theta)+\frac{\mu_f R^2}{4}\le\phi_t(\vartheta)\le\max\{\phi_t(\theta_t),\phi_t(\theta_{t+1})\}=\phi_t(\theta_t)<f(\bar\theta)+\frac{\mu_f R^2}{4},
\]
a contradiction.
\end{proof}

\begin{lemma}[One-step contraction on the annulus]
\label{lem:one-step}
If $2r\le\norm{\theta_t-\bar\theta}\le R/2$, then
\[
  f(\theta_{t+1})-f(\bar\theta)\le q^2\big(f(\theta_t)-f(\bar\theta)\big),\qquad
  q:=\Big(1+\frac{\min\{\alpha\mu_f,1\}^2}{200}\Big)^{-1/2}.
\]
\end{lemma}

\begin{proof}
We first show $\norm{\theta_{t+1}-\theta_t}\ge\beta\norm{\theta_t-\bar\theta}$ with $\beta:=\min\{\frac14,\frac{\alpha\mu_f}{10}\}$. The bound holds directly if $\norm{\theta_{t+1}-\theta_t}\ge\frac14\norm{\theta_t-\bar\theta}$. In the remaining case, Lemma~\ref{lem:ekeland-step} gives $\tilde\theta_t$ with $\norm{\tilde\theta_t-\theta_t}\le2\norm{\theta_{t+1}-\theta_t}<\frac12\norm{\theta_t-\bar\theta}$, hence $\frac12\norm{\theta_t-\bar\theta}\le\norm{\tilde\theta_t-\bar\theta}\le\frac32\norm{\theta_t-\bar\theta}$, and hence $r\le\norm{\tilde\theta_t-\bar\theta}\le\frac34R$ and $\tilde\theta_t$ lies in the annulus of Condition~\ref{cond:annular}. Therefore
\[
  \frac{\mu_f}{2}\norm{\theta_t-\bar\theta}\le\mu_f\norm{\tilde\theta_t-\bar\theta}\le\dist\big(0,\partial f(\tilde\theta_t)\big)\le\frac5\alpha\norm{\theta_{t+1}-\theta_t},
\]
which gives $\norm{\theta_{t+1}-\theta_t}\ge\frac{\alpha\mu_f}{10}\norm{\theta_t-\bar\theta}$. Now Lemma~\ref{lem:descent} with $\theta=\theta_t$ and with $\theta=\bar\theta$ gives, respectively,
\[
\begin{gathered}f(\theta_t)-f(\theta_{t+1})\ge\frac{1}{2\alpha}\norm{\theta_{t+1}-\theta_t}^2\ge\frac{\beta^2}{2\alpha}\norm{\theta_t-\bar\theta}^2,\quad f(\theta_{t+1})-f(\bar\theta)\le\frac1\alpha\norm{\theta_t-\bar\theta}^2.\end{gathered}
\]
Hence $f(\theta_t)-f(\theta_{t+1})\ge\frac{\beta^2}{2}\big(f(\theta_{t+1})-f(\bar\theta)\big)$, i.e., $f(\theta_{t+1})-f(\bar\theta)\le(1+\beta^2/2)^{-1}(f(\theta_t)-f(\bar\theta))$. Finally $\beta^2/2=\frac12\min\{\frac1{16},\frac{(\alpha\mu_f)^2}{100}\}\ge\frac{1}{200}\min\{1,(\alpha\mu_f)^2\}$, and hence $(1+\beta^2/2)^{-1}\le q^2$.
\end{proof}

\begin{proof}[Proof of Theorem~\ref{thm:prox-abstract}]
The bound $\norm{\theta_t-\bar\theta}\le R/2$ for every $t\ge0$ follows from Lemma~\ref{lem:confinement}. For the cluster points, Lemma~\ref{lem:descent} gives $\norm{\theta_{t+1}-\theta_t}\to0$, and hence the points $\tilde\theta_t$ of Lemma~\ref{lem:ekeland-step} satisfy $\norm{\tilde\theta_t-\theta_t}\to0$ and $\dist(0,\partial f(\tilde\theta_t))\to0$. Let $\theta_\infty$ be a cluster point of $(\theta_t)$, along a subsequence $t_k$. Then $\tilde\theta_{t_k}\to\theta_\infty$, and choosing $v_k\in\partial f(\tilde\theta_{t_k})$ with $\norm{v_k}=\dist(0,\partial f(\tilde\theta_{t_k}))\to0$, the closedness of the graph of $\partial f$ in Lemma~\ref{lem:wc-facts}(a) gives $0\in\partial f(\theta_\infty)$. Since $\norm{\theta_\infty-\bar\theta}\le R/2$ and Condition~\ref{cond:annular} excludes stationary points with $r\le\norm{\theta-\bar\theta}\le R$, we get $\norm{\theta_\infty-\bar\theta}<r$.

For \eqref{eq:prox-rate}, fix $t\ge0$ and distinguish two cases. If $\norm{\theta_j-\bar\theta}\ge2r$ for all $j\in\{0,\dots,t\}$, then Lemmas~\ref{lem:confinement} and~\ref{lem:one-step} apply at $j=0,\dots,t-1$ and give $f(\theta_t)-f(\bar\theta)\le q^{2t}(f(\theta_0)-f(\bar\theta))<q^{2t}\mu_f R^2/4$. Since $2r\le\norm{\theta_t-\bar\theta}\le R/2$, quadratic growth in Condition~\ref{cond:annular} yields $\mu_f\norm{\theta_t-\bar\theta}^2\le f(\theta_t)-f(\bar\theta)$, hence $\norm{\theta_t-\bar\theta}<q^tR/2$. Otherwise there is $j\le t$ with $\norm{\theta_j-\bar\theta}<2r$, and by monotonicity of $f(\theta_t)$, $f(\theta_t)-f(\bar\theta)\le f(\theta_j)-f(\bar\theta)\le\Delta_r$. If $\norm{\theta_t-\bar\theta}\ge r$, then $\theta_t$ lies in the annulus and quadratic growth gives $\norm{\theta_t-\bar\theta}\le\sqrt{\Delta_r/\mu_f}$. Otherwise $\norm{\theta_t-\bar\theta}<r$. In all cases $\norm{\theta_t-\bar\theta}\le q^tR/2+r+\sqrt{\Delta_r/\mu_f}$.
\end{proof}

\subsection{Proof of Theorem~\ref{thm:prox-pr}}

We prove the theorem with
\[
  c_0:=\Rz\min\Big\{\frac12,\ \sqrt{\frac{\mu}{16\bar\mu}}\Big\},\qquad C_2:=1+\sqrt{2+\frac{8\bar\mu}{\mu}}.
\]
Work on $\Ecal_n$ and fix $s$ with $\norm{\theta_0-s\thetastar}=\dist(\theta_0,\Thetastar)\le c_0\norm{\thetastar}$. We apply Theorem~\ref{thm:prox-abstract} with $f=\Fn$, $f(\cdot;\theta')=\Fn(\cdot;\theta')$ from \eqref{eq:pl-model}, $K=K_n=2\opnorm{\Sigma_n}$, and
\[
  \bar\theta=s\thetastar,\qquad\mu_f=\frac\mu4,\qquad r=r_n,\qquad R=\Rz\norm{\thetastar}.
\]
The function $\Fn$ is weakly convex by Lemma~\ref{lem:structure}(i) and bounded below by Lemma~\ref{lem:Z}(c). The model is convex and satisfies \eqref{eq:model-accuracy} with $K=K_n$ by Lemma~\ref{lem:structure}(iv). Condition~\ref{cond:annular}: the requirement $r\le R/4$ is the hypothesis $r_n<\Rz\norm{\thetastar}/4$, and on the annulus $r_n\le\norm{\theta-s\thetastar}\le\Rz\norm{\thetastar}$, Theorem~\ref{thm:landscape}(iii) and (ii) give $\Fn(\theta)-\Fn(s\thetastar)\ge\frac\mu4\norm{\theta-s\thetastar}^2$ and $\dist(0,\partial\Fn(\theta))\ge\frac\mu2\norm{\theta-s\thetastar}\ge\frac\mu4\norm{\theta-s\thetastar}$. Initialization \eqref{eq:init-cond}: $\norm{\theta_0-s\thetastar}\le c_0\norm{\thetastar}\le\Rz\norm{\thetastar}/2=R/2$, and by the upper bound in Theorem~\ref{thm:landscape}(iii), writing $\delta_0=\theta_0-s\thetastar$ and using $\eps_n=\mu r_n/4<\mu\Rz\norm{\thetastar}/16$, $c_0\le\Rz/2$ and $c_0^2\le\mu\Rz^2/(16\bar\mu)$,
\[
  \Fn(\theta_0)-\Fn(s\thetastar)\le\frac{\bar\mu}{2}c_0^2\norm{\thetastar}^2+\eps_nc_0\norm{\thetastar}<\frac{\mu\Rz^2\norm{\thetastar}^2}{32}+\frac{\mu\Rz^2\norm{\thetastar}^2}{32}=\frac{\mu_f R^2}{4}.
\]
Theorem~\ref{thm:prox-abstract} thus yields the statement about cluster points and $\norm{\theta_t-s\thetastar}\le q^t\Rz\norm{\thetastar}/2+r_n+\sqrt{4\Delta_{r_n}/\mu}$ with $q=(1+\min\{\alpha\mu/4,1\}^2/200)^{-1/2}$. Since $2r_n\le\Rz\norm{\thetastar}$, the upper bound in Theorem~\ref{thm:landscape}(iii) gives $\Delta_{r_n}\le\frac{\bar\mu}{2}(2r_n)^2+\eps_n\cdot2r_n=(2\bar\mu+\frac\mu2)r_n^2$, whence $\sqrt{4\Delta_{r_n}/\mu}\le\sqrt{2+8\bar\mu/\mu}\,r_n$ and \eqref{eq:pla-rate} follows. Finally, if $C_1\Kn\le1$ then \eqref{eq:uniform} gives $\opnorm{\Sigma_n}\le\opnorm{\Sigma}+C_1\sX^2\Kn\le2\sX^2$, and hence for $\alpha=1/K_n$, $\alpha\mu/4=\mu/(8\opnorm{\Sigma_n})\ge\lvs\lambda\sX^2\norm{\thetastar}^2/16$. \qed

\subsection{Inexact solutions of the subproblems}
\label{app:inexact}

Write $x$ for the current iterate, $\phi_x(v)=f(v;x)+\norm{v-x}^2/(2\alpha)$ for its convex model with the proximal term, and $u=\argmin\phi_x$. We retain the model-accuracy condition and $0<\alpha\le1/K$ from Section~\ref{sec:algorithm}. A number $\delta\ge0$ is an inner certificate if $\phi_x(z)-\inf\phi_x\le\delta$ for the computed point $z$.

\begin{lemma}[Companion point from an inner certificate]
\label{lem:inexact-companion}
For any inner certificate, set $s=\norm{z-x}$ and $h=(s^2+\alpha\delta)^{1/2}$. There is $\tilde z$ such that
\[
 \norm{\tilde z-z}\le h,\qquad
 \dist(0,\partial f(\tilde z))\le5h/\alpha.
\]
If $\delta\le s^2/(128\alpha)$, the bounds can instead be taken as
$\norm{\tilde z-z}\le s$ and $\dist(0,\partial f(\tilde z))\le6s/\alpha$.
\end{lemma}

\begin{proof}
Set $Q(v)=f(v)+(K/2+1/(2\alpha))\norm{v-x}^2$. As in Lemma~\ref{lem:ekeland-step}, $Q\ge\phi_x$ and
\[
 Q(z)-\inf Q\le Q(z)-\phi_x(z)+\delta\le K s^2+\delta\le h^2/\alpha.
\]
If $h>0$, Lemma~\ref{lem:wc-facts}(e) with $\gamma=h/\alpha$ gives $\tilde z$ with $\norm{\tilde z-z}\le h$ and $\dist(0,\partial Q(\tilde z))\le h/\alpha$. Since $\partial Q(\tilde z)=\partial f(\tilde z)+(K+1/\alpha)(\tilde z-x)$, $\norm{\tilde z-x}\le s+h$ and $K\le1/\alpha$,
\[
 \dist(0,\partial f(\tilde z))\le h/\alpha+(K+1/\alpha)(s+h)\le5h/\alpha.
\]
If $h=0$, then $z=x$ minimizes $Q$ and is a stationary point of $f$. If $\delta\le s^2/(128\alpha)$ and $s>0$, apply Lemma~\ref{lem:wc-facts}(e) instead with $\gamma=(K s^2+\delta)/s\le(1+1/128)s/\alpha$. The resulting $\tilde z$ satisfies $\norm{\tilde z-z}\le s$, hence $\norm{\tilde z-x}\le2s$, and $\dist(0,\partial f(\tilde z))\le\{1+1/128+4\}s/\alpha<6s/\alpha$. The case $s=0$ again gives exact stationarity.
\end{proof}

\begin{proof}[Proof of Corollary~\ref{cor:inexact}]
For each iteration let $x=\theta_t$, $z=\theta_{t+1}$, $s=\norm{z-x}$ and $\delta=\delta_t$. Strong convexity yields
\[
 \norm{z-u}\le\sqrt{2\alpha\delta}\le s/8,\qquad
 \norm{x-u}\ge7s/8.
\]
Consequently,
\[
 \phi_x(x)-\phi_x(z)\ge\frac{\norm{x-u}^2}{2\alpha}-\delta
 \ge\frac{3s^2}{8\alpha}\ge\frac{s^2}{4\alpha}.
\]
Since $f(z)\le\phi_x(z)$ and $\phi_x(x)=f(x)$, this proves sufficient descent and $\phi_x(z)\le\phi_x(x)$. The segment argument of Lemma~\ref{lem:confinement} therefore gives the same confinement to $B(\bar\theta,R/2)$. The steps are square summable, and Lemma~\ref{lem:inexact-companion} implies stationarity of every cluster point.

For the contraction, write $D=\norm{x-\bar\theta}$ and $w=\norm{u-\bar\theta}$. The last distance bound gives $s\le(8/7)\norm{x-u}\le(8/7)(D+w)$, and therefore
\[
 \delta\le\frac{(D+w)^2}{98\alpha}\le\frac{D^2+w^2}{49\alpha}.
\]
Comparing the strongly convex model at $u$ and $\bar\theta$, and using \eqref{eq:model-accuracy} together with $K\le1/\alpha$, gives
\begin{align*}
 f(z)-f(\bar\theta)&\le\phi_x(u)+\delta-f(\bar\theta)\le D^2/\alpha-w^2/(2\alpha)+\delta\le2D^2/\alpha.
\end{align*}
When $2r\le D\le R/2$, the relative-certificate part of Lemma~\ref{lem:inexact-companion} and the subregularity bound of Condition~\ref{cond:annular} imply
$s\ge\beta D$, $\beta=\min\{1/4,\alpha\mu_f/12\}$, by exactly the geometric argument of Lemma~\ref{lem:one-step}. Combining with sufficient descent shows
\[
 f(x)-f(z)\ge\frac{\beta^2 D^2}{4\alpha}
 \ge\frac{\beta^2}{8}\{f(z)-f(\bar\theta)\}.
\]
Here $\beta^2/8\ge\min\{\alpha\mu_f,1\}^2/1152$, and hence contraction holds with the factor specified in the corollary. The two cases in the proof of Theorem~\ref{thm:prox-abstract}, before and after the first entrance into $B(\bar\theta,2r)$, give the asserted distance bound with the same $\Delta_r$. The phase retrieval specialization follows as in Theorem~\ref{thm:prox-pr}.
\end{proof}

\paragraph{A computable certificate for LAD}
With $r_i=y_i-\inner{X_i}{x}^2$ and row vectors $B_i^\top=2\inner{X_i}{x}X_i^\top$, the inner problem in the step $v$ is
\[
 \min_{v\in\R^d}\Bigl\{J(v):=\frac1n\norm{r-Bv}_1+\frac{\norm{v}^2}{2\alpha}\Bigr\}.
\]
The identity $\norm{w}_1/n=\max_{\norm{u}_\infty\le1/n}\inner{u}{w}$ gives its dual objective
\[
 D(u)=\inner{r}{u}-\frac\alpha2\norm{B^\top u}^2,
 \qquad\norm{u}_\infty\le1/n.
\]
Every primal step $v$ and feasible dual vector $u$ give the computable certificate $\delta=J(v)-D(u)\ge0$. Writing $w=r-Bv$, the identity
\[
 \delta=\sum_{i=1}^n |w_i|\Bigl(\frac1n-u_i\sgn(w_i)\Bigr)
       +\frac{1}{2\alpha}\norm{v-\alpha B^\top u}^2
\]
expresses the gap as a sum of nonnegative terms. The experiments evaluate this expression to retain numerical accuracy for large residuals. Coordinatewise clipping makes an approximate dual vector feasible. Strong duality follows from the finite continuous convex loss and the coercive quadratic term, or directly from the subgradient optimality conditions. These formulas give both the relative stopping rule in Corollary~\ref{cor:inexact} and the finite-tolerance companion bound in Lemma~\ref{lem:inexact-companion}.

\begin{corollary}[Statistical error of a finite-precision output]
\label{cor:finite-output}
In the phase retrieval model, let $z$ be a computed prox-linear iterate with inner certificate $\delta$, previous iterate $x$, and $h=(\norm{z-x}^2+\alpha\delta)^{1/2}$. On $\Ecal_n$, if
$\dist(z,\Thetastar)+h\le\Rz\norm{\thetastar}$, then
\[
 \dist(z,\Thetastar)\le\frac{\eps_n}{\mu}
       +\Bigl(1+\frac{5}{\alpha\mu}\Bigr)h.
\]
For observations with distribution $P\in\Pcal_\zeta$, the same conclusion holds on $\Ecal_n^P$ with $\eps_n+\eps_\zeta$ in place of $\eps_n$.
\end{corollary}

\begin{proof}
Lemma~\ref{lem:inexact-companion} places $\tilde z$ within $h$ of $z$, and the condition $\dist(z,\Thetastar)+h\le\Rz\norm{\thetastar}$ puts both points in the same ball $\bB(s\thetastar,\Rz\norm{\thetastar})$. Apply \eqref{eq:approx-rate} to $\tilde z$ with $\eta=5h/\alpha$ and then use the triangle inequality. For observations with distribution $P\in\Pcal_\zeta$, Theorem~\ref{thm:misspec}(iii) is used in the same way.
\end{proof}

The following corollary gives the limiting distribution at an output that is certified by the stopping rule.
Its condition on the certificate involves computed quantities only.
The condition $\dist(z_n,\Thetastar)\le\Rz\norm{\thetastar}/2$ holds for all iterates on the event $\Ecal_n$, by Theorem~\ref{thm:prox-abstract} as applied in the proof of Theorem~\ref{thm:prox-pr}.

\begin{corollary}[Asymptotic distribution at certified outputs]
\label{cor:certified-clt}
Under Theorem~\ref{thm:lad-clt}, let $z_n$ be a computed prox-linear output with previous iterate $x_n$, inner gap $\delta_n$ and admissible stepsize $\alpha_n=O_P(1)$. Suppose $\dist(z_n,\Thetastar)\le\Rz\norm{\thetastar}/2$ with probability tending to one and that the computed quantities satisfy
\[
 \frac5{\alpha_n}\big(\norm{z_n-x_n}^2+\alpha_n\delta_n\big)^{1/2}
 \le\tau_n,\qquad \sqrt n\tau_n\longrightarrow0,
\]
for a deterministic sequence $\tau_n$. Then $z_n$ has the limiting distribution in \eqref{eq:lad-clt}, and the covariance estimate of Corollary~\ref{cor:studentize} remains consistent when evaluated at $z_n$. Under the additional assumption of Proposition~\ref{prop:bahadur-rate},
\[
 \norm{\sqrt n(z_n^+-\thetastar)-H^{-1}Z_n}
 =O_P\big(n^{-1/4}+\sqrt n\tau_n\big).
\]
\end{corollary}

\begin{proof}
Lemma~\ref{lem:inexact-companion} supplies $\tilde z_n$ with
\[
 \norm{z_n-\tilde z_n}\le\alpha_n\tau_n/5=o_P(n^{-1/2}),\qquad
 \dist(0,\partial\Fn(\tilde z_n))\le\tau_n.
\]
Since $\dist(z_n,\Thetastar)\le\Rz\norm{\thetastar}/2$ with probability tending to one, both points lie in the same ball $\bB(s\thetastar,\Rz\norm{\thetastar})$ with probability tending to one. Theorem~\ref{thm:lad-clt} applies to $\tilde z_n$, and its expansion holds for $z_n$ as well by the displayed distance bound. The proof of Corollary~\ref{cor:studentize} uses only that the parameter error is $O_P(n^{-1/2})$, and hence it also applies at $z_n$. Proposition~\ref{prop:bahadur-rate} gives the last assertion in the same way.
\end{proof}

\section{Proof of Theorem~\ref{thm:init}: initialization}
\label{app:init}

Throughout this appendix $X\sim N(0,I_d)$ with $d\ge2$, $\xi$ is independent of $X$, $z:=\inner{X}{\vstar}$, and $p(\tau):=\P(y\le\tau)$. For $\tau\in\R$ let $E(\tau):=\E[XX^\top\ind{y\le\tau}]=M(\{(x,y'):y'\le\tau\})$.

\begin{lemma}[Population structure of the half-sample covariance]
\label{lem:phi}
\begin{enumerate}[label=(\alph*),nosep]
\item The response $y$ has a Lebesgue density. Hence $p$ is continuous, and the quartiles $q_a:=\inf\{\tau:p(\tau)\ge a\}$, $a\in\{1/4,3/4\}$, satisfy $p(q_a)=a$.
\item The covariance identity $E(\tau)=p(\tau)I_d-\phi(\tau)\vstar\vstar^\top$ holds for every $\tau$, with $\phi$ as in \eqref{eq:phi}.
\item The function $\phi$ is continuous on $\R$, and $\phi(\tau)>0$ whenever $\P(\xi<\tau)>0$. In particular $\phi>0$ on $[q_{1/4},q_{3/4}]$ and $\phi_*=\min_{[q_{1/4},q_{3/4}]}\phi>0$.
\item For $\tau\in[q_{1/4},q_{3/4}]$, the smallest eigenvalue of $E(\tau)$ is $p(\tau)-\phi(\tau)$, it is simple with unit eigenvectors $\pm\vstar$, and the gap to the next eigenvalue is $\phi(\tau)$.
\end{enumerate}
\end{lemma}

\begin{proof}
\emph{Part (a).} Write $y=\norm{\thetastar}^2z^2+\xi$ with $z^2\sim\chi^2_1$ absolutely continuous and independent of $\xi$, and hence $y$ has the density $\E[f_{\norm{\thetastar}^2z^2}(\cdot-\xi)]$. Hence $p$ is continuous, and $p(q_a)=a$.

\emph{Part (b).} Write $X=z\vstar+G$ with $G:=X-z\vstar\sim N(0,I_d-\vstar\vstar^\top)$ independent of $z$, hence of $(z,\xi)$, hence of $y$. Then $XX^\top=z^2\vstar\vstar^\top+z(\vstar G^\top+G\vstar^\top)+GG^\top$, and for $B:=\{y\le\tau\}$, $\E[z\vstar G^\top\indA{B}]=\E[z\indA{B}]\vstar\,\E[G]^\top=0$ and $\E[GG^\top\indA{B}]=(I_d-\vstar\vstar^\top)p(\tau)$. Therefore $E(\tau)=\E[z^2\indA{B}]\vstar\vstar^\top+p(\tau)(I_d-\vstar\vstar^\top)=p(\tau)I_d-\big(p(\tau)-\E[z^2\indA{B}]\big)\vstar\vstar^\top$, and $p(\tau)-\E[z^2\indA{B}]=\E[(1-z^2)\indA{B}]=\phi(\tau)$.

\emph{Part (c).} Continuity follows from dominated convergence and $\P(y=\tau)=0$. Conditioning on $\xi$, $\phi(\tau)=\E[h((\tau-\xi)/\norm{\thetastar}^2)]$ with $h(a):=\E[(1-z^2)\ind{z^2\le a}]$, $a\in\R$. For $a\le0$, $h(a)=0$. For $a>0$, $h(a)=\int_{-\sqrt a}^{\sqrt a}(1-u^2)\varphi(u)\,du$ with $\varphi$ the standard normal density, and hence $h(0^+)=0$, $h(a)\to\E[1-z^2]=0$ as $a\to\infty$, and $h'(a)=(1-a)\varphi(\sqrt a)/\sqrt a$, which is positive on $(0,1)$ and negative on $(1,\infty)$. Hence $h>0$ on $(0,\infty)$, and $\phi(\tau)=\E[h((\tau-\xi)/\norm{\thetastar}^2)]$ is positive if and only if $\P(\tau-\xi>0)>0$. Since $y\ge\xi$, $\P(\xi<q_{1/4})\ge\P(y<q_{1/4})=1/4>0$, and hence $\phi>0$ on $[q_{1/4},\infty)$. Continuity on the compact interval gives $\phi_*>0$.

\emph{Part (d).} By (b), $E(\tau)$ has eigenvalue $p(\tau)-\phi(\tau)$ along $\vstar$ and eigenvalue $p(\tau)$ on its orthogonal complement. Part (c) gives $\phi(\tau)>0$, and $d\ge2$ ensures that the orthogonal complement is nonempty.
\end{proof}

For Laplace noise of scale $\sigma_\xi=\norm{\thetastar}^2$ and the median $m$ of $y$, one finds numerically $\phi(m)\approx0.31$ and $\phi_*=\phi(q_{1/4})\approx0.17$. For Gaussian noise of the same scale, $\phi(m)\approx0.32$ and $\phi_*\approx0.18$. For Cauchy noise, $\phi(m)\approx0.26$ and $\phi_*\approx0.12$.

\begin{proof}[Proof of Theorem~\ref{thm:init}]
For $X\sim N(0,I_d)$, Assumption~\ref{ass:design} holds with $\sX^2=8/3$, since $\E\exp(g^2/\sX^2)=(1-2/\sX^2)^{-1/2}$ for $g\sim N(0,1)$. Assumption~\ref{ass:ident} holds with $\lambda=9/64$, since $\E[\inner{X}{\thetastar}^2\inner{X}{u}^2]=\norm{\thetastar}^2+2\inner{u}{\thetastar}^2\ge\norm{\thetastar}^2$ for every unit vector $u$. We work on the intersection of three events. The first is $\Ecal_n$ from Theorem~\ref{thm:uniform}. The second is the event $\Ecal_n^{(1)}$ from Lemma~\ref{lem:uniform-cov} for the class $\Wcal_1=\{\{y'\le\tau\}:\tau\in\R\}$, which has VC dimension one and satisfies the countable approximation property by Lemma~\ref{lem:countable}, and hence that
\begin{equation}
\label{eq:E1}
\begin{split}
  \sup_{\tau\in\R}\opnorm{M_n(\{y'\le\tau\})-E(\tau)}
  &\le C_0\sX^2\Bigl(\sqrt{\frac{(1+d)\log n}{n}}+\frac{(1+d)\log n}{n}\Bigr)\le2C_0\sX^2\,\Kn .
\end{split}
\end{equation}
The third is the event $\Ecal_n^{(2)}:=\{q_{1/4}\le\hat m\le q_{3/4}\}$. Each of the first two has probability at least $1-n^{-d}$. For the third, $\{\hat m<q_{1/4}\}\subseteq\{\#\{i:y_i<q_{1/4}\}\ge\lceil n/2\rceil\}$, and $\#\{i:y_i<q_{1/4}\}$ is Binomial$(n,1/4)$ by Lemma~\ref{lem:phi}(a). Hoeffding's inequality \citep{Hoeffding63} gives $\P(\mathrm{Bin}(n,1/4)\ge n/2)\le e^{-2n(1/4)^2}=e^{-n/8}$. Similarly $\{\hat m>q_{3/4}\}\subseteq\{\#\{i:y_i\le q_{3/4}\}\le n/2\}$, whose probability is at most $e^{-n/8}$. Hence the intersection has probability at least $1-2n^{-d}-2e^{-n/8}$.

\emph{Direction.} Since $\hat Q=M_n(\{y'\le\hat m\})$, \eqref{eq:E1} applied at the (random) value $\tau=\hat m$ gives $\opnorm{\hat Q-E(\hat m)}\le2C_0\sX^2\Kn$ on $\Ecal_n^{(1)}$. On $\Ecal_n^{(2)}$, Lemma~\ref{lem:phi}(d) applies to $E(\hat m)$: its smallest eigenvalue is simple with eigenvector $\vstar$ and eigengap $\phi(\hat m)\ge\phi_*$. By the Davis--Kahan theorem in the form of \citet[Corollary~1]{YuWaSa15}, applied to the smallest eigenvalue,
\[
  \sin\angle(\hat v,\vstar)\le\frac{2\opnorm{\hat Q-E(\hat m)}}{\phi(\hat m)}\le\frac{4C_0\sX^2\Kn}{\phi_*}.
\]
Since $\dist(\hat v,\{\pm\vstar\})^2=2-2|\inner{\hat v}{\vstar}|\le2(1-\inner{\hat v}{\vstar}^2)=2\sin^2\angle(\hat v,\vstar)$, we obtain
\begin{align*}
 \dist(\hat v,\{\pm\vstar\})&\le\sqrt2\sin\angle(\hat v,\vstar)
 \le\frac{4\sqrt2C_0\sX^2}{\phi_*}\Kn=\frac{32\sqrt2C_0}{3\phi_*}\Kn\le\frac{16C_0}{\phi_*}\Kn,
\end{align*}
which is \eqref{eq:init-dir}.

\emph{Magnitude.} On $\Ecal_n$, Theorem~\ref{thm:landscape}(i), Theorem~\ref{thm:uniform} and the second bound in \eqref{eq:pop-upper} give, throughout $\bB(\thetastar,\Rz \norm{\thetastar})$,
\[
 \inner{g}{\theta-\thetastar}\ge\mu\norm{\theta-\thetastar}^2-\eps_n\norm{\theta-\thetastar},
 \qquad \norm{g}\le\bar\mu\norm{\theta-\thetastar}+\eps_n
 \quad(g\in\partial\Fn(\theta)).
\]
Apply Lemma~\ref{lem:radial-init} below with $f=\Fn$, $\eps=\eps_n$ and $e=e_n$. It gives \eqref{eq:init-amp}, including existence of a minimizer in Step 3. Its inequalities hold simultaneously for every unit direction $v$ with $\norm{v-\vstar}\le e_n$, and hence the magnitude may be estimated from the same observations as the direction. Finally, we verify the claim made after Theorem~\ref{thm:init}. Since the model constants do not depend on $n$ and $d$, $h_n/\norm{\thetastar}+e_n\le C\Kn$ and $r_n/\norm{\thetastar}\le C\Kn$. Each required inequality thus follows from $\Kn\le c$ for a fixed sufficiently small $c>0$. This holds if $n\ge\max\{4d\log n/c^2,4d\log n/c\}$, and therefore if $n\ge C d\log n$ after increasing $C$.
\end{proof}

\begin{lemma}[Magnitude from radial first-order conditions]
\label{lem:radial-init}
Let $\thetastar\ne0$, $0<R<1$, and let $f$ be finite and weakly convex. Suppose that for every $\theta\in\bB(\thetastar,R\norm{\thetastar})$ and every $g\in\partial f(\theta)$,
\[
 \inner{g}{\theta-\thetastar}\ge\mu\norm{\theta-\thetastar}^2-\eps\norm{\theta-\thetastar},\qquad
 \norm{g}\le\bar\mu\norm{\theta-\thetastar}+\eps,
\]
where $\mu>0$, $\bar\mu\ge0$ and $\eps\ge0$. Let $v$ be unit with $\norm{v-\vstar}\le e$, and suppose $T(t)=f(\sqrt t\,v)$ is convex and continuous on $[0,\infty)$. Set
\[
 h=8(1+\bar\mu/\mu)\norm{\thetastar}e+8\eps/\mu.
\]
If $h+\norm{\thetastar}e<R\norm{\thetastar}$, then $T$ attains its minimum, every minimizer $\hat t$ satisfies $|\sqrt{\hat t}-\norm{\thetastar}|\le h$, and
$\norm{\sqrt{\hat t}\,v-\thetastar}\le h+\norm{\thetastar}e$.
\end{lemma}

\begin{proof}
First suppose $h>0$. At $\theta_\pm=(\norm{\thetastar}\pm h)v$ write
$\delta_\pm=\theta_\pm-\thetastar=\pm hv+\norm{\thetastar}(v-\vstar)$ and $D_\pm=\norm{\delta_\pm}$. Both points lie in the assumed ball and $\norm{\thetastar}-h>0$. Since $h\ge8\norm{\thetastar}e$ and $h\ge8\eps/\mu$, we have $7h/8\le D_\pm\le9h/8$. For every $g\in\partial f(\theta_\pm)$,
\begin{align*}
 \pm h\inner{g}{v}
 &=\inner{g}{\delta_\pm}-\norm{\thetastar}\inner{g}{v-\vstar}\ge \mu D_\pm^2-\eps D_\pm-\norm{\thetastar}e(\bar\mu D_\pm+\eps)\\
 &=D_\pm(\mu D_\pm-\eps-\norm{\thetastar}e\bar\mu)-\norm{\thetastar}e\eps>0.
\end{align*}
Indeed, $\eps+\norm{\thetastar}e\bar\mu\le\mu h/8$, and hence the first term on the last line is at least $21\mu h^2/32$, whereas $\norm{\thetastar}e\eps\le\mu h^2/64$. Regularity of a weakly convex function identifies the subgradients of its restriction to the line with the projections $\inner{g}{v}$. Changing variable from radius $r>0$ to $t=r^2$ divides these subgradients by $2r$. Thus all subgradients of $T$ at $(\norm{\thetastar}-h)^2$ are negative and all at $(\norm{\thetastar}+h)^2$ are positive. Convexity and continuity imply existence of a minimizer and place every minimizer strictly between these two points. If $h=0$, then $e=\eps=0$. The same argument holds at $\norm{\thetastar}\pm h'$ for each $h'\in(0,R\norm{\thetastar})$ and letting $h'\downarrow0$ gives the result. The final norm bound is the triangle inequality.
\end{proof}

\section{Proofs for Section~\ref{sec:misspec}}
\label{app:misspec}

\subsection{Proof of Theorem~\ref{thm:misspec}}

Let $P\in\Pcal_\zeta$. Since $P_X=P_{0,X}$, the pair $(X,y)\sim P$ satisfies Assumptions~\ref{ass:loss} and~\ref{ass:design} with the same $\sX$ and the same $\Sigma$, and hence Lemma~\ref{lem:structure} and Theorem~\ref{thm:uniform} apply to $\Fpop^P$ and to the empirical risk of a sample from $P$ for every conditional distribution of the response.

\emph{Proof of (i).} Fix $\theta$ and $u\in\Sphere^{d-1}$ and set $\psi(x,y'):=\Psi'\big(y'-\inner{x}{\theta}^2;\,-2\inner{x}{\theta}\inner{x}{u}\big)$, a Borel function with $|\psi(x,y')|\le b(x):=2|\inner{x}{\theta}||\inner{x}{u}|$. By Lemma~\ref{lem:structure}(ii) and the disintegration of $P$ and $P_0$ along their common first marginal,
\[
  \dirder{\Fpop^P}{\theta}{u}-\dirder{\Fpop}{\theta}{u}=\int\Big[\int\psi(x,y')\,\big(P_{y|x}-P_{0,y|x}\big)(dy')\Big]P_X(dx).
\]
For two probability measures $Q,Q'$ on $\R$ and a Borel function $\psi$ with $|\psi|\le b$, the signed measure $Q-Q'$ has total variation $\norm{Q-Q'}=2\sup_A|Q(A)-Q'(A)|$, and hence $|\int\psi\,d(Q-Q')|\le2b\norm{Q-Q'}_{\TV}$. Hence, for $P_X$-almost every $x$, the inner integral is bounded by $2b(x)\zeta$, and by the Cauchy--Schwarz inequality
\[
\begin{aligned}\big|\dirder{\Fpop^P}{\theta}{u}-\dirder{\Fpop}{\theta}{u}\big|&\le2\zeta\,\E b(X)=4\zeta\,\E\big|\inner{X}{\theta}\inner{X}{u}\big|\le4\zeta\sqrt{\theta^\top\Sigma\theta}\sqrt{u^\top\Sigma u}\le4\opnorm{\Sigma}\zeta\norm{\theta}.\end{aligned}
\]
By Lemma~\ref{lem:wc-facts}(b) the functions $\dirder{\Fpop^P}{\theta}{\cdot}$ and $\dirder{\Fpop}{\theta}{\cdot}$ are the support functions of the compact convex sets $\partial\Fpop^P(\theta)$ and $\partial\Fpop(\theta)$, whose Hausdorff distance is the supremum over $u\in\Sphere^{d-1}$ of the difference of support functions \citep[Lemma~1.8.14]{Schneider14}. This gives \eqref{eq:misspec-hausdorff}, together with $\opnorm{\Sigma}\le\sX^2$.

\emph{Proof of (ii).} Fix $s$ and $\theta$ with $\norm{\delta}\le\Rz\norm{\thetastar}$, $\delta=\theta-s\thetastar$. Then $\norm{\theta}\le2\norm{\thetastar}$ and (i) gives $\dH(\partial\Fpop^P(\theta),\partial\Fpop(\theta))\le8\sX^2\zeta\norm{\thetastar}=\eps_\zeta$. By Lemma~\ref{lem:wc-facts}(b) and \eqref{eq:pop-msr},
\[
\begin{aligned}\min_{v\in\partial\Fpop^P(\theta)}\inner{v}{\delta}&=-\dirder{\Fpop^P}{\theta}{-\delta}\ge-\dirder{\Fpop}{\theta}{-\delta}-\eps_\zeta\norm{\delta}=\min_{v\in\partial\Fpop(\theta)}\inner{v}{\delta}-\eps_\zeta\norm{\delta}\ge\mu\norm{\delta}^2-\eps_\zeta\norm{\delta}.\end{aligned}
\]
If $\theta_P$ is a stationary point of $\Fpop^P$ and $\dist(\theta_P,\Thetastar)\le\Rz\norm{\thetastar}$, choose $s$ with $\norm{\theta_P-s\thetastar}=\dist(\theta_P,\Thetastar)$. Since $0\in\partial\Fpop^P(\theta_P)$, the left-hand side above is at most $0$ at $\theta=\theta_P$, whence $\mu\norm{\delta}^2\le\eps_\zeta\norm{\delta}$ and \eqref{eq:misspec-bias} follows.

\emph{Proof of (iii).} On $\Ecal_n^P$, Theorem~\ref{thm:uniform} applied to the distribution $P$ gives $\dH(\partial\Fn(\theta),\partial\Fpop^P(\theta))\le C_1\sX^2\norm{\theta}\Kn$ for all $\theta$ and $\opnorm{\Sigma_n-\Sigma}\le C_1\sX^2\Kn$. For $\theta$ with $\norm{\theta-s\thetastar}\le\Rz\norm{\thetastar}$, the triangle inequality for the Hausdorff distance and (i) yield
\[
  \dH\big(\partial\Fn(\theta),\partial\Fpop(\theta)\big)\le\dH\big(\partial\Fn(\theta),\partial\Fpop^P(\theta)\big)+\dH\big(\partial\Fpop^P(\theta),\partial\Fpop(\theta)\big)\le\eps_n+\eps_\zeta .
\]
The proof of Theorem~\ref{thm:landscape} in Appendix~\ref{app:empirical} used the event $\Ecal_n$ only through the inequality $\dH(\partial\Fn(\theta),\partial\Fpop(\theta))\le\eps_n$ on $\bB(s\thetastar,\Rz\norm{\thetastar})$, together with the population bounds \eqref{eq:pop-msr} and \eqref{eq:pop-upper} for $\Fpop=\Fpop^{P_0}$, which are unaffected by the contamination. Replacing $\eps_n$ by $\eps_n+\eps_\zeta$ throughout, and accordingly $r_n=4\eps_n/\mu$ by $r_{n,\zeta}=4(\eps_n+\eps_\zeta)/\mu$, reproduces Theorem~\ref{thm:landscape}(i)--(iii) on $\Ecal_n^P$. The proofs of Theorems~\ref{thm:rate} and~\ref{thm:prox-pr} in Appendices~\ref{app:empirical} and~\ref{app:algorithm} use Theorem~\ref{thm:landscape} and the identity $\eps_n=\mu r_n/4$, which becomes $\eps_n+\eps_\zeta=\mu r_{n,\zeta}/4$. They also use the weak convexity of $\Fn$ from Lemma~\ref{lem:structure}(i), the lower bound on $\Fn$ from Lemma~\ref{lem:Z}(c), and the model accuracy of Lemma~\ref{lem:structure}(iv) together with the bound on $\opnorm{\Sigma_n}$. Lemma~\ref{lem:Z}(c) depends only on $\Psi$ and on Assumption~\ref{ass:loss-noise} for $P_0$, and hence all these facts are available on $\Ecal_n^P$. This proves (iii), and \eqref{eq:misspec-pla} is the resulting form of \eqref{eq:pla-rate}. \qed

\subsection{Proof of Theorem~\ref{thm:contam-init}}

Let $q_{1/4},q_{3/4}$ be the quartiles of $y$ under $P_0$, and let $E_0(\tau)=\E_{P_0}[XX^\top\ind{y\le\tau}]$. Integrating the conditional total-variation inequality gives, for every $\tau$,
\[
 |P(y\le\tau)-P_0(y\le\tau)|\le\zeta,
 \qquad |P(y<\tau)-P_0(y<\tau)|\le\zeta.
\]
Since the distribution of $y$ under $P_0$ is continuous, $P(y<q_{1/4})\le1/4+\zeta$ and $P(y\le q_{3/4})\ge3/4-\zeta$. The lower sample median can fall below $q_{1/4}$ only if at least $n/2$ responses are strictly below that quartile. It can exceed $q_{3/4}$ only if at most $n/2$ responses are at or below that quartile. Hoeffding's inequality therefore yields
\[
 P(q_{1/4}\le\hat m\le q_{3/4})\ge1-2\exp\{-2n(1/4-\zeta)^2\}.
\]
Counting responses strictly below $q_{1/4}$ and at or below $q_{3/4}$ keeps these bounds valid when $P$ has atoms.

For a unit vector $u$, conditional disintegration gives
\[
 \bigl|u^\top\{\E_P[XX^\top\ind{y\le\tau}]-E_0(\tau)\}u\bigr|
 \le\zeta\E\inner{X}{u}^2=\zeta.
\]
Apply Lemma~\ref{lem:uniform-cov} under $P$ to the class of half-lines in the response, and intersect its event with $\Ecal_n^P$ and the median event. On this intersection, of the asserted probability,
\[
 \opnorm{\hat Q-E_0(\hat m)}\le2C_0\sX^2\Kn+\zeta.
\]
Since $q_{1/4}\le\hat m\le q_{3/4}$, Lemma~\ref{lem:phi} shows that the smallest eigenvalue of $E_0(\hat m)$ is separated from its other eigenvalues by at least $\phi_*$. The same Davis--Kahan argument as in Appendix~\ref{app:init} gives
\[
 \dist(\hat v,\{\pm\vstar\})
 \le\frac{4\sqrt2C_0\sX^2\Kn+2\sqrt2\zeta}{\phi_*}
 \le e_{n,\zeta},
\]
using $\sX^2=8/3$ and $2\sqrt2<3$. On $\Ecal_n^P$, the triangle inequality from the proof of Theorem~\ref{thm:misspec} gives $\dH(\partial\Fn(\theta),\partial\Fpop(\theta))\le\eps_n+\eps_\zeta$ on each ball $\bB(s\thetastar,\Rz\norm{\thetastar})$. Combining with \eqref{eq:pop-msr} and \eqref{eq:pop-upper} verifies both hypotheses of Lemma~\ref{lem:radial-init} with $\eps=\eps_n+\eps_\zeta$ and $e=e_{n,\zeta}$. This proves the magnitude and initialization bounds. Theorem~\ref{thm:misspec}(iii) then proves the claimed convergence of all subsequent prox-linear iterates. \qed

\section{Numerical implementation and results}
\label{app:numerics}

\subsection{Initialization and convex subproblems}
For an even sample size, we take the sample median to be the lower middle order statistic. If $v$ is a unit eigenvector for the smallest eigenvalue of the lower-half covariance matrix in Algorithm~\ref{alg:init}, the LAD magnitude estimate is available directly. Define $w_i=(X_i^\top v)^2$ and $q_i=y_i/w_i$ for the positive weights. A weighted median $\tilde t$ of the $q_i$, with weights $w_i$, minimizes $\sum_i|y_i-tw_i|$ over $t\in\R$. The constrained solution is $\hat t=\max\{\tilde t,0\}$, and the initializer is $\sqrt{\hat t}\,v$.

For a current iterate $\theta$, write $r_i=y_i-(X_i^\top\theta)^2$ and let the $i$th row of $B$ be $2(X_i^\top\theta)X_i^\top$. The LAD step solves
\[
 \min_{h\in\R^d}\Bigl\{\frac1n\norm{r-Bh}_1+\frac{1}{2\alpha}\norm h^2\Bigr\}.
\]
An epigraph formulation has constraints $Bh-t\le r$ and $-Bh-t\le-r$. We use this formulation for independent numerical checks. The recovery and inference experiments use constraint generation for an equivalent formulation. Take $a_i=1$ for $r_i\ge0$ and $a_i=-1$ otherwise. The identity
\[
 |r_i-(Bh)_i|-|r_i|=-a_i(Bh)_i+2\{a_i(Bh)_i-|r_i|\}_+
\]
removes the response-dependent constant from the objective. Its quadratic program minimizes
\[
 -a^\top Bh+2\sum_i t_i+\frac{n}{2\alpha}\norm h^2
 \quad\text{subject to}\quad t_i\ge0,\quad t_i\ge a_i(Bh)_i-|r_i|.
\]
If $\lambda_i$ is the dual multiplier of the second constraint, the original dual coordinate is $u_i=a_i(1-\lambda_i)/n$. Clipping gives a feasible dual vector for the same gap identity and stopping rule. Both formulations have the same unique minimizing step. For this quadratic program, constraint generation proceeds as follows. It starts with the $\min\{n,\max\{64,\lceil4\sqrt n\rceil\}\}$ rows having the smallest $|r_i|/\norm{B_i}$. Rows outside this set initially retain the dual sign $a_i$. Clarabel solves each reduced program with absolute gap tolerance $10^{-11}$, relative gap tolerance $10^{-12}$ and feasibility tolerance $10^{-12}$. After each solve, every omitted row satisfying $a_i(Bh)_i>|r_i|$ is added. The process repeats until all omitted signs agree with the returned step. On this event the omitted hinge terms vanish, and hence the reduced minimizer also minimizes the full convex model. The full-data primal--dual gap verifies its accuracy. The full quadratic program supplies a fallback after $20$ passes or when further accuracy is needed. It uses Clarabel with absolute gap tolerance $10^{-10}$, relative gap tolerance $10^{-12}$ and feasibility tolerance $10^{-11}$, followed by OSQP refinement at tolerances $10^{-10}$ and $10^{-12}$ if required. Each Clarabel call allows $300$ iterations, and each OSQP refinement allows $100000$ iterations.

For the Hadamard design, the scaled dual variable $v\in[-1,1]^n$ solves
\[
 \min_{v\in[-1,1]^n}\Bigl\{\frac{\alpha}{2n}\norm{B^\top v}^2-r^\top v\Bigr\},
 \qquad h=\frac{\alpha}{n}B^\top v.
\]
We evaluate the objective after adding the constant $r^\top\sgn(r)$. The gradient is $Bh-r$, and the duality gap is
\[
 \delta=\frac1n\sum_i|r_i-(Bh)_i|
 \big\{1-v_i\sgn(r_i-(Bh)_i)\big\}.
\]
The first subproblem uses L-BFGS-B with $15$ curvature pairs, at most $30000$ iterations and $60000$ function evaluations. Subsequent subproblems start from the preceding feasible dual vector and use projected Newton--CG. The free coordinates are the interior coordinates and boundary coordinates that violate the first-order sign condition. On these coordinates, the conjugate gradient method approximately solves the Newton equation for the dual Hessian $\alpha BB^\top/n$, with diagonal regularization $10^{-7}I$, relative tolerance $0.02$ and at most $300$ iterations. Projection onto the box and an Armijo search with coefficient $10^{-4}$ and at most $24$ halvings determine the update. A projected gradient step is used if the search fails. L-BFGS-B refines the dual vector if further accuracy is needed after at most $100$ Newton iterations. Every accepted step satisfies the same primal--dual gap criterion. Hadamard products require $O(n\log d)$ operations, and $\Sigma_n=I_d$ gives $\alpha=1/2$. The initialization uses a matrix-free eigensolver with tolerance $10^{-9}$.

\subsection{Comparison methods and reproducibility}
For MTWF at a nonzero iterate, put $z_i=\inner{X_i}{\theta}$, $e_i=z_i^2-y_i$ and $m=\med_i|e_i|$. The update is
\begin{gather*}
 \theta^+=\theta-\frac{0.4}{n}\sum_{i=1}^ns_iX_i,\qquad
 s_i=\begin{cases}e_i/z_i,&i\in\mathcal I,\\0,&i\notin\mathcal I,\end{cases}\\
 \text{where}\quad\mathcal I=\{i:0.3\norm\theta\le|z_i|\le5\norm\theta,\quad
 |e_i|\le12m|z_i|/\norm\theta\}.
\end{gather*}
A zero-norm iterate terminates the update. For TAF, put $b_i=\sqrt{\max\{y_i,0\}}$ and use
\[
 \theta^+=\theta-\frac{0.6}{n}\sum_{i=1}^ns_iX_i,\qquad
 s_i=\{z_i-b_i\sgn(z_i)\}\ind{|z_i|>b_i/1.7}.
\]
Each flow receives $1000$ iterations from the common initialization. Nonlinear least squares uses the analytic Jacobian in a Levenberg--Marquardt solver, with $300$ permitted residual evaluations and convergence tolerances $10^{-10}$.

Independent random streams are generated from master seeds $0$, $1$ and $2$ for recovery, inference and image reconstruction, respectively. Each numerical worker uses one linear algebra thread. The Monte Carlo standard error for a mean is the sample standard deviation divided by the square root of the number of repetitions. For RMSE, we divide the standard error of the mean squared error by twice the observed RMSE, using the delta method. For a coverage estimate $\hat p$ based on $N$ repetitions, it is $\{\hat p(1-\hat p)/N\}^{1/2}$.

We checked both dense inner formulations against independent SLSQP and OSQP solutions on twelve small problems and against five analytic one-measurement solutions. The maximum difference between independently computed dense steps was below $4.3\times10^{-7}$. We also checked the gap identity with a response of magnitude $10^{12}$. Explicit Hadamard matrices in dimensions $8$, $16$ and $32$ agree with the matrix-free forward and adjoint products to within $1.1\times10^{-14}$. The dense and matrix-free initializers agree to within $10^{-7}$. Matrix-free inner solutions satisfy the objective and distance bounds given by their independently computed primal--dual gaps.

\subsection{Additional numerical results}

\makeatletter
\setlength{\@fptop}{0pt}
\setlength{\@fpsep}{20pt}
\makeatother

Tables~\ref{tab:scaling-details}--\ref{tab:image-contamination} give further numerical results. The additional contamination experiment uses the same image, observation model and stopping rules as Section~\ref{sec:experiments}, with $\zeta=0.10$ and $n/d=15$.

\begin{table}[t]
\caption{Mean squared recovery errors for Figure~\ref{fig:scaling}, with Monte Carlo standard errors in parentheses. The empirical and asymptotic values are multiplied by $10^4$. Each cell uses $20$ repetitions.}
\label{tab:scaling-details}
\centering
\small\setlength{\tabcolsep}{4pt}
\begin{tabular}{lrrrr}
\toprule
Noise & $d$ & $n$ & Observed MSE & Asymptotic MSE \\
\midrule
Laplace & $2^{4}$ & $3\cdot2^{7}$ & 7.63 (0.55) & 3.99 \\
Laplace & $2^{4}$ & $3\cdot2^{8}$ & 2.62 (0.27) & 2.00 \\
Laplace & $2^{4}$ & $3\cdot2^{9}$ & 1.31 (0.15) & 0.998 \\
Laplace & $2^{5}$ & $3\cdot2^{8}$ & 6.25 (0.45) & 4.08 \\
Laplace & $2^{5}$ & $3\cdot2^{9}$ & 3.13 (0.21) & 2.04 \\
Laplace & $2^{5}$ & $3\cdot2^{10}$ & 1.16 (0.079) & 1.02 \\
Laplace & $2^{7}$ & $3\cdot2^{10}$ & 6.96 (0.25) & 4.14 \\
Laplace & $2^{7}$ & $3\cdot2^{11}$ & 2.91 (0.097) & 2.07 \\
Laplace & $2^{7}$ & $3\cdot2^{12}$ & 1.37 (0.047) & 1.04 \\
\midrule
Cauchy & $2^{4}$ & $3\cdot2^{7}$ & 14.2 (1.6) & 9.85 \\
Cauchy & $2^{4}$ & $3\cdot2^{8}$ & 5.63 (0.55) & 4.93 \\
Cauchy & $2^{4}$ & $3\cdot2^{9}$ & 2.88 (0.28) & 2.46 \\
Cauchy & $2^{5}$ & $3\cdot2^{8}$ & 12.5 (0.77) & 10.1 \\
Cauchy & $2^{5}$ & $3\cdot2^{9}$ & 6.15 (0.44) & 5.03 \\
Cauchy & $2^{5}$ & $3\cdot2^{10}$ & 2.94 (0.23) & 2.52 \\
Cauchy & $2^{7}$ & $3\cdot2^{10}$ & 14.8 (0.47) & 10.2 \\
Cauchy & $2^{7}$ & $3\cdot2^{11}$ & 6.45 (0.20) & 5.11 \\
Cauchy & $2^{7}$ & $3\cdot2^{12}$ & 2.89 (0.073) & 2.56 \\
\bottomrule
\end{tabular}
\end{table}
\begin{table}[t]
\caption{Paired differences in mean image recovery error, multiplied by $10^3$. Each difference subtracts the comparison method from PLA on the same $20$ repetitions. Parentheses give Monte Carlo standard errors of the paired differences.}
\label{tab:image-paired}
\centering
\small\setlength{\tabcolsep}{4pt}
\begin{tabular}{lrrr}
\toprule
Noise setting & $n/d$ & PLA minus MTWF & PLA minus TAF \\
\midrule
Laplace $0.2$ & 5 & $-30.1$ (0.35) & $-28.2$ (0.22) \\
Laplace $0.2$ & 10 & $-27.3$ (0.16) & $-25.6$ (0.21) \\
Laplace $0.2$ & 15 & $-24.3$ (0.17) & $-23.3$ (0.17) \\
\midrule
Laplace $0.5$ & 5 & $-69.7$ (1.50) & $-39.7$ (1.00) \\
Laplace $0.5$ & 10 & $-64.4$ (0.56) & $-38.1$ (0.52) \\
Laplace $0.5$ & 15 & $-57.6$ (0.41) & $-37.4$ (0.44) \\
\midrule
Cauchy $0.2$ & 5 & $-93.2$ (1.40) & $-83.3$ (1.10) \\
Cauchy $0.2$ & 10 & $-70.9$ (0.57) & $-68.5$ (0.42) \\
Cauchy $0.2$ & 15 & $-58.9$ (0.46) & $-62.3$ (0.40) \\
\midrule
Laplace $0.2$, $\zeta=0.05$ & 5 & $-20.9$ (0.42) & $-27.8$ (0.49) \\
Laplace $0.2$, $\zeta=0.05$ & 10 & $-24.3$ (0.28) & $-26.2$ (0.28) \\
Laplace $0.2$, $\zeta=0.05$ & 15 & $-23.2$ (0.16) & $-24.1$ (0.22) \\
\bottomrule
\end{tabular}
\end{table}
\begin{table}[t]
\caption{Coverage of nominal $95\%$ regions in percent, with Monte Carlo standard errors in parentheses. The oracle region uses the true limiting covariance, and the plug-in region uses the estimated covariance as in \eqref{eq:main-confidence}. Each cell uses $1000$ repetitions.}
\label{tab:coverage-oracle}
\centering
\small\setlength{\tabcolsep}{4pt}
\begin{tabular}{lrrr}
\toprule
Noise & $n$ & Oracle covariance & Estimated covariance \\
\midrule
Gaussian & $2^{12}$ & 94.7 (0.7) & 93.6 (0.8) \\
Gaussian & $2^{14}$ & 94.3 (0.7) & 94.4 (0.7) \\
Gaussian & $2^{16}$ & 95.7 (0.6) & 95.9 (0.6) \\
Gaussian & $2^{18}$ & 96.2 (0.6) & 96.3 (0.6) \\
\midrule
Laplace & $2^{12}$ & 90.8 (0.9) & 91.4 (0.9) \\
Laplace & $2^{14}$ & 93.7 (0.8) & 93.8 (0.8) \\
Laplace & $2^{16}$ & 95.0 (0.7) & 94.9 (0.7) \\
Laplace & $2^{18}$ & 94.2 (0.7) & 94.1 (0.7) \\
\midrule
Cauchy & $2^{12}$ & 94.2 (0.7) & 93.4 (0.8) \\
Cauchy & $2^{14}$ & 94.2 (0.7) & 93.2 (0.8) \\
Cauchy & $2^{16}$ & 95.4 (0.7) & 95.0 (0.7) \\
Cauchy & $2^{18}$ & 95.2 (0.7) & 94.7 (0.7) \\
\bottomrule
\end{tabular}
\end{table}
\begin{table}[t]
\caption{Image recovery with Laplace noise of scale $0.2$ and $\zeta=0.10$ at $n/d=15$. Each method uses $20$ repetitions. Errors and Monte Carlo standard errors in parentheses are multiplied by $10^3$.}
\label{tab:image-contamination}
\centering
\small\setlength{\tabcolsep}{4pt}
\begin{tabular}{lr}
\toprule
Method & Mean error \\
\midrule
Init. & 208 (0.55) \\
PLA & \textbf{43.6} (0.14) \\
MTWF & 64.0 (0.21) \\
TAF & 68.2 (0.24) \\
\bottomrule
\end{tabular}
\end{table}

\subsection{Several starting points}
\label{sec:multistart}
This experiment uses the first $20$ repetitions of each configuration in Section~\ref{sec:inference-experiment} with $n\le2^{16}$, with the same data, tolerance and solver. Besides the spectral initialization $\hat\theta_0$, we start the prox-linear method from the five points $\hat\theta_0+0.2\norm{\hat\theta_0}u_k$, where $u_1,\dots,u_5$ are independent and uniform on the unit sphere. Let $D$ be the largest distance between the sign-aligned outputs $\hat\theta^+$ of the six runs. Table~\ref{tab:multistart} reports $\sqrt nD$ and $\sqrt n\norm{\hat\theta^+-\thetastar}$ for the run started at $\hat\theta_0$. All runs stop by the certificate. In each configuration the median of $\sqrt nD$ is below $10^{-12}$, and hence the six runs typically return the same point up to numerical precision. The largest value over all repetitions is $0.07$, whereas $\sqrt n\norm{\hat\theta^+-\thetastar}$ is about one. This agrees with Theorem~\ref{thm:lad-clt}, by which any two $\eta_n$-stationary points in the basin $\Ncal_{\Rz}$ differ by $o_P(n^{-1/2})$ once their signs are aligned.

\begin{table}[t]
\caption{Several starting points. Median and maximum over $20$ repetitions of $\sqrt nD$, where $D$ is the largest distance between the six sign-aligned outputs, and the mean of $\sqrt n\norm{\hat\theta^+-\thetastar}$ for the run started at the spectral initialization.}
\label{tab:multistart}
\centering
\small\setlength{\tabcolsep}{4pt}
\begin{tabular}{lrrrr}
\toprule
Noise & $n$ & Median of $\sqrt nD$ & Maximum of $\sqrt nD$ & Mean of $\sqrt n\norm{\hat\theta^+-\thetastar}$ \\
\midrule
Gaussian & $2^{12}$ & $1.3\times10^{-13}$ & $1.7\times10^{-2}$ & 0.99 \\
Gaussian & $2^{14}$ & $4.2\times10^{-13}$ & $7.2\times10^{-2}$ & 1.07 \\
Gaussian & $2^{16}$ & $2.0\times10^{-13}$ & $4.2\times10^{-11}$ & 0.97 \\
\midrule
Laplace & $2^{12}$ & $2.9\times10^{-13}$ & $2.7\times10^{-3}$ & 0.88 \\
Laplace & $2^{14}$ & $8.7\times10^{-14}$ & $1.6\times10^{-9}$ & 0.76 \\
Laplace & $2^{16}$ & $1.3\times10^{-13}$ & $7.5\times10^{-3}$ & 0.88 \\
\midrule
Cauchy & $2^{12}$ & $7.7\times10^{-13}$ & $6.6\times10^{-10}$ & 1.42 \\
Cauchy & $2^{14}$ & $1.2\times10^{-13}$ & $2.6\times10^{-11}$ & 1.34 \\
Cauchy & $2^{16}$ & $1.6\times10^{-13}$ & $2.2\times10^{-2}$ & 1.15 \\
\bottomrule
\end{tabular}
\end{table}

\subsection{Stopping after a fixed number of iterations}
\label{sec:iterations}
\begin{figure}[t]
\centering
\includegraphics[width=\textwidth]{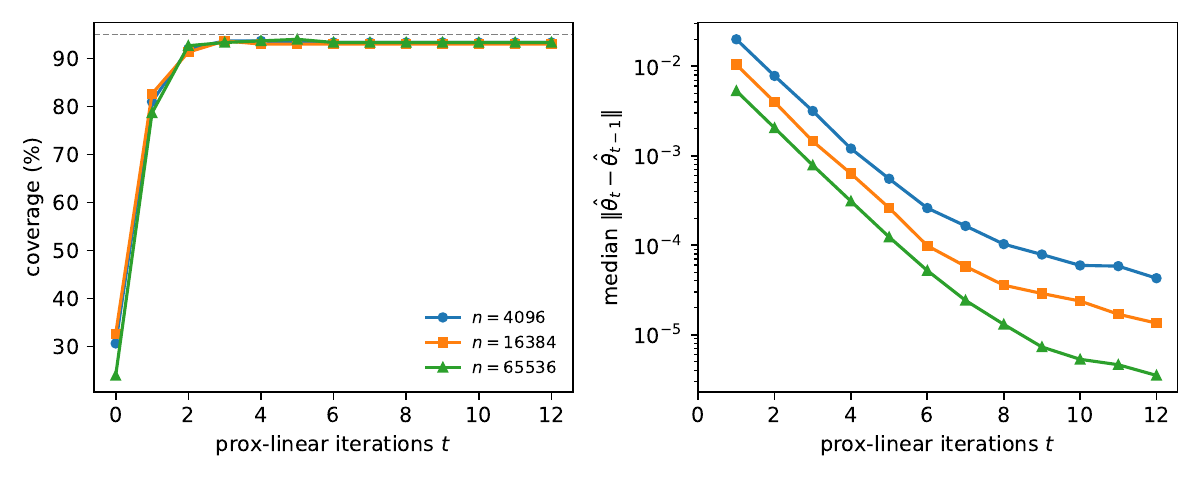}
\caption{Stopping after $t$ prox-linear iterations, for each sample size, with $100$ repetitions for each of the three noise distributions. The left panel shows the coverage of the nominal $95\%$ region, pooled over the noise distributions, and the dashed line marks $95\%$. The right panel shows the median update $\norm{\hat\theta_t-\hat\theta_{t-1}}$ over the runs that have not stopped before iteration $t$.}
\label{fig:iterations}
\end{figure}

This experiment uses the first $100$ repetitions of each configuration in Section~\ref{sec:inference-experiment} with $n\le2^{16}$, with the same data, initialization, tolerance and solver. We stop the prox-linear method after $t$ iterations, $t=0,\dots,12$, and compute the confidence region \eqref{eq:main-confidence} at the iterate $\hat\theta_t$, where $\hat\theta_0$ is the spectral initialization. A run whose certificate falls below $\tau_n$ before iteration $t$ keeps its final iterate, which is the estimate in Table~\ref{tab:coverage}. Table~\ref{tab:iterations} pools the three noise distributions and the three sample sizes, and Figure~\ref{fig:iterations} shows the sample sizes separately.

The spectral initialization has about $2.3$ times the asymptotic RMSE and coverage below $35\%$. After three iterations the coverage and the RMSE equal those of the final estimate, and they do not change during the next nine iterations. At $t=3$ the median update $\norm{\hat\theta_t-\hat\theta_{t-1}}$ is $0.18$ times the asymptotic RMSE, and the median certificate is $2.0n^{-1/2}$. In these configurations a certificate of about $2n^{-1/2}$ therefore already gives the coverage and the RMSE of the final estimate, whereas Section~\ref{sec:inference-experiment} uses the much smaller tolerance $\tau_n=0.025n^{-4/5}$.

\begin{table}[t]
\caption{Stopping after $t$ prox-linear iterations, pooled over the three noise distributions and the three sample sizes, with $100$ repetitions per configuration. Coverage of the nominal $95\%$ region is in percent, with Monte Carlo standard errors in parentheses. The RMSE ratio is the observed RMSE divided by the asymptotic RMSE of Section~\ref{sec:inference-experiment}, averaged over the nine configurations. The update $\norm{\hat\theta_t-\hat\theta_{t-1}}$, divided by the asymptotic RMSE, and the certificate, multiplied by $\sqrt n$, are medians over the runs that have not stopped before iteration $t$. The last column gives the percentage of runs that have stopped before iteration $t$.}
\label{tab:iterations}
\centering
\small\setlength{\tabcolsep}{4pt}
\begin{tabular}{rrrrrr}
\toprule
$t$ & Coverage & RMSE ratio & Update & Certificate & Stopped \\
\midrule
0 & 29.1 (1.5) & 2.34 & -- & -- & 0.0 \\
1 & 80.8 (1.3) & 1.29 & 1.115 & 13.49 & 0.0 \\
2 & 92.0 (0.9) & 1.05 & 0.453 & 5.23 & 0.0 \\
3 & 93.6 (0.8) & 1.00 & 0.176 & 2.02 & 0.0 \\
4 & 93.4 (0.8) & 1.00 & 0.071 & 0.81 & 0.0 \\
5 & 93.4 (0.8) & 0.99 & 0.030 & 0.34 & 0.1 \\
6 & 93.2 (0.8) & 1.00 & 0.012 & 0.14 & 2.0 \\
7 & 93.2 (0.8) & 1.00 & 0.007 & 0.08 & 8.0 \\
8 & 93.2 (0.8) & 1.00 & 0.004 & 0.04 & 19.2 \\
9 & 93.2 (0.8) & 1.00 & 0.003 & 0.03 & 29.8 \\
10 & 93.2 (0.8) & 1.00 & 0.002 & 0.02 & 41.6 \\
11 & 93.2 (0.8) & 1.00 & 0.002 & 0.02 & 50.8 \\
12 & 93.2 (0.8) & 1.00 & 0.001 & 0.01 & 57.9 \\
\bottomrule
\end{tabular}
\end{table}

\subsection{Rademacher design}
\label{sec:rademacher}
This experiment uses the first $10$ repetitions of the sample-size configurations in Section~\ref{sec:recovery-experiment} with $d\in\{16,32\}$. We replace each sensing vector by its coordinatewise sign, and hence the coordinates of $X$ are independent Rademacher variables, and keep the noise, the initialization and the stopping rule. We use two signals, $\thetastar$ uniform on the unit sphere as in Section~\ref{sec:recovery-experiment}, and $\thetastar=(e_1+e_2)/\sqrt2$.

Let $\vstar=\thetastar/\norm{\thetastar}$ and $V_*:=\E[\inner{X}{\vstar}^2XX^\top]$. For this design $u^\top V_*u=1+2\inner{u}{\vstar}^2-2\sum_ju_j^2v_{*j}^2$ for every unit vector $u$. For the uniform signal the smallest eigenvalue of $V_*$ lies between $0.33$ and $0.80$ in these runs, and hence Assumption~\ref{ass:ident} holds. For $\thetastar=(e_1+e_2)/\sqrt2$ and $u=(e_1-e_2)/\sqrt2$ one has $\inner{X}{\vstar}\inner{X}{u}=(X_1^2-X_2^2)/2=0$, and hence Assumption~\ref{ass:ident} fails. The population risk then grows at most like $t^4$ along $u$. Indeed, $W(\thetastar+tu)=-t^2\inner{X}{u}^2$, and $\inner{X}{u}^2$ equals $0$ or $2$ with probability $1/2$ each, and hence \eqref{eq:F-excess} and \eqref{eq:Z-bounds} give $\Fpop(\thetastar+tu)-\Fpop(\thetastar)=Z(-2t^2)/2\le2\uvs t^4$ for $2t^2\le\Tw$.

Table~\ref{tab:rademacher} reports the mean squared error of the prox-linear estimate. For the uniform signal it decreases roughly in proportion to $1/n$, and every run stops by the certificate. For $\thetastar=(e_1+e_2)/\sqrt2$ the mean squared error is $2$ to $17$ times larger, most of it lies along $u$, and up to $4$ of the $10$ runs per configuration reach the limit of $120$ iterations without meeting the certificate.

\begin{table}[t]
\caption{Rademacher design. Mean squared error of the prox-linear estimate multiplied by $10^4$, with Monte Carlo standard errors in parentheses, for $\thetastar$ uniform on the unit sphere and for $\thetastar=(e_1+e_2)/\sqrt2$, over $10$ repetitions. For the second signal the table also gives the mean of $\inner{\hat\theta^+-\thetastar}{u}^2$ multiplied by $10^4$, with $u=(e_1-e_2)/\sqrt2$, and the number of runs that stop at the iteration limit.}
\label{tab:rademacher}
\centering
\small\setlength{\tabcolsep}{4pt}
\begin{tabular}{lrrrrrr}
\toprule
 & & & Uniform & \multicolumn{3}{c}{$\thetastar=(e_1+e_2)/\sqrt2$} \\
\cmidrule(lr){4-4}\cmidrule(lr){5-7}
Noise & $d$ & $n$ & MSE & MSE & Along $u$ & Limit \\
\midrule
Laplace & $2^{4}$ & $3\cdot2^{7}$ & 7.86 (1.39) & 28.71 (15.61) & 22.69 & 1 \\
Laplace & $2^{4}$ & $3\cdot2^{8}$ & 2.71 (0.30) & 12.95 (3.73) & 10.70 & 3 \\
Laplace & $2^{4}$ & $3\cdot2^{9}$ & 1.59 (0.18) & 26.16 (7.06) & 24.83 & 3 \\
Laplace & $2^{5}$ & $3\cdot2^{8}$ & 7.38 (0.73) & 42.65 (10.88) & 34.96 & 2 \\
Laplace & $2^{5}$ & $3\cdot2^{9}$ & 3.26 (0.24) & 10.15 (3.77) & 6.70 & 3 \\
Laplace & $2^{5}$ & $3\cdot2^{10}$ & 1.22 (0.06) & 7.35 (4.77) & 6.14 & 2 \\
\midrule
Cauchy & $2^{4}$ & $3\cdot2^{7}$ & 19.59 (2.24) & 89.02 (21.76) & 71.13 & 0 \\
Cauchy & $2^{4}$ & $3\cdot2^{8}$ & 5.22 (0.61) & 22.93 (10.01) & 18.20 & 2 \\
Cauchy & $2^{4}$ & $3\cdot2^{9}$ & 3.12 (0.24) & 29.29 (10.53) & 26.53 & 3 \\
Cauchy & $2^{5}$ & $3\cdot2^{8}$ & 16.82 (1.66) & 62.98 (18.86) & 52.61 & 0 \\
Cauchy & $2^{5}$ & $3\cdot2^{9}$ & 6.66 (0.68) & 14.96 (3.91) & 8.98 & 4 \\
Cauchy & $2^{5}$ & $3\cdot2^{10}$ & 2.82 (0.26) & 27.76 (11.77) & 24.90 & 3 \\
\bottomrule
\end{tabular}
\end{table}

\clearpage
\putbib[refs]
\end{bibunit}
\end{appendices}

\end{document}